%% file: main.tex
\documentclass[reqno, 10pt, oneside]{amsart}

\usepackage{amsmath}
\usepackage{csquotes}
\usepackage{amsthm}
\usepackage{graphicx}
\usepackage{amsfonts}
\usepackage{quiver}
\usepackage{bookmark}
\usepackage{xcolor}
\usepackage[english]{babel}
\usepackage{graphicx}
\usepackage{fancyhdr}
\usepackage{tabularx}
\usepackage{mathtools}
\usepackage{mathrsfs}
\usepackage{enumitem}
\usepackage{float}
\usepackage{hyperref}
\usepackage{breakurl}
\usepackage{bbm}

\usepackage[
  backend=biber,
  style=alphabetic,
  maxnames=99,
  giveninits=false,
  doi=false,
  url=false,
  isbn=false,
  eprint=true
]{biblatex}

\renewbibmacro{in:}{}

\AtEveryBibitem{%
  \clearfield{issn}%
  \clearfield{isbn}%
  \clearfield{eisbn}%
  \clearfield{urlyear}
  \clearfield{urlmonth}
  \clearfield{urldate}%
  \clearfield{note}%
  \clearfield{month}%
  \clearlist{location}
   \clearlist{language}
   \clearfield{langid}

}

\DeclareFieldFormat[article]{title}{#1}
\DeclareFieldFormat[incollection]{title}{#1}
\DeclareFieldFormat[inproceedings]{title}{#1}
\DeclareFieldFormat[misc]{title}{#1}
\DeclareFieldFormat[article]{pages}{#1}
\DeclareFieldFormat[incollection]{pages}{#1}
\DeclareFieldFormat[inproceedings]{pages}{#1}
\DeclareFieldFormat{title}{\mkbibemph{#1}}
\DeclareFieldFormat[article]{title}{\mkbibemph{#1}}
\DeclareFieldFormat[book]{title}{\mkbibemph{#1}}
\DeclareFieldFormat[inbook]{title}{\mkbibemph{#1}}
\DeclareFieldFormat[incollection]{title}{\mkbibemph{#1}}
\DeclareFieldFormat[inproceedings]{title}{\mkbibemph{#1}}
\DeclareFieldFormat[misc]{title}{\mkbibemph{#1}}
\DeclareFieldFormat[thesis]{title}{\mkbibemph{#1}}

\newcommand{\spec}{\text{Spec}}
\newcommand{\End}{\text{End}}
\newcommand{\Hom}{\text{Hom}}
\newcommand{\rank}{\text{rank}}
\newcommand{\Ker}{\text{Ker}}
\newcommand{\Image}{\text{Im}}
\newcommand{\Coker}{\text{Coker}}
\newcommand{\Gal}{\text{Gal}}
\newcommand{\Aut}{\text{Aut}}
\newcommand{\ord}{\text{ord}}

\newcommand{\Span}{\text{span}}

\newcommand{\mult}{\text{mult}}

\newcommand{\Norm}{\text{Norm}}

\newcommand{\codim}{\text{codim}}

\newcommand{\Sp}{\text{Sp}}
\newcommand{\GL}{\text{GL}}
\newcommand{\mY}{\mathcal{Y}}
\newcommand{\MT}{\text{MT}}

\newcommand{\Sym}{\text{Sym}}

\newcommand{\sat}{\text{sat}}
\newcommand{\tor}{\text{tor}}
\newcommand{\mT}{\mathcal{T}}
\newcommand{\mL}{\mathcal{L}}
\newcommand{\mbP}{\mathbb{P}}
\newcommand{\dec}{\text{dec}}
\newcommand{\Jac}{\text{Jac}}

\newcommand{\mK}{\mathcal{K}}
\newcommand{\Fisoc}{F\text{-}\textbf{Isoc}}
\newcommand{\Fcrys}{F\text{-}\textbf{Crys}}
\newcommand{\Fisocdagger}{F\text{-}\textbf{Isoc}^\dagger}
\newcommand{\MS}{\text{MS}}
\newcommand{\tamepi}{\pi_1^t}

\input{commends}

\usepackage{amsthm}

\theoremstyle{definition}
\newtheorem{theorem}{Theorem}[section]
\newtheorem{lemma}[theorem]{Lemma}

\newtheorem{corollary}[theorem]{Corollary}

\theoremstyle{definition}

\theoremstyle{definition}

\theoremstyle{definition}
\newtheorem{definition}[theorem]{Definition}

\theoremstyle{remark}
\newtheorem{remark}[theorem]{Remark}

\newtheorem*{acknowledgment}{Acknowledgment}

\newtheorem*{aiusage}{AI Disclosure}
\counterwithin*{equation}{section}

\usepackage[margin=1in]{geometry}

\title[Positivity of Hodge bundles and rigidity of modular morphisms]{Positivity of Hodge bundles and rigidity of modular morphisms in positive characteristic}

\author{Haochen Cheng}

\address{Department of Mathematics, Northwestern University}

\email{haochencheng2028@u.northwestern.edu}


\begin{document}

\begin{abstract}
Let $\varphi:C\rightarrow \mA_{g,n}$ be a quasi-finite morphism from a smooth connected curve in characteristic $p>0$ to the moduli space of principally polarized abelian varieties with level-$n$ structure, where $n\geqslant 3$ and $p\nmid n$.

We study both local and infinitesimal deformations of the moduli morphism $\varphi$, as well as the positivity of the induced Hodge bundle. We show that large $\ell$-adic monodromy does not guarantee the ampleness of the Hodge bundle or the infinitesimal rigidity of the associated moduli morphism. Building on a recent result of Bakker--Shankar--Tsimerman, we also prove that, given a smooth curve $C$ over $\overline{\F}_p$, there are only finitely many isomorphism classes of generically ordinary or almost ordinary principally polarized abelian schemes of dimension $g$ over $C$ with geometric generic endomorphism ring $\Z$ and semistable reduction, up to Frobenius twists. As an application, we prove that the Torelli morphism is infinitesimally rigid in positive characteristic when $g\geqslant 3$.
\end{abstract}
\maketitle
\tableofcontents

\section{Introduction}\label{sec:introduction}

\subsection{Main theorems}\label{sec:main-theorems}

Let $k=\overline{\F}_p$ and $\mA_{g}\coloneq \mA_{g,n,k}$ with $n\geqslant 3, (n, p)=1$. Let $C$ be a smooth irreducible curve over $k$ with function field $K=K(C)$. 
We summarize our results below and recall the necessary definitions later.

\begin{theorem}[Local rigidity]\label{thm:local-rigidity}
Let $\varphi: C\rightarrow \mA_g$ be a morphism. Suppose that the induced abelian scheme $\mX/C$ is generically ordinary or almost ordinary and that $\End_{\bar{K}}(\mX_{\bar{K}})=\Z$. Then $\varphi$ is locally rigid.
\end{theorem}

\begin{theorem}[Shafarevich-type theorem]\label{thm:shafarevich-finiteness}
Let $S_0$ be the set of morphisms $\varphi: C\rightarrow \mA_g$ such that the induced abelian scheme $\mX/C$ is generically ordinary or almost ordinary, $\End_{\bar{K}}(\mX_{\bar{K}})=\Z$, and $d\varphi: \mT_{C}\rightarrow \varphi^*\mT_{\mA_g}$ is nonzero. Then $S_0$ is finite.
    
\end{theorem}

\begin{remark}\label{rem:geometric-endomorphisms-and-monodromy}
    We are particularly interested in the case 
    $\End_{\bar{K}}(\mX_{\bar{K}})=\Z$, as this condition allows us 
    to apply the theory of strong Mumford--Tate pairs in 
    Section~\ref{sec:monodromy-of-product-bases}. In particular, 
    Table~\ref{tab:symplectic-simple-mumford-tate-pairs} provides 
    a classification of the possible monodromy groups under 
    this assumption.
\end{remark}

\begin{remark}\label{rem:newton-polygon-hypothesis}
    We also provide examples showing that Theorem~\ref{thm:local-rigidity}
    and Theorem~\ref{thm:shafarevich-finiteness} fail if one drops the Newton polygon condition.
\end{remark}

\begin{theorem}[Infinitesimal rigidity fails]\label{thm:large-monodromy-nonrigidity}
For some $p, g\geqslant 2$, there exists a morphism $\varphi: C\rightarrow \mA_g$ from a smooth proper curve $C$ such that the induced abelian scheme $\mX/C$ is generically ordinary and has large $\ell$-adic monodromy group $\Sp_{2g, \Q_\ell}$, and $d\varphi\neq 0$. However, $\varphi$ is not infinitesimally rigid.
\end{theorem}

\subsection{Classical results in complex geometry}\label{sec:classical-complex-results}
The theorems in Section~\ref{sec:main-theorems} are analogues of classical theorems of Faltings \cite{faltings_arakelovs_1983}.

 Let $C$ be a smooth irreducible complex curve with smooth compactification $\overline{C}$. Let $\mA_{g}\coloneq \mA_{g,n, \C}$ for some $n\geqslant 3$ and let $\mA_g^\tor\coloneq \mA_{g,n, \C}^\tor$ be a smooth projective toroidal compactification. Let $\varphi: C\rightarrow \mA_g$ be a morphism and let $f: \mX\rightarrow C$ be the induced abelian scheme.
Let $D=\overline{C}\setminus C$ and let $\mD_\infty\coloneq \mA_{g}^\tor\setminus \mA_g$ be the normal crossings divisor. 
   
\begin{theorem}[\cite{faltings_arakelovs_1983}]\label{thm:faltings-rigidity-and-finiteness}
\begin{enumerate}[label=\textup{(\arabic*)},leftmargin=*]
\item
Suppose $\mX/C$ is non-constant and $\End_{\bar{K}}(\mX_{\bar{K}})=\Z$. Then the map of pairs $\varphi: (\overline{C}, D)\rightarrow (\mA_{g}^\tor, \mD_\infty)$ is infinitesimally rigid, hence also locally rigid.

\item Let $S$ be the set of morphisms $\varphi: C\rightarrow \mA_g$ such that $\End_{\bar{K}}(\mX_{\bar{K}})=\Z$ and $d\varphi: \mT_{C}\rightarrow \varphi^*\mT_{\mA_g}$ is nonzero. Then $S$ is finite.

\end{enumerate}
\end{theorem}

We now give two approaches to Theorem~\ref{thm:faltings-rigidity-and-finiteness}, both of which motivate this paper.

\subsubsection{Approach I}\label{sec:complex-rigidity-via-monodromy}

Let $\mbH\coloneq \underline{\Hom}((\overline{C}, D), (\mA_{g}^\tor, \mD_\infty))$ be the Hom scheme as in \cite{faltings_arakelovs_1983}. It is smooth, quasi-projective, and of finite type by \cite[Theorem~2]{faltings_arakelovs_1983} and the Arakelov-type inequality.

Viewing $\varphi$ as a point $[\varphi]\in \mbH(\C)$, we see that $\varphi$ is locally rigid if and only if it is infinitesimally rigid. Suppose that $\varphi$ is not locally rigid. Then there exists a smooth irreducible curve $T$ with a morphism \[
\Phi: C\times T\rightarrow \mA_g,
\]such that the restriction of $\Phi$ to $\{x\}\times T$ is non-constant for general $x\in C$.

Let $f:\mX_\Phi\rightarrow C\times T$ be the induced abelian scheme, and choose $y_0\in T(\C)$ such that $\Phi|_{C\times\{y_0\}}=\varphi$.
Consider the $\Q$-local system given by $R^1f^\text{an}_*\underline{\Q}$ over $C\times T$. It induces a continuous representation\[
\rho: \pi_1(C^\text{an}\times T^\text{an}, (x, y))\rightarrow \GL_{2g}(\Q).
\]

As\[
\pi_1(C^\text{an}\times T^\text{an}, (x, y))\cong \pi_1(C^\text{an}, x)\times \pi_1(T^\text{an}, y)
\]for any point $y\in T$, we can write $\rho$ as\[
\rho: \pi_1(C^\text{an}, x)\times \pi_1(T^\text{an}, y)\rightarrow \GL_{2g}(\Q).
\]

Since $\End_{\bar{K}}(\mX_{\bar{K}})=\Z$ and $\mX/C$ is nonconstant, $\End_{\text{LS}}(R^1(f|_{C\times\{y_0\}})^\text{an}_*\underline{\Z})\cong \End_C(\mX)=\Z$ by \cite[Remark~4.4.7]{deligne1971theorie} and \cite[Proposition~4.4.11]{deligne1971theorie}. Thus $\rho(\pi_1(T^\text{an}, y_0))$, which commutes with the image of the first factor, acts by scalars. It preserves the symplectic form, so its image lies in $\{\pm I\}$. The full level-$n$ structure and $n\geqslant 3$ exclude $-I$, hence $\rho(\pi_1(T^\text{an}, y_0))=\{1\}$. However, since the restriction of $\Phi$ to $\{x\}\times T$ is nontrivial, this contradicts the hyperbolicity of $\mA_g$ (see, for example, \cite{moonen_linear_1}).

Finally, since $\mbH$ is of finite type, it has only finitely many zero-dimensional points. This proves Theorem~\ref{thm:faltings-rigidity-and-finiteness} (2). Note that $d\varphi\neq 0$ means that $\mX/C$ is nontrivial.

\begin{remark}\label{rem:nonconstant-family-hypothesis}
The assumption that $\mX/C$ is nonconstant is necessary, since there are infinitely many complex abelian varieties $X$ of dimension $g$ with $\End(X)=\Z$.
\end{remark}

\subsubsection{Approach II}\label{sec:complex-rigidity-via-higgs-bundles}
We retain the preceding notation and use $f$ also for the induced semi-abelian scheme $f: \mG\rightarrow \overline{C}$ with unit section $s$. We now use non-abelian Hodge theory to prove Theorem~\ref{thm:faltings-rigidity-and-finiteness}.

\begin{theorem}[Simpson \cite{Simpson1992HiggsBA},\cite{simpson1990harmonic}; Mochizuki \cite{mochizuki2006kobayashi}]\label{thm:nonabelian-hodge-correspondence}
 There is an equivalence between the category of semisimple complex local systems on $C$ with unipotent local monodromy at $s\in D$ and the category of polystable logarithmic Higgs bundles on $\overline{C}$ of degree zero with nilpotent residues at $s\in D$.
\end{theorem}

In particular, the $\C$-local system $R^1f^{\text{an}}_*\underline{\C}$ on $C$ gives a polystable logarithmic Higgs bundle \begin{equation}\label{eq:logarithmic-higgs-bundle}
(\overline{\mE}\oplus \overline{\mE}^\vee, \bar{\theta}: \overline{\mE}\rightarrow \overline{\mE}^\vee\otimes \Omega_{\overline{C}}(\log D))
\end{equation} over $\overline{C}$, where $\bar{\theta}$ is the logarithmic Kodaira--Spencer morphism and $\overline{\mE} = s^*\Omega_{\mG/\overline{C}}$ is the Hodge bundle.

The polystability of $(\overline{\mE}\oplus \overline{\mE}^\vee, \bar{\theta})$ yields several well-known results. For example, $\mu_{\min}(\overline{\mE})\geqslant 0$, so the Hodge bundle on $\overline{C}$ is nef (see \cite{Bost+2004+371+418}). It also yields the Arakelov inequality\begin{equation}\label{eq:arakelov-inequality}
    \deg(\overline{\mE})\leqslant \frac{g}{2}(2g(C)-2+\# D).
\end{equation}
If $\mu_{\min}(\overline{\mE})=0$, let $\mU^\vee\subset \overline{\mE}^\vee$ be the maximal destabilizing subbundle, which is semistable of slope zero. If $\mu_{\min}(\overline{\mE})>0$, set $\mU=0$. Since $(\overline{\mE}\oplus \overline{\mE}^\vee, \bar{\theta})$ is polystable as a Higgs bundle, $\mU$ is polystable and is a direct summand of $\overline{\mE}$. By Theorem~\ref{thm:nonabelian-hodge-correspondence}, $\mU$ is flat and corresponds to a semisimple complex local system on $C$. This local system is unitary by the Narasimhan--Seshadri theorem. In particular, the Hodge bundle admits a decomposition\begin{equation}\label{eq:fujita-decomposition}
\overline{\mE}\cong \overline{\mA}\oplus \mU,
\end{equation}where $\mA$ is an ample bundle and $\mU$ is a flat bundle corresponding to a unitary representation. This is usually called the Fujita decomposition.

In particular, if $R^1f^{\text{an}}_*\underline{\C}$ has no unitary factor, then the Hodge bundle $s^*\Omega_{\mG/\overline{C}}$
is ample. Thus, the tangent space $$T_{[\varphi]}\mbH\cong H^0(\overline{C}, \Sym^2(\overline{\mE})^\vee)$$ is zero, so $\varphi$ is infinitesimally rigid and hence locally rigid.

If $\End_{\bar{K}}(X_{\bar{K}}) = \Z$ and $\mX/C$ is non-isotrivial, then $\End_{\C\text{-LS}}(R^1f^{\text{an}}_*\underline{\C})\cong\End_{\Z\text{-LS}}(R^1f^{\text{an}}_*\underline{\Z})\otimes_\Z\C \cong \C$. By semisimplicity, $R^1f^{\text{an}}_*\underline{\C}$ is irreducible. If this local system were unitary, its associated Higgs field would vanish and $\deg(\overline{\mE})$ would be zero, forcing $\mX/C$ to be isotrivial. Thus the local system has no unitary factor.

\subsection{Local rigidity and a Shafarevich-type theorem}\label{sec:local-rigidity-and-shafarevich-finiteness}
Let $k=\overline{\F}_p$ and $\mA_{g}\coloneq \mA_{g,n,k}$ with $n\geqslant 3, (n, p)=1$. Let $C$ be a smooth irreducible curve over $k$ with function field $K=K(C)$. Let $\varphi: C\rightarrow \mA_g$ be a morphism with induced abelian scheme $f: \mX\rightarrow C$.

The Hom scheme $\mbH\coloneq \underline{\Hom}((\overline{C}, D), (\mA_{g}^\tor, \mD_\infty))$ is no longer of finite type, since the absolute Frobenius $F_{\overline{C}}:\overline{C}\rightarrow \overline{C}$ gives a monoid action on $\mbH(k)$ that can increase the degrees of Hodge bundles without bound.
One therefore cannot expect the Shafarevich-type statement in Theorem~\ref{thm:faltings-rigidity-and-finiteness} to hold. One can ask instead whether finiteness holds up to Frobenius. A recent result of Bakker--Shankar--Tsimerman establishes finiteness up to $p$-power polarized isogenies \cite{bakker2025finitenessfunctionfieldvaluedpoints}.

Let $S\subset \mbH$ be the subset defined by\begin{equation}\label{eq:shafarevich-set}
    S\coloneq \{\varphi\in \mbH(k); \End_{\bar{K}}(\mX_{\bar{K}})=\Z, d\varphi\neq 0\}.
\end{equation}
Finiteness of $S$ can fail in two ways. We say it fails discretely if the Hodge degrees of $\varphi\in S$ are unbounded in terms of $g$ and $C$. We say it fails continuously if $S$ contains a positive-dimensional scheme.

Let $\varphi:C\times T\rightarrow \mA_g$ be a morphism from a product of curves as before, and suppose that $\End_{\bar{K}}(\mX_{\bar{K}})=\Z$. In positive characteristic, $\varphi(\{x\}\times T)$ can be nontrivial, whereas over $\C$ this is ruled out by the hyperbolicity of $\mA_{g, \C}$. We will show that such varieties $T$ are characterized by morphisms to isogeny leaves (see \cite{oort_foliations_2007}). However, the positive-dimensional isogeny leaves appear only when the generic $p$-rank of $\mX$ is less than $g-1$. This gives a sketch of the proof of Theorem~\ref{thm:local-rigidity}. The existence of isogeny leaves shows that finiteness of $S$ can fail continuously. We give an example in Section~\ref{sec:continuous-failure-of-finiteness}.

In Section~\ref{sec:monodromy-of-product-bases}, we use Jiang's work on strong
Mumford--Tate pairs in positive characteristic
\cite{jiang2026padicmonodromymodp} to prove the following rigidity theorem. 

\begin{theorem}\label{thm:ordinary-nonproduct-overview}
     Let $S$ be a normal integral variety over $k=\overline{\F}_p$ with
    function field $K$, and let $\varphi:S\to\mA_g$ be a quasi-finite
    morphism whose image meets the ordinary locus $\mA_g^\ord$.
    Let $\mX\to S$ be the abelian scheme classified by $\varphi$.
    If $\End_{\bar K}(\mX_{\bar K})=\Z$, then $S$ is not isomorphic
    over $k$ to a product of two positive-dimensional $k$-varieties. 
\end{theorem}

By \cite{bakker2025finitenessfunctionfieldvaluedpoints}, to prove Theorem~\ref{thm:shafarevich-finiteness} it suffices to show that there are finitely many isomorphism classes of polarized abelian schemes $\mX/C$ up to Frobenius in a $p$-power polarized isogeny class $\Lambda$. We use the theory of companions (\cite{Kedlaya2022Companions}) and a recent result of D'Addezio (\cite[Corollary~5.3.2]{DAddezio2023Parabolicity}) to show that if the abelian schemes in $\Lambda$ are generically ordinary or almost ordinary, then there is an injective morphism\[
\Theta: \Lambda/F_C\rightarrow A
\]where $A$ is a finite set and $\Lambda/F_C$ is the set of equivalence classes for the monoid action $
F_{C}\times \Lambda\rightarrow \Lambda.
$ This gives a sketch of the proof of Theorem~\ref{thm:shafarevich-finiteness}.

In Section~\ref{sec:discrete-failure-of-finiteness}, we also give an example showing that finiteness fails discretely if one drops the Newton polygon conditions. More explicitly, for $p\geqslant 3$ and $g\geqslant 5$ we construct a smooth proper curve $C$ and, for infinitely many integers $n\geqslant 1$, a morphism\[
\varphi_n: C\rightarrow \mA_g, d\varphi_n\neq 0.
\]The induced abelian scheme has large $\ell$-adic monodromy $\Sp_{2g, \Q_\ell}$, generic $p$-rank $g-2$, and $d\varphi_n\neq 0$, but its Hodge degree satisfies $d_n\rightarrow \infty$.

\subsection{Positivity of Hodge bundles and infinitesimal rigidity}\label{sec:positivity-and-rigidity-overview}
If $f: \mX\rightarrow C$ is an abelian scheme with semi-abelian reduction $f: \mG\rightarrow \overline{C}$ and unit section $s$, we define the Hodge bundle of $\mX/C$ to be $s^*\Omega_{\mG/\overline{C}}$. As shown in Section~\ref{sec:complex-rigidity-via-higgs-bundles}, the Fujita decomposition \eqref{eq:fujita-decomposition} implies that the positivity of Hodge bundles is closely related to the monodromy of abelian schemes in characteristic zero.

In positive characteristic, the positivity of Hodge bundles is more subtle, as the Hodge-theoretic tools available in characteristic zero do not directly apply. 

First, Hodge bundles need not be nef. Moret-Bailly \cite{AST_1981__86__R1_0} constructed a family of  principally polarized supersingular abelian surfaces $f:\mX\rightarrow\mbP^1$ whose Hodge bundle is
\[
f_*\Omega_{\mX/\mbP^1}\cong
\mO_{\mbP^1}(-1)\oplus\mO_{\mbP^1}(p).
\]

More generally, we proved in \cite{cheng2026nonliftabilityfamiliesabelianvarieties} that the Hodge bundle associated with a finite morphism $\varphi:C\rightarrow\mA_g$ is non-nef if its image is contained in an isogeny leaf or the $p$-rank zero locus. In this paper, we 
study the positivity of Hodge bundles in terms of the generic $p$-rank of the abelian scheme $\mX/C$.
The positivity of Hodge bundles has also been studied by Rössler \cite{Rossler2015,Rossler2020PurelyInseparableII} and Yuan \cite{Yuan_2021}. We summarize our results below and recall the necessary definitions later.

\begin{theorem}\label{thm:hodge-bundle-positivity} 
Let $g\geqslant 2$.
Let $C$ be a smooth irreducible curve over a perfect field $k$ of characteristic $p>0$. Let $\mX/C$ be a non-isotrivial abelian scheme with semi-abelian reduction $\mG/\overline{C}$.  Write $\overline{\mE}\coloneq s^*\Omega_{\mG/\overline{C}}$ for the Hodge bundle.
\begin{enumerate}[label=\textup{(\arabic*)},leftmargin=*,  align=left]
\item (\cite{Rossler2015}): If $\mX/C$ is generically ordinary, then $\bar{\mu}_{\min}(\overline{\mE})\geqslant 0$. If the $p$-rank $f(\mG_s)$ is zero for some $s\in \overline{C}$, then $\bar{\mu}_{\min}(\overline{\mE})> 0$.

\item If $\mX/C$ is principally polarized and generically almost ordinary, then $\bar{\mu}_{\min}(\overline{\mE})\geqslant 0$. If the $p$-rank $f(\mG_s)$ is zero for some $s\in \overline{C}$ and $\mG/\overline{C}$ has $a$-number one everywhere, then $\bar{\mu}_{\min}(\overline{\mE})> 0$.

\item (\cite{cheng2026nonliftabilityfamiliesabelianvarieties}) If $\mX/C$ has generic $p$-rank zero, then $\bar{\mu}_{\min}(\overline{\mE})< 0$.

 \end{enumerate}
\end{theorem}

\begin{remark}\label{rem:limits-of-hodge-positivity}

\begin{enumerate}[label=\textup{(\arabic*)},leftmargin=*,  align=left]
\item Theorem~\ref{thm:hodge-bundle-positivity} (2) fails if one drops the principal polarization condition (see Remark~\ref{rem:almost-ordinary-positivity-hypotheses}).

\item A construction of Moret-Bailly type shows that non-nef Hodge bundles can occur more generally for abelian schemes with $p$-rank $f\leqslant g-2$, even with large $\ell$-adic monodromy $\Sp_{2g, \Q_\ell}$ (see Section~\ref{sec:nonnef-hodge-bundles}).

\end{enumerate}
\end{remark}

A second motivation for studying the ampleness of Hodge bundles comes from the study of rational points over perfect closures. Let $K\coloneq k(C)$ be the function field of a smooth proper curve $C$, and let $X$ be an abelian variety over $K$ with $\Tr_{K/k}X=0$. Rössler \cite{Rossler2015} (see also \cite[Appendix~B]{Rossler2020PurelyInseparableII}) proved that if the Hodge bundle of the N\'eron model $\mG/C$ of $X/K$ is ample, then $X(K^\perf)$ is finitely generated. In \cite[Remark~2.4]{Rossler2020PurelyInseparableII}, he asked whether there exists an ordinary abelian variety $X/K$ with trivial $K/k$-trace whose Hodge bundle is not ample. Helm \cite{Helm2022AnOA} answered this question by constructing an example arising from the reduction of a proper Shimura curve at a suitable prime $p$. The generic abelian variety $X$ is ordinary and has trivial $K/k$-trace, but $X(K^\perf)$ is not finitely generated. Consequently, its Hodge bundle is not ample.

The relation between Hodge bundle positivity and rational points over $K^\perf$ was further studied by Ambrosi \cite{Ambrosi_2023} and Ambrosi--D'Addezio \cite{AmbrosiDAddezio2022}, who used overconvergent $F$-isocrystals to investigate the finite generation of $X(K^\perf)$.

However, Helm's example arose from the reduction of a special subvariety and therefore has a smaller monodromy group. One can ask whether such an example exists with large $\ell$-adic monodromy.

\begin{theorem}\label{thm:large-monodromy-nonample-hodge-bundle}
For some $p, g\geqslant 2$, there exists a morphism $\varphi: C\rightarrow \mA_g$ from a smooth proper curve $C$ such that the induced abelian scheme $\mX/C$ is generically ordinary and has large $\ell$-adic monodromy group $\Sp_{2g, \Q_\ell}$, and $d\varphi\neq 0$. However, $\varphi$ is not infinitesimally rigid and $\mX/C$ has a non-ample Hodge bundle.
\end{theorem}

\begin{remark}\label{rem:nonrigidity-in-other-characteristics}
We expect that for every prime $p$, there exists an integer $g\geqslant 2$ for which the conclusion of Theorem~\ref{thm:large-monodromy-nonample-hodge-bundle} holds. It would be interesting to determine whether the conclusion holds for every pair $(p,g)$ with $p$ prime and $g\geqslant 2$.
\end{remark}

We briefly outline the strategy behind our counterexamples. We begin by recalling the Igusa representation. Let $S$ be a connected scheme, let $\varphi:S\rightarrow\mA_g^\ord$ be a morphism to the ordinary locus, and let $f:\mX\rightarrow S$ be the induced abelian scheme. There is a canonical exact sequence of $p$-divisible groups over $S$:
\[
0\rightarrow\mX[p^\infty]^\mathrm{mult}
\rightarrow\mX[p^\infty]
\rightarrow\mX[p^\infty]^\et
\rightarrow0,
\]
where the multiplicative and étale parts both have height $g$. For a geometric point $\bar{s}$ of $S$, the étale part defines a $p$-adic local system of rank $g$, giving rise to the $p$-adic Igusa representation
\[
\rho_p:\etpi(S,\bar{s})
\rightarrow
\Aut_{\Z_p}(T_p(\mX[p^\infty]^\et_{\bar{s}}))
\cong\GL_g(\Z_p).
\]
Its reduction modulo $p$,
\[
\bar\rho_p:\etpi(S,\bar{s})\rightarrow\GL_g(\F_p),
\]
is called the $p$-torsion Igusa representation.

The following theorem gives an analogue in positive characteristic of the rigidity and positivity results in characteristic zero.

\begin{theorem}\label{thm:igusa-surjectivity-ampleness-and-rigidity}
Let $C$ be a smooth connected curve over $k$ with smooth compactification $\overline{C}$. Let $D=\overline{C}\setminus C$  and let
$\varphi:(\overline{C}, D)\rightarrow(\mA_g^\tor, \mD_\infty)$ be a finite morphism.
Suppose that the induced abelian scheme $f:\mX\rightarrow C$
is generically ordinary. If the $p$-torsion Igusa representation
over the ordinary locus $C^\ord=\varphi^{-1}(\mA_{g}^\ord)$,
\[
\bar\rho_p:\etpi(C^\ord,\bar{c})\rightarrow\GL_g(\F_p),
\]
is surjective, then the Hodge bundle is ample and  $\varphi$ is infinitesimally rigid.
\end{theorem}
On the other hand, the Igusa representation over the ordinary locus of $\mA_g$ is surjective \cite{chai_methods_2008}:
\[
\bar{\rho}_p:\etpi(\mA_g^\ord,\bar{x})\twoheadrightarrow\GL_g(\F_p).
\]
Thus, when the relevant Lefschetz theorem applies, general hyperplane sections in a suitable compactification of $\mA_g$ retain full Igusa monodromy and yield curves with ample Hodge bundles.

However, the only method known to us for constructing curves in $\mA_g$ with large $\ell$-adic monodromy is to take general hyperplane sections. As explained above, applying this method directly to $\mA_g$ also preserves full Igusa monodromy, yielding ample Hodge bundles. We therefore start with subvarieties already known to have large $\ell$-adic monodromy, whose Igusa representations may have smaller images.

Natural candidates are the Torelli images of the moduli space of curves $\mM_g$ and the hyperelliptic locus $\mH_g$, both of which are known to have large $\ell$-adic monodromy. In low genus, particularly for $g=3$, we focus on the hyperelliptic locus, since the Torelli image of $\mM_3$ has the same dimension as $\mA_3$.

For $p=2$ and $g=3$, we study the closure of the Torelli image of the hyperelliptic locus in the Satake compactification of $\mA_3$. By avoiding suitable closed subsets and applying Bertini's theorem, we construct a smooth proper curve $C$ carrying a principally polarized abelian scheme $\mX/C$ with geometric $\ell$-adic monodromy group $\Sp_{6,\Q_\ell}$ whose generic fibre is a hyperelliptic Jacobian. The Cartier isomorphism gives a distinguished nonzero $2$-torsion point on the Frobenius twist of the generic fibre. We will show that this point extends to a section of $\mX^{(2/C)}[2]$ that is nonzero on every geometric fibre.
This construction yields the counterexample in Theorem~\ref{thm:large-monodromy-nonample-hodge-bundle}.

In summary, the subset \[
S_0:=\{\varphi\in S; \mX_K\text{ is ordinary or almost ordinary}\}
\]of $S$ in \eqref{eq:shafarevich-set} is finite and may contain points at which $\mbH$ is non-reduced.

\subsection{Applications}\label{sec:applications}

\subsubsection{Siegel moduli space with parahoric level structure}\label{sec:parahoric-level-application}

One application of our study of Hodge bundles concerns subvarieties
of Siegel moduli spaces with parahoric level structure.
Fix $n\geqslant 3$ with $p\nmid n$ as before.
Let $g\geqslant 2$, and let
\[
\mD=\{d_1<d_2<\cdots<d_s\}
\]
be a nonempty subset of $\{1,\ldots,g\}$.
Let $\mathscr{A}_{g,1,n,\mD}$ be the fine moduli space over
$\spec(\Z[1/n])$ parametrizing principally polarized abelian
schemes $\mX/S$ with level-$n$ structure and a flag
\[
H_1\subset H_2\subset\cdots\subset H_s\subset\mX[p]
\]
of totally isotropic finite flat subgroup schemes such that
$\rank(H_i)=p^{d_i}$ for $1\leqslant i\leqslant s$.
We refer to \cite{deJong1993Gamma0p} for details.
Write
\[
\mA_{g,1,n,\mD,k}
\coloneq\mathscr{A}_{g,1,n,\mD}\otimes k.
\]
We now specialize to $\mD=\{1\}$ and write
$\mA_{g,\mD}\coloneq\mA_{g,1,n,\mD,k}$.
This space parametrizes principally polarized abelian schemes
with level-$n$ structure together with a totally isotropic
finite flat subgroup of their $p$-torsion of rank $p$.
Let $\mX_{g,\mD}$ be the universal abelian scheme and
$\mH_{g,\mD}\subset\mX_{g,\mD}[p]$ the universal subgroup.

Let \[\mA_{g,\mD}^{\geqslant 1}\coloneq \{
    s\in \mA_{g, \mD}; (\mH_{g, \mD})_s\subset (\mX_{g, \mD})_s[p]^{\text{mult}}\}\] denote the locus where
$\mH_{g,\mD}$ is of multiplicative type.
By \cite[Proposition~1.3]{PilloniStroh2010}, the natural projection
\[
\pi:\mA_{g,\mD}^{\geqslant 1}
\longrightarrow\mA_g^{f\geqslant 1}
\]
is surjective and étale at any point, where $\mA_g^{f\geqslant 1}$
denotes the locus of abelian varieties of positive $p$-rank.

Theorem~\ref{thm:large-monodromy-nonample-hodge-bundle} yields the following
existence result for complete curves with large  monodromy
in $\mA_{g,\mD}^{\geqslant 1}$.

\begin{corollary}\label{cor:parahoric-curve-large-monodromy}
For some prime $p$ and integer $g$, there exist a smooth proper
curve $C$ and a finite morphism
\[
\psi:C\rightarrow\mA_{g,\mD}^{\geqslant 1}
\]
such that the induced abelian scheme $\mX/C$ is generically
ordinary and has $\ell$-adic monodromy group
$\Sp_{2g,\Q_\ell}$.
\end{corollary}

\begin{remark}\label{rem:parahoric-curves-in-other-characteristics}
As in Remark~\ref{rem:nonrigidity-in-other-characteristics}, we expect that for every prime $p$, there exists an integer $g\geqslant 2$ for which the conclusion of the preceding corollary holds. It would be interesting to determine whether such curves exist for every pair $(p,g)$ with $p$ prime and $g\geqslant 2$.
\end{remark}

\subsubsection{Infinitesimal rigidity of the Torelli morphism}\label{sec:torelli-rigidity-overview}

We give an application of the positivity of Hodge bundles in positive characteristic.

\begin{theorem}\label{thm:torelli-rigidity-overview}
Let $g,n\geqslant 3$ and suppose $p\nmid n$. Let $\mM_g[n]$ be the moduli space of curves of genus $g$ with level-$n$ structure. Then the Torelli morphism
\[
\tau_g:\mM_g[n]\rightarrow\mA_{g,1,n}
\]
is infinitesimally rigid in positive characteristic.
\end{theorem}

Over $\C$, this result was proved in \cite{fujita_rigid} using the Fujita decomposition. Benson Farb used a similar idea in Step~5 of the proof of global rigidity of the Torelli morphism over $\C$ \cite{Farb2024Global}. We expect that some of the questions discussed in Farb's survey \cite{Farb2024Rigidity} and in \cite{fujita_rigid} can also be addressed in positive characteristic, once formulated in an appropriate setting. We do not pursue these questions in this paper.

\begin{acknowledgment}
The author thanks Ananth Shankar for raising the question last year of whether large monodromy implies infinitesimal rigidity in positive characteristic. The author found an approach to this question after recognizing its connection to the positivity of Hodge bundles studied in \cite{cheng2026nonliftabilityfamiliesabelianvarieties}.
The author also thanks Giulio Codogni for recommending Farb's survey \cite{Farb2024Rigidity}.
The author thanks Shun Yin, Deding Yang, and Kaiyuan Gu for helpful discussions. The author also thanks Northwestern University for the fruitful discussions about AI, which motivated the author to write the paper in full detail.
\end{acknowledgment}

\begin{aiusage}
The author takes full responsibility for the mathematical arguments and the final text.  ChatGPT~6.1 Sol was used for mathematics checking in this paper.
\end{aiusage}

\section{Preliminaries on Siegel modular varieties}\label{sec:siegel-preliminaries}

In this section, we recall some basic facts about Siegel moduli spaces.

\subsection{Siegel modular varieties and their compactifications}\label{sec:siegel-compactifications}
Let $k$ be an algebraically closed field of characteristic $p\geqslant 0$.
Throughout the paper, we fix a level $n\geqslant 3$ with $(n, p) = 1$ when discussing the moduli space of abelian varieties.

Denote by $\mA_{g,n,k}$ the fine moduli space of principally polarized
abelian schemes of relative dimension $g$ over $k$ equipped with
a full symplectic level-$n$ structure. It has dimension $g(g+1)/2$.

Denote by $\mA_{g,n,k}^\sat$ the Satake compactification of $\mA_{g, n, k}$. The finite type scheme $\mA_{g,n,k}^\sat$ is normal and projective over $k$
and contains $\mA_{g, n,k}$ as a dense open subscheme.
Its boundary is stratified by Siegel moduli spaces of lower genus
(see \cite[Chapter~V, Theorem~2.5]{faltings_degeneration_1990}), with strata indexed by level structures. In particular, $\codim_{\mA_{g,n,k}^\sat}(\mA_{g,n,k}^\sat\setminus \mA_{g,n,k}) = g$.

Denote by $\mA_{g,n,k}^\tor$ a toroidal compactification of $\mA_{g,n,k}$. We choose $\mA_{g,n,k}^\tor$ to be a  smooth projective  
scheme of finite type containing $\mA_{g, n,k}$ as a dense open subscheme. The boundary $\mD_\infty = \mA_{g,n,k}^\tor\setminus \mA_{g,n,k}$ is a relative Cartier divisor with simple normal crossings. The universal abelian scheme \[
\pi: \mX_{g,n,k}\rightarrow \mA_{g,n,k}
\]extends to a semi-abelian scheme\[
\bar{\pi}: \mG_{g, n, k}\rightarrow \mA_{g,n,k}^\tor.
\]

$\mA_{g,n,k}^\sat$ is known to be the minimal compactification. In particular, there exists a canonical morphism $$\nu: \mA_{g,n,k}^\tor\rightarrow \mA_{g,n,k}^\sat$$ as compactifications of $\mA_{g,n,k}$.

When $k$ and $n$ are clear from the context, we abbreviate $$
    \mA_g \coloneq \mA_{g,n,k},
    \mA_g^\sat \coloneq \mA_{g,n,k}^\sat,
    \mA_g^\tor \coloneq \mA_{g,n,k}^\tor,
    \mX_{g}\coloneq \mX_{g, n, k},
    \mG_{g}\coloneq \mG_{g, n, k}.
$$

\subsection{Hodge bundles and polarization}\label{sec:hodge-bundles-and-polarization}

Let $S$ be a locally Noetherian scheme over $k$ and let $f:\mG\rightarrow \mS$ be a group scheme with unit section $s$. We define the Lie algebra to be\[
\Lie(\mG/S)\coloneq (s^*\Omega_{\mG/S})^\vee.
\]If $\mG/S$ is a smooth group scheme whose generic fibre is an abelian variety, we call $s^*\Omega_{\mG/S}$ the Hodge bundle.

It is known that $\omega_{\mX_g/\mA_g}\coloneq \det(s^*\Omega_{\mX_g/\mA_g})$ extends to an ample line bundle $\mL$ over $\mA_g^\sat$, and $\nu^*\mL = \det(s^*\Omega_{\mG_g/\mA_g^\tor})$ (see \cite[Chapter~V, Theorem~2.5]{faltings_degeneration_1990}). Moreover, there is an $m\geqslant 1$ such that $\omega_{\mX_g/\mA_g}^{\otimes m}(-\mD_\infty')$ is ample, where $\mD_\infty'$ is an effective Cartier divisor whose associated reduced Cartier divisor is the boundary $\mD_\infty$ (see \cite[Proposition~7.10]{alexandre2025positivity}).

\begin{lemma}\label{lem:nonnegative-hodge-degree}
Let $C$ be a smooth proper connected curve over an algebraically
closed field $k$ of characteristic $p>0$, and let $K=k(C)$.
Let $X/K$ be an abelian variety of dimension $g$, and let $\mN$
be its N\'eron model over $C$, with identity section $s$.
Then
\[
\deg(s^*\Omega_{\mN/C})\geqslant 0.
\]
Moreover, $\deg(s^*\Omega_{\mN/C})=0$ only if $X$ is
isotrivial, meaning that there exist a finite separable extension
$K'/K$ and an abelian variety $X_0/k$ such that
$X_{K'}\cong X_0\times_k K'$.
If $X$ has semistable reduction everywhere over $C$, then
$\deg(s^*\Omega_{\mN/C})=0$ if and only if $X$ is isotrivial.
\end{lemma}

\begin{proof}
For convenience, we use $s$ to denote all identity sections.

Fix an integer $n\geqslant 3$ prime to $p$, and choose a finite
separable extension $K'/K$ such that $X_{K'}[n]$ is constant.
Let $C'$ be the normalization of $C$ in $K'$, and let
$\pi:C'\to C$ be the resulting finite morphism.
The Weil pairing implies that $(X^t)_{K'}[n]$ is also constant,
since $k$ is algebraically closed.
And  both $X_{K'}$ and $(X^t)_{K'}$ have
semistable reduction everywhere over $C'$.

Set
\[
Y=X_{K'}^4\times\bigl((X^t)_{K'}\bigr)^4.
\]
By Zarhin's trick, $Y$ admits a principal polarization.
Since $Y[n]$ is constant, we may also choose a symplectic
level-$n$ structure on $Y$.
The corresponding moduli point extends to a morphism
\[
\varphi:C'\longrightarrow\mA_{8g,n}^{\mathrm{tor}},
\]
where we choose a proper toroidal compactification.
The generic point of $C'$ maps into $\mA_{8g,n}$.
Let $\mG/C'$ be the semi-abelian scheme obtained by pulling
back the universal semi-abelian scheme.

Let $\mN'$ and $\mN''$ be the N\'eron models of $X_{K'}$
and $(X^t)_{K'}$, respectively. Then
\[
\mY=(\mN')^4\times(\mN'')^4
\]
is the N\'eron model of $Y$.
By \cite[Section~7.4, Proposition~3]{BLR1990}, the natural
morphism $\mG\to\mY$ identifies $\mG$ with $\mY^0$.
In particular, $s^*\Omega_{\mG/C'}\cong s^*\Omega_{\mY/C'}$.
Moreover, since $\mN'$ and $\mN''$ have semistable reduction,
\cite[Chapter~IX, Lemma~2.4]{MoretBailly1985} gives
\[
\deg(s^*\Omega_{\mN'/C'})=\deg(s^*\Omega_{\mN''/C'}).
\]
Consequently,
\[
\deg(s^*\Omega_{\mG/C'})
=4\deg(s^*\Omega_{\mN'/C'})+4\deg(s^*\Omega_{\mN''/C'})
=8\deg(s^*\Omega_{\mN'/C'}).
\]

The natural base-change morphism
\[
j_2:\mN\times_C C'\longrightarrow\mN'
\]
induces a morphism
\[
j_2^*:s^*\Omega_{\mN'/C'}\longrightarrow\pi^*(s^*\Omega_{\mN/C}).
\]
It is an isomorphism at the generic point and hence is injective.
Taking degrees, we obtain
\[
\deg(\pi)\deg(s^*\Omega_{\mN/C})
\geqslant\deg(s^*\Omega_{\mN'/C'})
=\frac{1}{8}\deg(s^*\Omega_{\mG/C'})=\frac{1}{8}\deg(\varphi^*\nu^*\mL).
\]. And $\det(\varphi^*\nu^*\mL)$ is an ample line bundle if and only if the moduli morphism $\varphi: C'\rightarrow \mA_{8g,n}^\tor$
is finite. Otherwise $\det(s^*\Omega_{\mG/C'})$ is trivial if
and only if $\mG$ is a constant abelian scheme.
It follows that
\[
\deg(s^*\Omega_{\mG/C'})=\deg(\varphi^*\lambda)\geqslant 0,
\]
with equality if and only if $\varphi$ is constant.
Thus $\deg(s^*\Omega_{\mN/C})\geqslant 0$.
If $\deg(s^*\Omega_{\mN/C})=0$, then $\varphi$ is constant, and its
image lies in $\mA_{8g,n}$.
Hence $\mG$ is a constant abelian scheme, and $Y$ is constant.
Since $X_{K'}$ is a direct factor of $Y$, rigidity of
homomorphisms of abelian varieties implies that $X_{K'}$
is also constant. Therefore $X$ is isotrivial.

Finally, suppose that $X$ has semistable reduction everywhere
and is isotrivial. After enlarging $K'$ if necessary, we may
assume that $X_{K'}\cong X_0\times_k K'$ for some abelian
variety $X_0/k$. Then $\mN'\cong X_0\times_k C'$.
By \cite[Section~7.4, Corollary~4]{BLR1990}, we have
\[
\mN^0\times_C C'
\cong(\mN')^0
\cong X_0\times_k C'.
\]
Consequently,
\[
\pi^*(s^*\Omega_{\mN/C})\cong\mathcal O_{C'}^{\oplus g},
\]
and hence
\[
\deg(\pi)\deg(s^*\Omega_{\mN/C})=0.
\]
Thus $\deg(s^*\Omega_{\mN/C})=0$, completing the proof.
\end{proof}

Let $C$ be a smooth irreducible curve over $k$, and let $f:\mX\rightarrow C$ be a principally polarized abelian scheme of dimension $g$. Let $\overline{C}$ be the smooth compactification of $C$, and suppose that $\mX/C$ has semistable reduction everywhere over $\overline{C}$.  Let $f:\mG\rightarrow \overline{C}$ be the extended semi-abelian scheme with unit section $s: \overline{C}\rightarrow \mG$. Choose a compatible Mumford compactification $\overline{\mX}$ such that $f: \mX\rightarrow C$ extends to $\bar{f}: \overline{\mX}\rightarrow \overline{C}$. Write $D=\overline{C}\setminus C$ and $\Delta = (\bar{f}^{-1}(D))_{\text{red}}$.

The Hodge filtration on the first logarithmic de Rham cohomology bundle $\overline{\mbH}_{\text{log-dR}}(\overline{\mX}/\overline{C})$ induces a short exact sequence of vector bundles over $\overline{C}$\begin{equation}\label{eq:log-hodge-filtration}
    0\rightarrow \bar{f}_*\Omega_{\overline{\mX}/\overline{\mC}}(\log\Delta)\rightarrow \overline{\mbH}_{\text{log-dR}}(\overline{\mX}/\overline{C})\rightarrow R^1\bar{f}_*\mO_{\overline{\mX}}\rightarrow 0.
\end{equation}

There exist natural identifications (see \cite[Chapter~VI, Theorem~1.1]{faltings_degeneration_1990})\[
\bar{f}_*\Omega_{\overline{\mX}/\overline{\mC}}(\log\Delta) \cong s^*\Omega_{\mG/\overline{C}}, R^1\bar{f}_*\mO_{\overline{\mX}}\cong \Lie(\mG/\overline{C}).
\]
Pullback of \eqref{eq:log-hodge-filtration} along the absolute Frobenius $F_{\overline{C}}: \overline{C}\rightarrow \overline{C}$ gives the following commutative diagram with exact rows.

\[\begin{tikzcd}
	0 & {F_{\overline{C}}^*\bar{f}_*\Omega_{\overline{\mX}/\overline{\mC}}(\log\Delta)} & {F_{\overline{C}}^*\overline{\mbH}^1_{\text{log-dR}}} & {F_{\overline{C}}^*\Lie(\mG/\overline{C})} & 0 \\
	0 & {\bar{f}_*\Omega_{\overline{\mX}/\overline{\mC}}(\log\Delta)} & {\overline{\mbH}^1_{\text{log-dR}}} & {\Lie(\mG/\overline{C})} & 0
	\arrow[from=1-1, to=1-2]
	\arrow[from=1-2, to=1-3]
	\arrow["{F_{\overline{C}}^*=0}"', from=1-2, to=2-2]
	\arrow[from=1-3, to=1-4]
	\arrow["{F_{\overline{C}}^*}", from=1-3, to=2-3]
	\arrow[from=1-4, to=1-5]
	\arrow["j"', hook, from=1-4, to=2-3]
	\arrow["\psi"', from=1-4, to=2-4]
	\arrow[from=2-1, to=2-2]
	\arrow[from=2-2, to=2-3]
	\arrow[from=2-3, to=2-4]
	\arrow[from=2-4, to=2-5]
\end{tikzcd}\]
Here $\psi: F_{\overline{C}}^*\Lie(\mG/\overline{C})\rightarrow \Lie(\mG/\overline{C})$ can be identified with the $p$-mapping of the restricted Lie algebra $\Lie(\mG/\overline{C})$. The map $j: F_{\overline{C}}^*\Lie(\mG/\overline{C})\cong F_{\overline{C}}^*R^1\bar{f}_*\mO_{\overline{\mX}}\rightarrow \overline{\mbH}_{\text{log-dR}}(\overline{\mX}/\overline{C})$ can be identified with the conjugate filtration on logarithmic de Rham cohomology and induces a short exact sequence\begin{equation}\label{eq:log-conjugate-filtration}
    0\rightarrow F_{\overline{C}}^*R^1\bar{f}_*\mO_{\overline{\mX}}\rightarrow \overline{\mbH}_{\text{log-dR}}(\overline{\mX}/\overline{C})\rightarrow F_{\overline{C}}^*\bar{f}_*\Omega_{\overline{\mX}/\overline{\mC}}(\log\Delta)\rightarrow 0.
\end{equation}

Moreover, the principal polarization $\lambda: \mX\rightarrow \mX^t$ induces a perfect alternating pairing (see \cite[Proposition~6.9]{lan2012toroidal})\[
\langle-,-\rangle_\lambda: \overline{\mbH}_{\text{log-dR}}(\overline{\mX}/\overline{C})\times \overline{\mbH}_{\text{log-dR}}(\overline{\mX}/\overline{C})\rightarrow \mO_{\overline{C}}.
\]Both $\bar{f}_*\Omega_{\overline{\mX}/\overline{\mC}}(\log\Delta)$
and $F_{\overline{C}}^*R^1\bar{f}_*\mO_{\overline{\mX}}$ are Lagrangian subbundles for this pairing. For convenience, write $E = \bar{f}_*\Omega_{\overline{\mX}/\overline{\mC}}(\log\Delta), L= F_{\overline{C}}^*R^1\bar{f}_*\mO_{\overline{\mX}}, H= \overline{\mbH}_{\text{log-dR}}(\overline{\mX}/\overline{C})$ and identify $\Lie(\mG/\overline{C})\cong E^\vee$.
Then, \begin{equation}\label{eq:p-map-kernel-cokernel-duality}
    \Ker(\psi)\cong E\cap L=E^\perp\cap L^\perp = (E+L)^\perp\cong (H/(E+L))^\vee\cong \Coker(\psi)^\vee,
\end{equation}which also gives\begin{equation}\label{eq:p-map-torsion-free-cokernel}
    (\Ker(\psi))^\vee\cong \Coker(\psi)^\text{tf},
\end{equation}
where $\Coker(\psi)^\text{tf}$ is the maximal torsion-free quotient.

Finally, the logarithmic Gauss--Manin connection $\nabla_{\text{log-GM}}$ on the logarithmic de Rham cohomology bundle $\overline{\mbH}_{\text{log-dR}}(\overline{\mX}_g/\mA_g^\tor)$ over $\mA_g^\tor$ induces a Kodaira--Spencer morphism (see \cite[Proposition~6.9]{lan2012toroidal})\[
\theta: s^*\Omega_{\mG_g/\mA_g^\tor}\rightarrow \Lie(\mG_g/\mA_g^\tor)\otimes \Omega_{\mA_{g}^\tor/k}(\log \mD_\infty),
\]which is symmetric and induces an isomorphism \[
\Omega_{\mA_g^\tor/k}(\log \mD_\infty) \cong \Sym^2(\Lie(\mG_g/\mA_g^\tor)^\vee).
\]In particular, the tangent bundle of $\mA_g$ satisfies\[
\mT_{\mA_g/k}\cong \Sym^2(\Lie(\mX_g/\mA_g)^\vee)^\vee.
\]

\subsection{Preliminaries on deformation theory}\label{sec:deformation-theory}
We study deformations of moduli morphisms mainly through the Hom scheme, whose existence is guaranteed by the following theorem.

\begin{theorem}[Grothendieck, \cite{Grothendieck1995Hilbert}]\label{thm:grothendieck-hom-scheme}
  Let $S$ be a Noetherian scheme, and let $X, Y$ be $S$-schemes of finite type. Assume that $X$ is flat and projective over $S$ and that $Y$ is quasi-projective over $S$. Then the functor\[\text{Sch}_S\rightarrow \text{Sets}\]
    \[T\mapsto \Hom_T(X\times_ST, Y\times_ST)\]
is represented by a separated $S$-scheme \(\underline{\Hom}_S(X, Y)\) that is locally of finite type and is an increasing union of quasi-projective $S$-schemes.
\end{theorem}

Let $C$ be a smooth irreducible curve over an algebraically closed field $k$ of characteristic $p>0$ with smooth compactification $\overline{C}$. Let $D\coloneq \overline{C}\setminus C$ and assume $D=\{s_1, \cdots, s_r\}$. Write $\mD_\infty = \cup_i\mD_i$ for the decomposition into irreducible divisors in $\mA_g^\tor$.

Consider the locally closed subscheme\begin{equation}\label{eq:hom-scheme-of-pairs}
\mbH\coloneq \underline{\Hom}((\overline{C}, D), (\mA_g^\tor, \mD_\infty))\coloneq \bigsqcup_{\mathbf{m}}\underline{\Hom}_{\mathbf{m}}(\overline{C}, \mA_g^\tor)\subset \underline{\Hom}(\overline{C}, \mA_g^\tor),
\end{equation}where $\underline{\Hom}_\mathbf{m}(\overline{C}, \mA_g^\tor)$ represents the functor\[
T\mapsto \{F: \overline{C}\times T\mapsto \mA_g^\tor; F^*\mD_i = \sum_jm_{ij}(s_j\times T)\text{ as effective Cartier divisors for every }i\}
\]for any non-negative integral matrix $\mathbf{m}=(m_{ij})$.

The degree decomposition is $\mbH=\bigsqcup_{d\geqslant 0}\mbH^d$. Here $\mbH^d$ parametrizes moduli morphisms of Hodge degree $\deg(\det(s^*\Omega_{\mG/\overline{C}}))=d$. So, 
$\mbH^d$ is an open and closed subscheme of $\mbH$.
Moreover, $\mA^\tor_g$ has an ample line bundle $\omega_{\mX_g/\mA_g}^{\otimes m}(-\mD_\infty')$. So, any morphism $\varphi: \overline{C}\rightarrow \mA_g^\tor$ such that $\varphi(\overline{C})\nsubseteq \mD_\infty$ satisfies\[
\deg(\varphi^*\omega_{\mX_g/\mA_g}^{\otimes m}(-\mD_\infty'))=md-\deg(\varphi^*\mD_\infty')\leqslant md.
\]Thus $\mbH^d\subseteq\mbH\cap \underline{\Hom}^{\leqslant md}(\overline{C}, \mA_g^\tor)$ is therefore a locally closed subscheme of $\underline{\Hom}^{\leqslant md}(\overline{C}, \mA_g^\tor)$. In particular, $\mbH^{d}$ is of finite type over $k$.

For any $[\varphi]\in \mbH(k)$, the tangent space satisfies \begin{equation}\label{eq:log-hom-tangent-space}
T_{[\varphi]}\mbH\cong H^0(\overline{C}, \varphi^*\mT_{\mA_g^\tor}(-\log \mD_\infty))\cong H^0(\overline{C}, \Sym^2(\Lie(\mG/\overline{C})^\vee)^\vee),\end{equation}
where $\mG/\overline{C}$ is the induced semi-abelian scheme. The set $\mbH(k)$ parametrizes the morphisms 
$\varphi: C\rightarrow \mA_{g}$ whose associated abelian schemes have bad reduction only at points of $D$.

We recall the definitions of rigidity.

\begin{definition}\label{def:local-and-infinitesimal-rigidity}
 Let $X, Y$ be flat schemes over a field $k$. Write $T_0\coloneq \spec(k[t]/(t^2))$.
\begin{enumerate}[label=\textup{(\arabic*)},leftmargin=*]
    
\item A morphism $f: X\rightarrow Y$ is infinitesimally rigid if every $k$-morphism $\mathfrak{f}: X\times_k T_0\rightarrow Y$ with $\mathfrak{f}|_{X}=f$ factors through $f$. In other words, $\mathfrak{f}=f\circ p$, where $p: X\times_kT_0\rightarrow X$ is the projection.

\item A morphism $f: X\rightarrow Y$ is locally rigid if for every irreducible curve $T$ over $k$, which need not be smooth, every morphism $\mathfrak{f}: X\times_kT\rightarrow Y$ with $\mathfrak{f}|_{X\times\{s\}}=f$ for some $s\in T(k)$ equals $f\circ\pr_X$.
\end{enumerate}
\end{definition}

Similarly, a morphism $\varphi\in \underline{\Hom}_\mathbf{m}((\overline{C}, D), (\mA_g^\tor, \mD_\infty))$
is locally rigid (resp. infinitesimally rigid) if for every smooth connected curve $S$ (resp. $T_0=\spec(k[t]/(t^2))$), every morphism $\Phi: \overline{C}\times S\rightarrow \mA_g^\tor$ with $\Phi_{|\overline{C}\times\{s\}}=\varphi$ for some $s\in S(k)$ and $\Phi^*\mD_i=\sum_jm_{ij}(s_j\times S)$ equals $\varphi\circ\pr_{\overline{C}}$.

If $T$ is a smooth connected scheme, any morphism $F:\overline{C}\times T\rightarrow \mA^\tor_g$ extending $C\times T\rightarrow \mA_g$ satisfies $\text{Supp}(F^*\mD_\infty)\subseteq D\times T$. Since $T$ is smooth and connected, $F^*\mD_i= \sum_jm_{ij}(s_j\times T)$ for some matrix $\mathbf{m}=(m_{ij})$. Thus, the local rigidity studied via $\mbH$ coincides with local rigidity for moduli morphisms $\varphi: \overline{C}\times T\rightarrow \mA^\tor_g$ extending $C\times T\rightarrow \mA_g$. The infinitesimal deformation theory is different. Let $\varphi: C\rightarrow \mA_g$ be nonconstant and let $\bar{\varphi}: \overline{C}\rightarrow \mA_g^\tor$ be its unique extension. For a local Artinian $k$-algebra $R$ with residue field $k$, one can define two deformation functors by\[
\text{Def}_{\bar{\varphi}}(R)=\{\Phi: \overline{C}\times_k\spec(R)\rightarrow \mA_g^\tor \mid \Phi_{|\overline{C}}=\bar{\varphi}\},
\]\[
\text{Def}^{\text{ext}}_{\bar{\varphi}}(R)=\{\Phi\in \text{Def}_{\bar{\varphi}}(R); \Phi_{C_R}\text{ factors through }\mA_g\}.
\]The universal property of open immersions implies that $\text{Def}_{\bar{\varphi}}(R)=\text{Def}^{\text{ext}}_{\bar{\varphi}}(R)$, which has tangent space $H^0(\overline{C}, \bar{\varphi}^*\mT_{\mA_g^\tor})$. We therefore use the definition in \eqref{eq:hom-scheme-of-pairs}.

A morphism $[\varphi]\in \mbH$ is infinitesimally rigid
if and only if $T_{[\varphi]}\mbH = 0$. By Bertini's theorem, $\varphi$
is locally rigid if and only if $\dim_{[\varphi]}\mbH= 0$.
In particular, if $C=\overline{C}$ is proper, $\mbH=\underline{\Hom}(C, \mA_g)$ parametrizes the usual deformations of moduli maps $\varphi:C\rightarrow \mA_g$.

Finally, the monoid generated by the absolute Frobenius $F_C$ acts on
$\mbH(k)$. Let $\varphi:(\overline{C},D)\to(\mA_g^\tor,\mD_\infty)$
be a modular morphism, and let $f:\mX\to C$ and $\mG\to\overline{C}$
be the associated abelian and semiabelian schemes, respectively.
Equip $\mX^{(p/C)}=F_C^*\mX$ with the pulled-back polarization and
the level basis obtained by multiplying the last $g$ vectors of the
pulled-back basis by $p^{-1}\bmod n$. We define $F_C\cdot\varphi$ to
be the unique extension of the resulting moduli map to $\overline{C}$.

Then $d\varphi=0$ if and only if $\varphi=\varphi'\circ F_{\overline{C}/k}$
for some $\varphi':\overline{C}^{(p/k)}\to\mA_g^\tor$. This is also
equivalent to $\mX\simeq\mY^{(p/C)}$ for some abelian scheme $\mY/C$.
Indeed, given such a factorization, let $\mX'/C^{(p/k)}$ be the abelian
scheme induced by $\varphi'$. Then $\mX\simeq F_{C/k}^*\mX'$. Since
$k$ is perfect, the natural projection $\pi_C:C^{(p/k)}\to C$ is an
isomorphism of schemes. As $F_C=\pi_C\circ F_{C/k}$, the abelian
scheme $\mY\coloneq(\pi_C^{-1})^*\mX'$ satisfies $F_C^*\mY\simeq\mX$.

Conversely, suppose that $\mX\simeq\mY^{(p/C)}$. Then
$\mX\simeq F_{C/k}^*(\pi_C^*\mY)$. The polarization descends along
$F_{C/k}$ by rigidity, and the level structure descends because
$F_{C/k}$ induces an equivalence on finite \'etale covers. Thus
$\varphi|_C$ factors through $F_{C/k}$ by the moduli property of
$\mA_g$. Since $\mA_g^\tor$ is proper, the resulting map
$C^{(p/k)}\to\mA_g$ extends uniquely to $\overline{C}^{(p/k)}$.
Hence $\varphi$ factors through $F_{\overline{C}/k}$.

In particular, the action on $\mbH(k)$ is compatible with Frobenius
pullback on abelian schemes over $C$.

Moreover, if $n\mid(p-1)$, then $\zeta_n\in\F_p$, and we may choose
a toroidal compactification defined over $\F_p$. For this choice,
$F_C\cdot\varphi$ is the composite
\[
\overline{C}\xrightarrow{F_{\overline{C}/k}}\overline{C}^{(p/k)}
\xrightarrow{\varphi^{(p/k)}}(\mA_g^\tor)^{(p/k)}
\xrightarrow{\sim}\mA_g^\tor,
\]
where the last isomorphism is induced by the $\F_p$-model.

\section{$\ell$-adic monodromy and local rigidity}\label{sec:ell-adic-monodromy-and-local-rigidity}

\subsection{Background on $\ell$-adic local systems and monodromy groups}\label{sec:ell-adic-monodromy-background}

\subsubsection{Tame fundamental group}\label{sec:tame-fundamental-group}

Let $C$ be a smooth connected curve with smooth compactification $\overline{C}$ over an algebraically closed field $k$ of characteristic $p>0$. 
Let $f: D\rightarrow C$ be a finite \'etale morphism. We say that $f$ is tamely ramified if for every point $x'$ in the Galois closure $D'$ of $D/C$ lying over some $x\in \overline{C}\setminus C$, the wild inertia group $P_{x'}$ is trivial. Here $P_{x'}\unlhd I_{x'}$ is a group of $p$-power order such that $I_{x'}/P_{x'}$ has order coprime to $p$.

The category of tamely ramified covers \[
\textbf{F\'Et}^t(C)\subset \textbf{F\'Et}(C)
\]is  a Galois subcategory. Fix a geometric point $y\in C$. The inclusion of categories corresponds to a natural surjection of profinite groups\[
\etpi(C, \bar{y})\twoheadrightarrow \tamepi(C, \bar{y}).
\]We call $\tamepi(C, \bar{y})$ the tame fundamental group of $C$. It can be identified with\[
\tamepi(C, \bar{y})\cong \etpi(C, \bar{y})/\overline{\langle\langle P_x, x\in \overline{C}\setminus C \rangle\rangle}.
\]

More generally, let $X$ be a connected, separated scheme of finite type over $k$. Let $f: Y\rightarrow X$ be a finite \'etale cover. We say that $f$ is tamely ramified if for every morphism $$h: C\rightarrow X$$ from a smooth connected curve, the pullback\[
h': C\times_XY\rightarrow C
\]is tamely ramified. Fixing a geometric point $\bar{y}\in X$, one can define the tame fundamental group of $X$ to be\[
\tamepi(X, \bar{y})\cong \etpi(X, \bar{y})/\overline{\langle\langle h_*(P_x), x\in \overline{C}\setminus C, h:C\rightarrow X \rangle\rangle}.
\]Then the equivalence\[
\textbf{F\'Et}(X)\cong \textbf{FinSet}_{\etpi(X, \bar{y})}
\]restricts to an equivalence\[
\textbf{F\'Et}^t(X)\cong \textbf{FinSet}_{\tamepi(X, \bar{y})},
\] which shows that $\textbf{F\'Et}^t(X)$ is a Galois category with fibre automorphism group ${\tamepi(X, \bar{y})}$.

\begin{remark}\label{rem:curve-and-divisor-tameness}
The tameness introduced in this section is sometimes called curve tameness. If $X$ has a smooth compactification $X\hookrightarrow \overline{X}$ such that $D\coloneq \overline{X}\setminus X$ is a normal crossings divisor, we can also define a finite \'etale cover $Y\rightarrow X$ to be tamely ramified if the discrete valuations associated to the generic points $\eta_i$ of $D$ are tamely ramified in $K(Y)/K(X)$, i.e., $P_{y} = \{1\}$ for any $y$ over $\eta_i$. These two definitions are equivalent by \cite[Theorem~1.1]{KerzSchmidt2010}.    
\end{remark}

We will use the following facts about tame fundamental groups.

\begin{theorem}[\cite{EsnaultShustermanSrinivas2022}, Proposition~3.1]\label{thm:tame-fundamental-group-finitely-generated}
    Let $X$ be a smooth quasi-projective variety over $k$. Then $\tamepi(X, \bar{x})$ is topologically finitely generated.
\end{theorem}

\begin{theorem}[\cite{jovinelly2026freecurvesfundamentalgroups}, Theorem~A.1]\label{thm:tame-kunneth-smooth}
    Let $X, Y$ be two smooth varieties over $k$. Then the natural map\[
    \tamepi(X\times Y, (\bar{x}, \bar{y}))\rightarrow \tamepi(X, \bar{x})\times \tamepi(Y, \bar{y}) 
    \]corresponding to the functor\[
    \textbf{F\'Et}^t(X)\times \textbf{F\'Et}^t(Y)\rightarrow \textbf{F\'Et}^t(X\times Y), (U, V)\mapsto U\times V
    \]is an isomorphism.
\end{theorem}

We now want to extend de Jong's result to non-smooth case.

\begin{lemma}\label{lem:tame-fundamental-group-dense-open}
    Let $T$ be a normal and integral variety over $k$. Let $j: U\hookrightarrow T$ be a nonempty open immersion. Then $j$ induces a surjection\[
    j_*:\tamepi(U, \bar{t})\twoheadrightarrow \tamepi(T, \bar{t})
    \]for every geometric point $t\in U$.
\end{lemma}

\begin{proof}

It suffices to show that if $T'\rightarrow T$ is a connected finite tame cover, then $U'\coloneq T'\times_TU$ is also a connected finite tame cover of $U$. Since $T$ is normal and $T'$ is finite \'etale over $T$, $T'$ is normal. Since it is connected, $T'$ is irreducible.
As an open subscheme of $T'$, $U'$ is also irreducible. 
\end{proof}

\begin{theorem}\label{thm:tame-kunneth-normal-factor}
Let $X$ be a smooth variety and $Y$   an integral and normal variety over an algebraically closed field $k$. Then the natural map\[
    \tamepi(X\times Y, (\bar{x}, \bar{y}))\rightarrow \tamepi(X, \bar{x})\times \tamepi(Y, \bar{y}) 
    \]corresponding to the functor\[
    \textbf{F\'Et}^t(X)\times \textbf{F\'Et}^t(Y)\rightarrow \textbf{F\'Et}^t(X\times Y), (U, V)\mapsto U\times V
    \]is an isomorphism.
\end{theorem}

\begin{proof}
Let $j: U\hookrightarrow Y$ be the smooth locus of $Y$, which is a nonempty open subscheme of $Y$. We fix the geometric points $\bar{x}\in X, \bar{y}\in U$ and write $\tamepi(Z)$ for $\tamepi(Z, \bar{z})$ if the geometric point of $Z$ is fixed.
    
Lemma~\ref{lem:tame-fundamental-group-dense-open} implies that there is a surjection\[
    \beta: \tamepi(X\times U)\twoheadrightarrow \tamepi(X\times Y).
    \]

Write $i_1: X\cong X\times \{y\}\rightarrow X\times Y$ and $i_2: Y\cong \{x\}\times Y\rightarrow X\times Y$ for the induced sections, which give two morphisms\[
\alpha_1: \tamepi(X)\rightarrow \tamepi(X\times Y),
\]\[
\alpha_2: \tamepi(Y)\rightarrow \tamepi(X\times Y).
\]Theorem~\ref{thm:tame-kunneth-smooth} and Lemma~\ref{lem:tame-fundamental-group-dense-open} imply there is a commutative diagram
\[\begin{tikzcd}
	{\tamepi(X)\times \tamepi(U)} && {\tamepi(X\times U)} \\
	\\
	{\tamepi(X)\times \tamepi(Y)} && {\tamepi(X\times Y)}
	\arrow["\cong", from=1-1, to=1-3]
	\arrow["{\text{id}\times j_*}", two heads, from=1-1, to=3-1]
	\arrow[from=1-1, to=3-3]
	\arrow["\beta", two heads, from=1-3, to=3-3]
	\arrow[dashed, from=3-1, to=3-3]
\end{tikzcd}\]
The images of $\alpha_1$ and $\alpha_2$ commute in $\tamepi(X\times Y)$, so there is a well-defined morphism\[
\psi: \tamepi(X)\times \tamepi(Y)\rightarrow \tamepi(X\times Y).
\]
$\psi$ is surjective obviously. And the natural map\[
\varphi: \tamepi(X\times Y)\rightarrow \tamepi(X)\times \tamepi(Y)
\]induced by the functor \[
    \textbf{F\'Et}^t(X)\times \textbf{F\'Et}^t(Y)\rightarrow \textbf{F\'Et}^t(X\times Y), (U, V)\mapsto U\times V
    \]clearly satisfies \[
    \varphi\circ\psi=\text{id}.
    \]So, $\psi$ is injective and hence an isomorphism.
\end{proof}

Let $X$ be a smooth variety over $k$ and let
$\V_\ell$ be an $\ell$-adic local system over $X$ with $\ell\neq p$, corresponding to a representation\[
\rho_\ell: \etpi(X, \bar{x})\rightarrow \GL((\V_\ell)_{\bar{x}}).
\]We say that $\V_\ell$ (or $\rho_\ell$) is tame if $\rho_\ell$ factors through $\tamepi(X, \bar{x})$. This is equivalent to requiring that for any $h: C\rightarrow X$, where $C$ is a smooth curve, $\rho_\ell(P_x)=\{1\}$ for any $x\in \overline{C}\setminus C$. In particular, $\V_\ell$ is tame if $h^*\V_{\ell}$ is tame over $C$ for any $h: C\rightarrow X$.

\begin{lemma}\label{lem:tameness-criteria}
    Let $$\rho_\ell: \etpi(X, \bar{x})\rightarrow \GL((\V_\ell)_{\bar{x}})$$ be an $\ell$-adic representation. Then $\rho_l$ is tame in the following three cases.\begin{enumerate}[label=\textup{(\arabic*)},leftmargin=*]
    \item $X$ is proper;
\item $h^*\V_\ell$ has unipotent local monodromy (i.e., $\rho_\ell\circ h_*(I_x)$ is unipotent) at the points of $\overline{C}\setminus C$ for any $h: C\rightarrow X$;
\item $p>2g+1$ if the characteristic polynomial of every $\rho_\ell(\sigma), \sigma\in P_x$, has rational coefficients.\end{enumerate}
\end{lemma}

\begin{proof}
\begin{enumerate}[label=\textup{(\arabic*)},leftmargin=*]
\item Let $h: C\rightarrow X$ be a morphism. Since $X$ is proper, it factors as \[
C\hookrightarrow \overline{C}\rightarrow X.
\]So, $\rho_\ell\circ h_*: \etpi(C, \bar{y})\rightarrow \GL((\V_\ell)_{\bar{y}})$ factors through\[
\etpi(\overline{C}, \bar{y})\cong \etpi(C, \bar{y})/\overline{\langle\langle I_x, x\in \overline{C}\setminus C \rangle\rangle}.
\]$\rho_\ell\circ h_*$ then factors through $\tamepi(C, \bar{y})$.

\item Let $x\in \overline{C}\setminus C$.
As $P_x\subseteq I_x$, any $\gamma\in \rho_\ell(P_x)$ is unipotent. On the other hand, $P_x$ is a pro-$p$ group. So, $\gamma$ has a finite $p$-power order as $\ell\neq p$. As a finite-order unipotent action must be the identity, $\rho_\ell(P_x)=\{I\}$ is trivial.

\item Suppose $\rho_\ell(P_x)$ is nontrivial and let $\rho_\ell(\sigma)\in \rho_\ell(P_x)$ be an element of order $p$. Let $\chi_\sigma(T)$ be the characteristic polynomial of $\rho_\ell(\sigma)\in \GL_{2g}(\Q_\ell)$. The polynomial $\chi_\sigma$ has rational coefficients by assumption. Since $\rho_\ell(\sigma)$ has order $p$ and is nontrivial, it has an eigenvalue that is a primitive $p$-th root of unity $\zeta_p$. Thus $\chi_\sigma(\zeta_p)=0$, so the minimal polynomial of $\zeta_p$ over $\Q$ divides $\chi_\sigma$:\[
\Phi_p(T) = 1+ T+\cdots +T^{p-1}.
\]Since $$\deg(\chi_\sigma) = 2g< p-1 = \deg(\Phi_p)$$ by assumption, this is a contradiction.

\end{enumerate}
\end{proof}

\subsubsection{$\ell$-adic local systems}\label{sec:ell-adic-local-systems}

Let $S$ be a geometrically connected scheme over a field $k$ of characteristic $p>0$ and let $f: \mX\rightarrow S$ be an abelian scheme of dimension $g$. Let $\ell\neq p$ be a prime number. Then $R^1f^{\et}_*\underline{\Q_\ell}$ is an $\ell$-adic local system of rank $2g$ over $S$ and corresponds to a representation\[
\rho_\ell: \etpi(S, \bar{s})\rightarrow\GL_{2g}(\Q_\ell).
\]
We use $G_{\ell}(\mX/S)$ to denote the Zariski closure of $\rho_\ell(\etpi(S, \bar{s}))$ in $\GL_{2g, \Q_\ell}$ and use $G^\circ_\ell(\mX/S)$ to denote the neutral component of $G_\ell(\mX/S)$. $G_\ell$ is called the algebraic $\ell$-adic monodromy group and $G_\ell^\circ$ is called the connected algebraic $\ell$-adic monodromy group. Let $\bar{k}$ be the algebraic closure of $k$. We follow the notation in \cite{Kedlaya2022Companions} to denote $\overline{G}_\ell(\mX/S)\coloneq G_\ell(\mX_{\bar{k}}/S_{\bar{k}})$ (resp. $\overline{G}_\ell^\circ(\mX/S)\coloneq G_\ell^\circ(\mX_{\bar{k}}/S_{\bar{k}})$). We call these the geometric monodromy groups.

We use the following terminology for irreducibility.

\begin{definition}\label{def:irreducibility-of-local-systems}
    Let $\V_\ell$ be  an $\ell$-adic local system over a normal and integral scheme $S$ over a field $k$. 
We say that $\V_\ell$ is \begin{enumerate}[label=\textup{(\arabic*)},leftmargin=*]
\item strongly irreducible if for any finite \'etale cover $S'\rightarrow S$, $(\V_\ell)_{S'}$ is irreducible;

\item geometrically irreducible if $(\V_\ell)_{\bar{k}}$
is irreducible;

\item absolutely irreducible if $\V_\ell\otimes_{\Q_\ell}\overline{\Q}_\ell$ is irreducible.
\end{enumerate}
\end{definition}

\begin{remark}\label{rem:irreducibility-of-coefficient-objects}
In \cite[Remark~2.27]{Kedlaya2022Companions}, Kedlaya defined a coefficient object $\mE$ over a scheme $S$ over a finite field $\F_q$ to be absolutely irreducible if it remains irreducible after any finite field extension $k'/\F_q$. Kedlaya also pointed out that absolute irreducibility in his sense is equivalent to geometric irreducibility. In this paper, we use the definition given above. We will recall this in the proof of Theorem~\ref{thm:strong-irreducibility-tate-module}.
    
\end{remark}

\begin{theorem}\label{thm:extension-of-generic-homomorphisms}
  Let $\mA,\mB$ be abelian schemes over a normal and integral scheme $S$. Let $\eta$ be the generic point of $S$. Then $\Hom_{K(S)}(\mA_\eta, \mB_\eta)\cong \Hom_S(\mA, \mB)$. 
\end{theorem}

\begin{proof}
  Suppose the Hom functor \[T\rightarrow \Hom_T(\mA_T, \mB_T), T\in \text{Sch}_S\]
is represented by $\underline{\Hom}_S(\mA, \mB)$. As discussed in \cite{extend_hom_of_ab_sch}, every connected component of $\underline{\Hom}_S(\mA, \mB)$ that dominates $S$ is finite \'etale over $S$ because $S$ is normal. We want to show that $\Hom_{K(S)}(\mA_\eta, \mB_\eta)\cong \Hom_S(\mA, \mB)$, or equivalently, that \[\text{Hom}_S(\mA, \mB)(S)\rightarrow \text{Hom}_S(\mA, \mB)(\eta)\] is a bijection. The following claim suffices.

\textbf{Claim}: Let $X\rightarrow S$ be a finite morphism with $X$ integral and $S$ normal and integral. Let $\eta$ be the generic point of $S$. Then every generic section $s: \eta\rightarrow X$ extends uniquely to a global section $\widetilde{s}: S\rightarrow X$. 

Indeed, since $S$ is connected, every global section $S\rightarrow \underline{\Hom}_S(\mA, \mB)$ will map $S$ to a connected component that dominates $S$. Since every component is finite \'etale over $S$, reducedness will be preserved along smooth morphisms (see \cite[\href{https://stacks.math.columbia.edu/tag/033B}{Tag 033B}]{stacks-project}).

Now we prove the claim. The generic section $s:\eta\rightarrow X$ implies that $f: X\rightarrow S$ is dominant. Since $f:X\rightarrow S$ is dominant and finite, we have $f^{-1}(\eta)=\{\xi\}$, where $\xi$ is the generic point of $X$. Indeed, it suffices to show the generic fibre is irreducible. As a finite morphism is affine, we can choose affine open subsets $U=\spec(A), V=\spec(B)$ with $U\subseteq S, V\subseteq X$ such that $f: V\rightarrow U$ is dominant. As $f$ is dominant, $A\hookrightarrow B$ is an injection of integral domains. So, $B\otimes_AK$ will also be a domain, with $K=\text{Frac}(A)$. 

The composition $k(\eta)\overset{f^*}{\rightarrow} k(\xi)\overset{s^*}{\rightarrow} k(\eta)$ will then be an isomorphism as $f\circ s=id$, and so $f$ is birational. By Zariski's main theorem, $f$ must be an isomorphism, and the generic section $s$ extends to a global section, namely $\widetilde{s}:=f^{-1}$.
\end{proof}

Furthermore, if $S$ is a normal integral scheme of finite type over a finite field $\F_q$, then $\rho_\ell$ is known to be semisimple by the Tate isogeny theorem for function fields, proved by Zarhin when $p>2$ (\cite{Zarhin1976}) and Mori when $p=2$ (\cite{Mori1978}), and\begin{equation}\label{eq:tate-endomorphism-centralizer}
\End_K(\mX_K)\otimes \Q_\ell= \End_{G_\ell}(V_\ell(\mX_K))
\end{equation}for all primes $\ell\neq p$ by Theorem~\ref{thm:extension-of-generic-homomorphisms}.

In particular, $G_\ell^\circ$ is reductive and $\overline{G}^\circ_\ell$ is semisimple by \cite[Corollary~1.3.9]{Deligne1980WeilII}. On the other hand, there exists a commutative diagram
\[\begin{tikzcd}
	0 & {\overline{G}_\ell} & {WG_\ell} & \Z & 0 \\
	0 & {\overline{G}_\ell} & {G_\ell} & {G_\ell/\overline{G}_\ell} & 0
	\arrow[from=1-1, to=1-2]
	\arrow[from=1-2, to=1-3]
	\arrow["{=}", from=1-2, to=2-2]
	\arrow[from=1-3, to=1-4]
	\arrow[from=1-3, to=2-3]
	\arrow[from=1-4, to=1-5]
	\arrow[from=1-4, to=2-4]
	\arrow[from=2-1, to=2-2]
	\arrow[from=2-2, to=2-3]
	\arrow[from=2-3, to=2-4]
	\arrow[from=2-4, to=2-5]
\end{tikzcd}\]Here $WG_\ell=\overline{G}_\ell\rtimes \Z$ is the algebraic group extended from the Weil group $W(S) = \etpi(S)\rtimes\Z$. So, the induced map $\Z\rightarrow {G_\ell/\overline{G}_\ell}$ is also Zariski dense and ${G_\ell/\overline{G}_\ell}$ is commutative.
In particular, the induced embedding $\overline{G}_\ell^\circ\subseteq G_\ell^\circ$ also has a commutative quotient. So, $(G^\circ_\ell)^\der\subseteq \overline{G}_\ell^\circ$. On the other hand, since $\overline{G}_\ell^\circ$ is semisimple, $\overline{G}_\ell^\circ= (\overline{G}_\ell^\circ)^\der\subseteq (G_\ell^\circ)^\der\subseteq \overline{G}_\ell^\circ$. So, $(G^\circ_\ell)^\der = \overline{G}_\ell^\circ$.

Finally, we note that \begin{equation}\label{eq:geometric-endomorphisms-centralizer}
  \End_{\bar{K}}(\mX_{\bar{K}})\otimes \Q_\ell= \End_{G^\circ_\ell}(V_\ell(\mX_K)).
\end{equation}Indeed, let $K'/K$ be a finite extension such that $\End_{\bar{K}}(\mX_{\bar{K}})=\End_{K'}(\mX_{K'})$ and let $L/K'$ be another finite extension such that the Zariski closure of $\rho_\ell(\Gal(K^s/L))$
is connected. Since $\Gal(K^s/L)\subseteq \Gal(K^s/K)$ has finite index, the connected groups satisfy $G_\ell^\circ=G_\ell^\circ(\mX_L/L)$. So,\[
\End_{\bar{K}}(\mX_{\bar{K}})
\otimes \Q_\ell=\End_{L}(\mX_L)\otimes \Q_\ell=\End_{G_\ell^\circ}(\V_\ell).
\]

\begin{theorem}\label{thm:strong-irreducibility-tate-module}
Let $S$ be an integral normal scheme of finite type over $\overline{\F}_p$ (or a finite field $\F_q$) and let $K\coloneq K(S)$ be its function field. If $\End_{\bar{K}}(\mX_{\bar{K}})=\Z$, then the $\ell$-adic local system $R^1f^\et_*\underline{\Q_\ell}$ is absolutely irreducible and strongly irreducible.
\end{theorem}

We give two proofs of this theorem.

\begin{proof}[Zarhin's proof when $p>2$]
If $p>2$, the result follows from \cite[Theorem~1.1]{Zarhin2013Homomorphisms}, where the strong irreducibility is clear by Theorem~\ref{thm:extension-of-generic-homomorphisms} and the fact that $\End_k(X)$ is an \'etale group scheme over $k$ for a general abelian variety over $k$.
\end{proof}

\begin{proof}
 For general $p$, suppose $f: \mX\rightarrow S$ can be defined over a finite field $\F_q$. We still use $f: \mX\rightarrow S$ to denote this model and let $\V_\ell\coloneq R^1f^\et_*\underline{\Q_\ell}$. Then the Tate isogeny theorem implies that \[
    \End_K(\mX_K)^0\otimes \Q_\ell\cong\End_{G_\ell}(\V_\ell) \cong \Q_\ell. 
    \]So, the semisimple representation $\V_\ell$ is absolutely irreducible. 

   To show the $\ell$-adic local system restricted to $S_{\overline{\F}_p}$ is strongly irreducible, we first show that if $\End_{\bar{K}}(\mX_{\bar{K}})=\Z$, then $\End_{\overline{G}_\ell}(\V_\ell)=\Q_\ell$. By the preceding discussion, $G_\ell^\circ$ is reductive with $\overline{G}_\ell^\circ=(G_\ell^\circ)^\der$. So, \begin{equation}\label{eq:connected-monodromy-and-center}
        G_\ell^\circ = \overline{G}_\ell^\circ\cdot Z(G_\ell^\circ)^\circ
    \end{equation}by the structure theorem of reductive groups. On the other hand, $Z(G_\ell^\circ)\subseteq \End_{G_\ell^\circ}(\V_\ell)=\Q_
    \ell$. So, $Z(G_\ell^\circ)\subseteq \G_m\cdot \text{Id}$. So, $\End_{\overline{G}_\ell^\circ}(\V_\ell)=\End_{G_\ell^\circ}(\V_\ell)=\Q_\ell$, and it follows that $\End_{\overline{G}_\ell}(\V_\ell)=\Q_\ell$.

Then it suffices to show that if $S'/S_{\overline{\F}_p}$ is a finite \'etale cover with function field $K'$, then one still has $\End_{\bar{K}'}(\mX_{\bar{K}'})=\Z$. Indeed, choose a finite field $\F_{q'}$ over which $S'/S_{\overline{\F}_p}$ can be defined. So, $G_\ell^\circ(S) = G_\ell^\circ(S')$ as $S'/S$ is a finite \'etale cover. By \eqref{eq:geometric-endomorphisms-centralizer} again, $\End_{\bar{K}'}(\mX_{\bar{K}'})\otimes \Q_\ell=\End_{G_\ell^\circ(S')}(\V_\ell)=\Q_\ell$, and the theorem follows.
    
\end{proof}

\begin{remark}\label{rem:endomorphisms-level-and-field-of-definition}
\begin{enumerate}[label=\textup{(\arabic*)},leftmargin=*]
\item This also proves \cite[Theorem~1.1 (1)]{Zarhin2013Homomorphisms} for any $p>0$.

\item If $\mX$ has a level-$n$-structure $\mX[n](K^s)\cong \underline{\Z/n\Z}^{2g}$ with $n\geqslant 3, (n,p)=1$, then\[
\End_S(\mX)\cong \End_K(\mX_K)\cong \End_{\bar{K}}(\mX_{\bar{K}})
\]by \cite[Theorem~2.4]{SILVERBERG1992253}.

\item The theorem fails if $S$ is only defined over an algebraically closed field $F$. Indeed, consider an abelian variety $X$ over an algebraically closed field $F$ such that $\End_{F}X=\Z$. Then $\End_{\overline{F(t)}}(X_{\overline{F(t)}})=\Z$ also. But $X_{F(t)}$ clearly has a trivial $\ell$-adic local system over $F$.

\end{enumerate}
\end{remark}

\subsection{Foliation structure and local rigidity}\label{sec:newton-foliations-and-rigidity}

Let $\mA_{g}\coloneq \mA_{g,n,k}$ for some $n\geqslant 3$ as before. 

\subsubsection{Foliations and local rigidity}\label{sec:central-and-isogeny-leaves}

The Newton strata of $\mA_g$ admit a foliation structure given by products of central leaves and isogeny leaves. We refer readers to \cite{oort_foliations_2007} for details. We recall the following structure theorem.

\begin{theorem}[Oort, \cite{oort_foliations_2007} Theorem~5.3]\label{thm:oort-foliation}
Let $k$ be an algebraically closed field of characteristic $p>0$.
Let $W$ be an irreducible component of an open Newton stratum $\mathcal{W}_\xi^\circ(\mA_g)$. Then there exist integral schemes $T, J$ of finite type over $k$, and a finite surjective $k$-morphism\[
\Phi: T\times J\twoheadrightarrow W
\]such that \[
\forall u\in J(k), \Phi(T\times\{u\}) \text{ is a central leaf in }W,
\]and any central leaf  in $W$ can be obtained in this way. And\[
\forall t\in T(k), \Phi(\{t\}\times J) \text{ is an isogeny leaf in }W,
\]and any isogeny leaf  in $W$ can be obtained in this way.

\end{theorem}

\begin{remark}\label{rem:monodromy-of-central-leaves}
If $\xi$ is not supersingular, then $\mW^\circ_\xi$ and any central leaf $\mC(x)\subset \mW^\circ_\xi$ are indeed geometrically irreducible by \cite{ChaiOort2011} and have large $\ell$-adic monodromy     $\Sp_{2g, \Q_\ell}$ by \cite{chai2005monodromy}.
\end{remark}

For the completeness of this paper, we provide proof for the following well-known fact (see \cite{cheng2026nonliftabilityfamiliesabelianvarieties} for example).

\begin{lemma}\label{lem:trivial-monodromy-isogeny-leaf}
Let $k$ be an algebraically closed field  of characteristic $p>0$.   Let $Z$ be a normal and integral  variety over $k$ with a morphism $f: Z\rightarrow \mA_{g,k}$. Suppose the induced $\ell$-adic monodromy group of $Z$ is trivial.  Then $f(Z)$ is contained in some isogeny leaf.
\end{lemma}

\begin{proof}
Suppose $f: Z\rightarrow \mA_g$ can be defined over some finitely generated field $k_0$. We still use $f: Z\rightarrow \mA_{g, k_0}$ to denote this model. Let $\mX/Z$ be the induced abelian scheme. Let $K_0=K(Z)$ be the function field. Let $\eta\in Z$ be the generic point and $z\in Z(k_0)$ a $k_0$-point. The co-specialization map gives a natural commutative diagram of groups

\[\begin{tikzcd}
	{\etpi(Z, \bar{\eta})} & {\GL(V_\ell\mX_\eta)} \\
	{\etpi(Z, \bar{z})} & {\GL(V_\ell\mX_z)}
	\arrow["{\rho_\ell}", from=1-1, to=1-2]
	\arrow[from=1-1, to=2-1]
	\arrow["\cong", from=1-2, to=2-2]
	\arrow["{\rho_\ell}"', from=2-1, to=2-2]
\end{tikzcd}\]

By assumption, $\rho_\ell(\etpi(Z_k))=\{1\}$. Since there is a natural surjection $\etpi(Z_k)\twoheadrightarrow\etpi(Z_{\bar{k}_0})$, $\rho_\ell(\etpi(Z_{\bar{k}_0}))=\{1\}$.
So, the diagram is equivalent to 
\[\begin{tikzcd}
	{\Gal(k_0^s/k_0)} & {\GL(V_\ell\mX_\eta)} \\
	{} & {\GL(V_\ell\mX_z)}
	\arrow["{\rho_\ell}", from=1-1, to=1-2]
	\arrow["{\rho_\ell}"', from=1-1, to=2-2]
	\arrow["\cong", from=1-2, to=2-2]
\end{tikzcd}\]

and also
\[\begin{tikzcd}
	{\Gal(K_0^s/K_0)} & {\GL(V_\ell\mX_\eta)} \\
	{} & {\GL(V_\ell(\mX_z\otimes K_0))}
	\arrow["{\rho_\ell}", from=1-1, to=1-2]
	\arrow["{\rho_\ell}"', from=1-1, to=2-2]
	\arrow["\cong", from=1-2, to=2-2]
\end{tikzcd}\]

So, there is an isomorphism $V_\ell\mX_{\eta}\rightarrow V_\ell(\mX_z\otimes K)$ as $\Gal(K_0^s/K_0)$-modules. By the Tate isogeny theorem again, there exists a $K_0$-isogeny \[
\varphi: \mX_\eta\rightarrow (\mX_z)_{K_0}.
\]
We now base change along  $k/k_0$ and consider the isogeny $\varphi$ over $K=K_0k$ so that $K/k$ is a regular extension.
By the theory of $K/k$-trace (see \cite{Conrad2006ChowsKA}), there exists an abelian variety $B/k$ with an isogeny\[
\tau: (B_0)_K\rightarrow \mX_K
\]such that $\Ker(\tau)$ is local-local. $\tau$ then also extends to an isogeny\[
\tilde{\tau}: (B_0)\times_kZ\rightarrow \mX
\]such that $\Ker(\tilde{\tau}_s)$ is local-local everywhere. In particular, $\varphi(Z)$ lies in some isogeny leaf by definition.

\end{proof}

\begin{theorem}\label{thm:product-family-isogeny-leaf}
Let $k=\overline{\F}_p$.  Let $S$ be a smooth variety over $k$ with function field $K$ and $T$ a  normal and integral variety over $k$.  Let $\varphi: S\times T\rightarrow \mA_g$ be a morphism with the induced abelian scheme $\mX$ over $S\times \{x_0\}$ for some $x_0\in T(k)$ satisfying $\End_{\bar{K}}(\mX_{\bar{K}})=\Z$. Then $\varphi(\{x_1\}\times T)$ is contained in some isogeny leaf in $\mA_{g, \Omega}$ for any $x_1\in S(\Omega)$, where $\Omega$ is an algebraically closed field.
\end{theorem}

\begin{proof}
 Since we are assuming a level-$n$ structure on the universal abelian scheme $\pi:\mX_g\rightarrow \mA_g$, the $\ell$-adic local system $\V_\ell\coloneq R^1\pi^\et_*\underline{\Q_\ell}$ is tame by Lemma~\ref{lem:tameness-criteria}.

    So, $\varphi$ induces a natural morphism by Theorem~\ref{thm:tame-kunneth-normal-factor}\[
\rho_\ell:\tamepi(S, \bar{x}_1)\times \tamepi(T, \bar{x}_0)\rightarrow \GL_{2g}(\Q_\ell).
    \]
By Theorem~\ref{thm:strong-irreducibility-tate-module}, the hypothesis $\End_{\bar{K}}(\mX_{\bar{K}})=\Z$ makes $(\V_\ell)_{|S\times\{x_0\}}$ absolutely irreducible. Since the two factors commute, the image of $\tamepi(T,\bar{x}_0)$ acts by scalars. It also preserves the symplectic pairing, so the scalars are $\pm I$. Choose a prime power $\ell^r>2$ dividing $n$. The full level-$n$ structure makes the image trivial modulo $\ell^r$, which excludes $-I$. The restriction of the $\ell$-adic local system to $\{x_1\}\times T$ is therefore trivial, so its image in $\mA_{g,\Omega}$ lies in an isogeny leaf by Lemma~\ref{lem:trivial-monodromy-isogeny-leaf}.

\end{proof}

We postpone the definitions of the $p$-rank locus and almost ordinary abelian varieties to a later section, and first state our result.

\begin{corollary}\label{cor:ordinary-almost-ordinary-local-rigidity}
Let $g\geqslant 2$. Let $C$ be a smooth irreducible curve with function field $K$ over $\overline{\F}_p$ and let
$\varphi: C\rightarrow \mA_g$
be a morphism whose induced abelian scheme $\mX/C$ satisfies $\End_{\bar{K}}(\mX_{\bar{K}})=\Z$ and $\mX_K$ has $p$-rank greater than $g-2$. Then $\varphi$ is locally rigid. So, $\dim_{[\varphi]}\underline{\Hom}((\overline{C}, \overline{C}\setminus C), (\mA_g^\tor, \mD_\infty)) = 0$.

\end{corollary}

\begin{proof}
 Positive-dimensional isogeny leaves occur only when the $p$-rank is less than $g-1$.
\end{proof}

\subsubsection{A counter-example}\label{sec:continuous-failure-of-finiteness}
In this section, we show that Corollary~\ref{cor:ordinary-almost-ordinary-local-rigidity} fails when one drops the $p$-rank condition.

We will use the following three Lefschetz-type theorems throughout the paper.

\begin{theorem}\label{thm:lefschetz-etale-fundamental-group}
Let $k$ be an algebraically closed field. Let $X$ be an integral projective variety of dimension $d\geqslant2$. Let $U\subset X$ be a normal open dense subscheme with $\codim_X(X\setminus U)\geqslant 2$. Let $C=X\cap H_1\cap\cdots\cap H_{d-1}$ be a sufficiently ample complete hyperplane section  such that $C$ is smooth, irreducible and satisfies $C\subset U$. Then the natural morphism\[
\etpi(C, \bar{c})\twoheadrightarrow \etpi(U, \bar{c})
\] is surjective.

\end{theorem}

\begin{proof}
 It suffices to show that for every connected finite \'etale cover \(\pi:U'\to U\), the base change \(C':=U'\times_U C\) is connected.

Since \(U\) is normal and integral, and \(\pi\) is finite étale, \(U'\) is normal. As \(U'\) is connected, it is integral. In particular, \(K(U')/K(U)\) is a finite separable field extension.

Let \(Y\) be the normalization of \(X\) in \(K(U')\). Then there is a finite surjective morphism
\[
\pi':Y\longrightarrow X,
\]
and \(Y\) is a normal integral projective variety. Moreover, since normalization commutes with restriction to open subschemes and \(U'\) is normal, we have
\[
Y\times_X U\cong U'.
\]
Consequently, as \(C\subset U\),
\[
(\pi')^{-1}(C)
=Y\times_X C
\cong U'\times_U C=C'.
\]

Write \(C=H_1\cap\cdots\cap H_{d-1}\), where the \(H_i\) are ample effective Cartier divisors on \(X\). Since \(\pi'\) is surjective,
\[
\dim\pi'(Y)=d>d-1.
\]
It follows from \cite[Theorem~A.3]{esnault2015simply} that
\[
(\pi')^{-1}(H_1\cap\cdots\cap H_{d-1})
\]
is connected. Hence \(C'\) is connected, as desired. 
\end{proof}

\begin{remark}\label{rem:lefschetz-connectedness-on-normal-varieties}
If $X$ is furthermore normal, one may avoid invoking \cite[Theorem~A.3]{esnault2015simply}
by inductively applying the classical connectedness theorem for effective
ample divisors on normal integral projective varieties over an
algebraically closed field, together with Bertini's theorem.
\end{remark}

\begin{theorem}\label{thm:lefschetz-tame-fundamental-group}
Let  $X$ be a smooth quasi-projective variety. Then there exists an irreducible smooth curve $C\subset X$ such that the natural map \[
\tamepi(C, \bar{x})\twoheadrightarrow \tamepi(X, \bar{x})
\]    is surjective.
\end{theorem}

\begin{proof}
Let $X$ be a smooth quasi-projective variety with a locally closed embedding $j: X\rightarrow \mbP^N_k$. Let $Y$ be the schematic closure of $j$. Let $Z\coloneq Y\setminus X$ with its reduced closed subscheme structure. Consider the blow-up $\overline{X}\coloneq \text{Bl}_ZY$ and take its normalization if necessary. Then $X\hookrightarrow \overline{X}$ is an open dense subscheme whose boundary $D=(\overline{X}\setminus  {X})_{\text{red}}$ is an effective reduced Cartier divisor. Let $\Sigma\coloneq \text{Sing}(D)\cup \text{Sing}(\overline{X})$. Since $X$ is smooth, $\Sigma\subset D$ is a closed subscheme. Since $\overline{X}$ is normal, $\codim_{\overline{X}}(\text{Sing}(\overline{X}))\geqslant 2$. Since $D$ is reduced, it is generically smooth, so $\codim_D(\text{Sing}(D))\geqslant 1$. Thus $\codim_D(\Sigma)\geqslant 1$. $D\setminus \Sigma$ and $\overline{X}\setminus D$ are smooth by construction. The theorem follows from Drinfeld's theorem (see \cite[Theorem~6.1, Proposition~6.2]{esnault2016lefschetz}).
    
\end{proof}

\begin{theorem}\label{thm:lefschetz-finite-quotient}
Let $X$ be an integral projective variety that contains a normal open dense subscheme $U\subseteq X$. Suppose there is a continuous morphism\[
\rho: \etpi(U, \bar{x})\twoheadrightarrow G
\]onto a finite group $G$. Then there exists an irreducible smooth curve $C\subset X$ obtained as a general complete hyperplane section $C=X\cap H_1\cap\cdots \cap H_n$ such that \[
\rho:\etpi(C\cap U, \bar{y})\rightarrow \etpi(U, \bar{y})\rightarrow G
\]is still surjective.
\end{theorem}

\begin{proof}
The surjection\[
\rho: \etpi(U, \bar{x})\twoheadrightarrow G
\]corresponds to a finite \'etale Galois cover $\pi: U'\rightarrow U$. Take $Y$ to be the normalization of $X$ in the finite field extension $K(U)\subset K(U')$. Then there is a finite surjective morphism $\pi': Y\rightarrow X$ and $Y$ is also an integral projective variety.

Let $i: X\hookrightarrow \mbP^N$ be a closed immersion and denote $\varphi= i \circ\pi': Y\rightarrow \mbP^N$.   Bertini's irreducibility theorem (see \cite[Part I, Th\'eor\`eme 6.3(4), p.~67]{Jouanolou1983}) implies that for a general complete intersection of hyperplane sections $C=X\cap H_1\cap\cdots \cap H_{n}$, $\pi'^{-1}(C)$ is irreducible.  So, the open subscheme $\pi^{-1}(C\cap U) = U'\times_U(C\cap U)$ is also irreducible.

On the other hand, $U'\times_{U}(C\cap U)$ is also a finite \'etale cover of $C\cap U$ and is a $G$-torsor. In particular, the induced morphism\[
\rho: \etpi(C\cap U, \bar{y})\rightarrow G
\]is surjective.
\end{proof}

\begin{remark}\label{rem:lefschetz-for-open-curves}
Theorem~\ref{thm:lefschetz-finite-quotient} does not follow from \cite[Theorem~A.3]{esnault2015simply} as an open subset of the connected scheme $\pi'^{-1}(C)$ may not be connected. In characteristic $p$, the natural morphism $\etpi(C\cap U)\rightarrow \etpi(U)$ need not be surjective, as $\etpi(\A^1)\rightarrow \etpi(\A^2)$  gives a counterexample. Theorem~\ref{thm:lefschetz-tame-fundamental-group} gives a substitute. 
\end{remark}

Let $$\Phi:T\times J\rightarrow \mA_g$$be as in Theorem~\ref{thm:oort-foliation}, with $\dim T, J\geqslant 1$. This occurs if the $p$-rank is less than $g-1$ and the Newton stratum is not supersingular.

$T$ and $J$ are quasi-projective by construction. Let $\mC = \Phi(T\times \{u\})$ be a central leaf. Let $T^{\text{sm}}$ be the smooth locus in $T$. Since $T, \mC$ are both integral and $\Phi$ is finite and surjective, $\Phi: T\rightarrow \mC$ is open by the going-down property. So, $\Phi(T^{\text{sm}}\times \{u\})$ is open in $\mC$ and hence also has large $\ell$-adic monodromy $\Sp_{2g, \Q_\ell}$. 

By Bertini's theorem, there exist two smooth curves $T'$ and $J'$
such that $\Phi: T'\times J'\rightarrow \mA_g$ is a finite morphism and $T'$ can be chosen to have large monodromy $\Sp_{2g, \Q_\ell}$ by Theorem~\ref{thm:lefschetz-tame-fundamental-group}. But $T'\cong T'\times\{x_1\}\rightarrow \mA_g$ is not locally rigid. 

Moreover, consider the morphism\[
\Phi: T'\times J'\rightarrow \mA_{g}^\tor.
\]It gives a rational morphism\[
\Phi: \overline{T'}\times J'\dashrightarrow \mA_g^\tor.
\]So, there exists an open subset $U\subset J'$ such that \[
\Phi: \overline{T'}\times U\rightarrow \mA_{g}^\tor
\]can be defined. This gives an element in $\mbH=\underline{\Hom}((\overline{T'}, \overline{T'}\setminus T'), (\mA_g^\tor, \mD_\infty))$ such that the induced abelian scheme has large monodromy $\Sp_{2g, \Q_\ell}$ but has local dimension $\dim_{[\Phi]}\mbH\geqslant 1$.

If $d(\Phi|_{\overline{T'}\times\{u\}})=0$ for every $u\in U(k)$,
then $\Phi$ factors through the relative Frobenius morphism of
$\overline{T'}$, i.e.,
\[
\Phi=\Phi'\circ(F_{\overline{T'}/k}\times\idmap_U).
\]
Since $\Phi$ is quasi-finite, so is $\Phi'$. Moreover, this
factorization process must terminate after finitely many steps,
as the degree of any fixed fiber morphism onto its image is
divisible by $p^n$ if the process is repeated $n$ times.
Thus, after replacing $\overline{T'}$ by a suitable Frobenius
twist and $\Phi$ by the corresponding morphism, we may assume
that $d(\Phi|_{\overline{T'}\times\{u\}})\neq 0$ for some
$u\in U(k)$. Since the non-vanishing of the differential of
the fiber morphism is an open condition on $U$, after shrinking
$U$, we may further assume that
\[
d(\Phi|_{\overline{T'}\times\{u\}})\neq 0
\quad\text{for every }u\in U(k).
\]

As we will prove later
(see Corollary~\ref{cor:finite-polarized-isogeny-classes}),
the abelian schemes induced by the restrictions of $\Phi$ to
$T'\times\{u\}$ and $T'\times\{u'\}$ are isogenous for any
$u,u'\in U(k)$. Since the $\ell$-adic monodromy group is
invariant under both isogenies and Frobenius pullbacks, the
geometric $\ell$-adic monodromy group of the abelian scheme
induced by each fiber morphism is $\Sp_{2g,\Q_\ell}$.
In particular, each such abelian scheme has geometric generic
endomorphism ring $\Z$.

Furthermore, the quasi-finiteness of $\Phi$ implies that
the assignment $u\mapsto\Phi|_{T'\times\{u\}}$ has finite
fibers. Hence the set
\[
S=\left\{\varphi:T'\rightarrow\mA_g; 
\End_{\bar{K}}(\mX_{\bar{K}})=\Z,\ d\varphi\neq 0
\right\}
\]
contains a positive-dimensional algebraic family parametrized
by $U$. Thus, the  finiteness of $S$ could fail continuously.

\subsection{More on $\ell$-adic monodromy for generically ordinary abelian schemes}\label{sec:monodromy-of-product-bases}

Let $\mX/C$ be a generically ordinary abelian scheme over a smooth connected curve, and put $K=K(C)$. If $\End_{\bar K}(\mX_{\bar K})=\Z$, Corollary~\ref{cor:ordinary-almost-ordinary-local-rigidity} rules out a nontrivial deformation of the associated moduli morphism over a product $C\times T$.

For a quasi-finite moduli morphism \(S\to\mathcal A_g\), the following theorem rules out a product decomposition of \(S\) under weaker hypotheses on the family. It suffices that the geometric generic fibre over \(S\) be ordinary and have endomorphism ring \(\mathbb Z\). 

As in the introduction, $\mA_g$ denotes the fine moduli space with full level $n\geq 3$ prime to $p$.

\begin{theorem}\label{thm:ordinary-base-not-a-product}
   Let $S$ be a normal integral variety over $k=\overline{\F}_p$ with function field $K$. Let $\varphi:S\to\mA_g$ be a quasi-finite morphism whose image meets the ordinary locus, and let $\mX\to S$ be the induced abelian scheme. If $\End_{\bar K}(\mX_{\bar K})=\Z$, then $S$ is not isomorphic to a product of two positive-dimensional $k$-varieties.
\end{theorem}

We first give the complex analogue.

\begin{theorem}\label{thm:complex-base-not-a-product}
  Let $S$ be a normal integral complex variety with function field $K$, and let $\varphi:S\to\mA_{g,\C}$ be a quasi-finite morphism. Suppose that the induced abelian scheme $f:\mX\to S$ satisfies $\End_{\bar K}(\mX_{\bar K})=\Z$. Then $S$ is not isomorphic to a product of two positive-dimensional complex varieties.
\end{theorem}

\begin{proof}
By restricting to the smooth locus, we may assume that $S$ is smooth.

We first claim that there exists a closed point $s\in S(\C)$ such that $\End_{\C}(\mX_s)=\Z$. Let $k_0\subset\C$ be a finitely generated field over which $f:\mX\to S$ is defined, and let $k$ be the algebraic closure of $k_0$ in $\C$. Then $k$ is countable. Let $f_0:\mX_0\to S_0$ be a model of $f$ over $k$. Since $S_0$ is of finite type over the countable field $k$, it has only countably many proper closed subschemes $Z_i$. By the theorem of Cattani--Deligne--Kaplan \cite[Theorem~1.1]{CDK1995}, the exceptional Hodge locus $S^{\mathrm{exp}}$ is also a countable union of proper closed subvarieties $W_j\subset S$.

Since $\C$ is uncountable, the closed subsets $(Z_i)_{\C}$ and $W_j$ cannot cover $S$. We may therefore choose a Hodge generic point
\[
 s\in S(\C)\setminus\left(\bigcup_i Z_i(\C)\,\cup\,\bigcup_j W_j(\C)\right).
\]
By construction, the natural projection $S\to S_0$ sends $s$ to the generic point $\eta_0$ of $S_0$. Thus $\mX_s\cong(\mX_{0,\eta_0})_{\C}$, and it follows that $\End_{\C}(\mX_s)=\Z$.

By Borovoi's theorem \cite[Corollary~1]{borovoi2013hodgegroupendomorphismalgebra}, the derived group of the Mumford--Tate group of $\mX_s$ is $\Q$-simple. Since $s$ is Hodge generic, the derived group $\MT(S)^\der$ of the generic Mumford--Tate group is $\Q$-simple as well. It follows that the connected algebraic monodromy group $G^\circ(S)$ is also $\Q$-simple.

Suppose that $S=Z_1\times Z_2$ is a product of two positive-dimensional varieties. The monodromy representation associated with $R^1(f^{\mathrm{an}})_*\underline{\Q}$ can then be written as
\[
 \rho:\pi_1(Z_1^{\mathrm{an}})\times\pi_1(Z_2^{\mathrm{an}})
 \cong\pi_1(S^{\mathrm{an}})\longrightarrow\GL_{2g}(\Q).
\]
Here $G^\circ(S)$ is the identity component of the Zariski closure of the image of $\rho$. Since $\varphi$ is quasi-finite, the images of both $\pi_1(Z_1^{\mathrm{an}})$ and $\pi_1(Z_2^{\mathrm{an}})$ are infinite, as in Section~\ref{sec:complex-rigidity-via-monodromy}. The following lemma gives the desired contradiction.
\end{proof}

\begin{lemma}\label{lem:commuting-factors-simple-adjoint-group}
Let $H$ be a connected adjoint $F$-simple semisimple group over a characteristic zero field $F$. If two closed $F$-subgroups $A_1,A_2$ commute and generate $H$, then one of them is trivial. The same conclusion holds for two commuting subgroups of $H(F)$ whose product is Zariski dense in $H$.
\end{lemma}

\begin{proof}
We may assume that $H$ is nontrivial. At least one of $A_1$ and $A_2$
has positive dimension, since two commuting finite subgroups generate
a finite subgroup. After interchanging the indices, assume that
$\dim A_1>0$.

Let $N=N_H(A_1)$ be the normalizer of $A_1$ in $H$. Then $A_1\subseteq N$,
and $A_2\subseteq N$ because $A_2$ centralizes $A_1$. Since $N$ is a
closed $F$-subgroup of $H$ and $A_1,A_2$ generate $H$, we have $N=H$.
Thus $A_1$ is normal in $H$, and its identity component $A_1^\circ$ is
a nontrivial smooth connected normal $F$-subgroup of $H$. By
$F$-simplicity, $A_1^\circ=H$. Hence $A_2$ centralizes $H$, so
$A_2\subseteq Z(H)=1$.

For the second assertion, take the reduced Zariski closures of the two
subgroups in $H$.  They commute by closedness of centralizers, and they
generate $H$ by the density hypothesis. The first assertion therefore
applies.
\end{proof}

For positive characteristic case, 
we first recall the definition of Mumford--Tate pairs in the sense of Pink (\cite{Pink1998ladicAM}).

\begin{definition}[Pink, \cite{Pink1998ladicAM}]\label{def:strong-mumford-tate-pair}
Let $G$ be a reductive algebraic group over a field $F$ of characteristic zero. Let $\rho$ be a faithful finite dimensional representation of $G$.
The pair $(G, \rho)$ is called a strong Mumford--Tate pair of weights $\{0,1\}$ if there exist cocharacters $\mu_i: \G_{m, \bar{F}}\rightarrow G_{\bar{F}}$ ($1\leqslant i\leqslant k$) such that
\begin{enumerate}[label=\textup{(\arabic*)},leftmargin=*]

\item $G_{\bar{F}}$ is generated by the images of all $G(\bar{F})$-conjugates of $\mu_i$;

\item the weights of $\rho\circ\mu_i$ are in $\{0,1\}$;

\item the $\mu_i$ are conjugate under $\Gal(\bar{F}/F)$.
\end{enumerate}

\end{definition}

Return to the setting of Theorem~\ref{thm:ordinary-base-not-a-product}, and write $X=\mX_K$.
Fix a model of the family over a finite field $k_0\subset k$.
For $\ell\ne p$, let $G_\ell$ and $\overline G_\ell$ denote the arithmetic and
geometric algebraic monodromy groups on the rational Tate module $V_\ell$,
respectively. For ordinary abelian varieties over global function fields,
Jiang \cite[Theorem~5.15]{jiang2026padicmonodromymodp} proved a
positive-characteristic analogue of Pink's theorem
\cite[Theorem~5.13]{Pink1998ladicAM}. We deduce the following result by
reduction to a curve.

\begin{theorem}\label{thm:ordinary-strong-mumford-tate-pair}

With the notations above and assume
$\End_{\bar{K}}(X_{\bar{K}})=\Z$,
\begin{enumerate}[label=\textup{(\arabic*)},leftmargin=*]

\item There exists a connected reductive subgroup $G\subseteq \GL_{2g, \Q}$ such that $G_\ell^\circ$ is conjugate to $G_{\Q_\ell}$ under $\GL_{2g}(\Q_\ell)$ for every $\ell$ in some set of primes $\mbL$ of Dirichlet density 1;

\item The pair consisting of $G$ together with its absolutely irreducible tautological representation is a strong Mumford-Tate pair of weights $\{0, 1\}$ over $\Q$;

\item The derived group $G^\der$ is $\Q$-simple.

\end{enumerate}

\end{theorem}
\begin{proof}
In view of \cite[Theorem~5.14]{jiang2026padicmonodromymodp}, it suffices
to reduce to the case where $K=\overline{\F}_p(C)$ is the function field
of a smooth curve $C$. Let $Y\subseteq S$ be the smooth locus of $S$.
Then $Y$ is a dense open subset of $S$, and since $S$ is normal,
Lemma~\ref{lem:tame-fundamental-group-dense-open} gives a surjection
$\tamepi(Y)\twoheadrightarrow\tamepi(S)$. Since
$\varphi:S\to\mA_g$ is quasi-finite, $S$ is quasi-projective, as is $Y$.
By Theorem~\ref{thm:lefschetz-tame-fundamental-group}, there exists a smooth curve $C\subseteq Y$
such that $\tamepi(C)\to\tamepi(Y)$ is surjective. In particular,
$\overline{G}_\ell(C)=\overline{G}_\ell(S)$ for every $\ell\ne p$.

It remains to show that $\End_{\overline{K(C)}}(\mX_{\overline{K(C)}})=\Z$.
Choose a finite field $k_0=\F_q$ over which $\mX$, $C$, and $S$ are all
defined. Denote their respective models by $\mX_0$, $C_0$, and $S_0$, and
set $K_0=k_0(C_0)$. Then
\[
  \overline{G}_\ell^\circ(C_0)
  =\overline{G}_\ell^\circ(S_0)
  =(G_\ell^\circ(S_0))^\der.
\]
The argument in the proof of Theorem~\ref{thm:strong-irreducibility-tate-module}
therefore gives
\[
  \Q_\ell
  =\End_{G_\ell^\circ(S_0)}(\V_\ell)
  =\End_{\overline{G}_\ell^\circ(C_0)}(\V_\ell).
\]
It follows that
\[
  \End_{\overline{K(C)}}(\mX_{\overline{K(C)}})\otimes\Q_\ell
  =\End_{G_\ell^\circ(C_0)}(\V_\ell)
  =\Q_\ell,
\]
as required.
\end{proof}

For reference, the following table lists the possible simple tensor factors over an algebraically closed field of characteristic zero when the restriction to the derived group is absolutely irreducible and symplectic. The coweights refer to the corresponding adjoint groups. We use the numbering of \cite[Table~4.6]{Pink1998ladicAM}.
\begin{table}[htbp]
\centering
\begin{tabular}{c|c|c|c|c}
Root system & Representation & Dimension & Coweight & Conditions \\
\hline
$C_r$ & standard & $2r$ & $\omega_r^\vee$ & $r\geq 1$ \\
$A_{2s-1}$ & $\bigwedge^s(\mathrm{standard})$ & $\binom{2s}{s}$ & $\omega_1^\vee$ & $s\geq1$ odd \\
$B_r$ & spin & $2^r$ & $\omega_1^\vee$ & $r\geq1$, $r\equiv1,2\pmod4$ \\
$D_r$ & half-spin & $2^{r-1}$ & $\omega_1^\vee$ & $r\geq6$, $r\equiv2\pmod4$
\end{tabular}
\caption{Symplectic simple tensor factors of strong Mumford--Tate pairs of weights $\{0,1\}$}
\label{tab:symplectic-simple-mumford-tate-pairs}
\end{table}

\begin{lemma}\label{lem:common-galois-stable-root-system}
Let $X$ be a smooth geometrically connected variety over a finite field $k_0=\F_q$. Let $G_\ell$ be the $\ell$-adic monodromy groups arising from some abelian scheme over $X$ for every $\ell\neq p$. Assume that $G_\ell$ is connected for every $\ell\neq p$. Let \(T\) be a connected torus over $\Q$, and suppose that \(T_{\mathbb Q_\ell}\) coincides with the  maximal Frobenius torus of \(G_\ell\) for every \(\ell\ne p\). Put\[
\Lambda= X^*(T_{\overline{\Q}}), \Gamma=\Gal(\overline{\Q}/\Q).
\]Then there is a single \(\Gamma\)-stable subset \(\Phi\subset\Lambda\) whose image under every identification\[
X^*(T_{\overline{\mathbb Q}})
\overset{\sim}{\rightarrow}
X^*(T_{\overline{\mathbb Q}_\ell})
\]induced by an embedding \(\overline{\mathbb Q}\hookrightarrow\overline{\mathbb Q}_\ell\) is the absolute root system of \((G_\ell,T_{\mathbb Q_\ell})\).
\end{lemma}

\begin{proof}
Suppose $E/\Q$ is a finite Galois extension such that $T_E$ splits and \cite[Theorem~1.2.1]{daddezio2020monodromy} holds. Since \(T_E\) splits, every \(\alpha\in\Lambda\) is defined over \(E\). For each place \(\lambda\mid\ell\) of \(E\), write \(\alpha_\lambda\) for its base change to \(E_\lambda\), and put\[
\Phi_\lambda=
\left\{
\alpha\in\Lambda\setminus\{0\}; (\Lie(G_\ell)\otimes_{\Q_\ell}E_\lambda)_{\alpha_\lambda}\neq 0
\right\}.
\]We now want to show that $\Phi_\lambda$ is independent of $\lambda$ (and hence of $\ell$). By \cite[Theorem~1.2.1]{daddezio2020monodromy}, there exists a  connected split reductive group $G_0$ over $E$ such that $G_0\otimes_E E_\lambda\cong G_\ell\otimes_{\Q_\ell}E_\lambda$ and the maximal torus $T_0$ of $G_0$ satisfies $T_0\otimes E_\lambda\cong T_{\Q_\ell}\otimes E_\lambda\cong T\otimes_{\Q}E_{\lambda}$, where $T_{\Q_\ell}$ is the maximal Frobenius torus of $G_\ell$ for every $\ell\neq p$.

In particular, there are isomorphisms for every $\alpha\in \Lambda$\[
(\Lie(G_\ell)\otimes E_\lambda)_{\alpha_\lambda}\cong \Lie(G_0)_\alpha\otimes_EE_\lambda.
\]So, $\Phi_\lambda$ coincides with the set\[
\{\alpha\in \Lambda\setminus\{0\}; \Lie(G_0)_\alpha\neq 0\},
\]which is independent of $\lambda$ (and $\ell$). We denote this set by $\Phi$.

It remains to show $\Phi$ is $\Gamma$-stable. It is equivalent to show $\Phi$ is $\Gal(E/\Q)$-stable. Fix $\sigma\in \Gal(E/\Q)$ and a place $\lambda\mid\ell$. Then $\sigma\lambda$ also lies over $\ell$ and the induced field isomorphism $\sigma: E_\lambda\rightarrow E_{\sigma\lambda}$ fixes $\Q_\ell$.  Thus the same \(\mathbb Q_\ell\)-Lie algebra \(\operatorname{Lie}(G_\ell)\) gives a semilinear isomorphism
\[
1\otimes\sigma_\lambda:
\operatorname{Lie}(G_\ell)\otimes_{\mathbb Q_\ell}E_\lambda
\xrightarrow{\sim}
\operatorname{Lie}(G_\ell)\otimes_{\mathbb Q_\ell}E_{\sigma\lambda}.
\]
Since the adjoint action of \(T_{\mathbb Q_\ell}\) is defined over \(\mathbb Q_\ell\), this map carries the \(\alpha_\lambda\)-weight space onto the \((\sigma\alpha)_{\sigma\lambda}\)-weight space. Consequently,
\[
\sigma(\Phi_\lambda)=\Phi_{\sigma\lambda}.
\]
Both sides have already been identified in the common lattice, so
\[
\sigma(\Phi)=\sigma(\Phi_\lambda)=\Phi_{\sigma\lambda}=\Phi.
\]
This proves the assertion. \(\square\)

\end{proof}

\begin{proof}[Proof of Theorem~\ref{thm:ordinary-base-not-a-product}]
Suppose that $S=Z_1\times Z_2$ is a product of two positive-dimensional integral $k$-varieties. By restricting to the product of their smooth loci, we may assume that both factors are smooth. Let $\varphi:Z_1\times Z_2\to\mA_g$ be the given quasi-finite morphism. By Theorem~\ref{thm:tame-kunneth-smooth} and the tameness of the Tate-module local systems at full level, the associated geometric monodromy representation has the form
\[
 \rho_\ell:\tamepi(S)\cong\tamepi(Z_1)\times\tamepi(Z_2)
 \longrightarrow\GL_{2g}(\Q_\ell)\qquad (\ell\ne p).
\]
Choose a base point in the ordinary locus, and let $\overline{G}_{\ell,i}$ be the Zariski closure of the image of the $i$th factor. Fix a prime $\ell_0\ne p$. For $i=1,2$, choose a connected finite \'etale cover $Z'_i\to Z_i$ such that the geometric monodromy group $\overline{G}'_{\ell_0,i}$ on $Z'_i$ is connected. By \cite[Theorem~4.1.1]{daddezio2020monodromy}, $\overline{G}'_{\ell,i}$ is then connected for every $\ell\ne p$. Replacing the factors by these covers, we may therefore assume that the groups $\overline{G}_{\ell,i}$ are connected. They are semisimple by \cite[Corollary~3.4.5]{daddezio2020monodromy}.

Let $\overline{G}_\ell$ denote the geometric monodromy group of $S$. The subgroups $\overline{G}_{\ell,1}$ and $\overline{G}_{\ell,2}$ commute and generate $\overline{G}_\ell$. Thus
\begin{equation}\label{eq:geometric-monodromy-product}
 \overline{G}_\ell=\overline{G}_{\ell,1}\overline{G}_{\ell,2},
\end{equation}
and $\overline{G}_\ell$ is connected. Both factors have positive dimension by Lemma~\ref{lem:trivial-monodromy-isogeny-leaf}, applied to the coordinate slices through the chosen ordinary point.

Choose a finite field $k_0\subset k$ over which the product, the family, and $\varphi$ are defined. Let $Z_{1,0}$ and $Z_{2,0}$ be the resulting models, put $S_0=Z_{1,0}\times_{k_0}Z_{2,0}$, and let $G_\ell$ denote the arithmetic monodromy group on $S_0$.

By \cite[Theorem~1.2.2]{daddezio2020monodromy}, there exists an ordinary point $x=(a,b)\in S(k)$ at which the connected Frobenius torus $T_\ell$ is maximal in $G_\ell^\circ$ for every $\ell\ne p$. Enlarge $k_0$ so that $x$ is rational and consider the two slices
\[
 Y_1=Z_{1,0}\times_{k_0}\{b\},\qquad Y_2=\{a\}\times_{k_0}Z_{2,0}.
\]
Let $G_{\ell,i}$ denote the arithmetic monodromy group on $Y_i$. With $x$ as base point, the geometric monodromy groups of these slices are the factor groups in \eqref{eq:geometric-monodromy-product}. Since all three geometric monodromy groups are connected, we may further enlarge $k_0$ so that $G_{\ell_0}$, $G_{\ell_0,1}$, and $G_{\ell_0,2}$ are connected. By \cite[Theorem~4.1.1]{daddezio2020monodromy}, $G_\ell$, $G_{\ell,1}$, and $G_{\ell,2}$ are then connected for every $\ell\ne p$. Extending the constant field replaces Frobenius by a positive power and preserves its connected torus.

Write $k_0=\F_q$, put $B=\mX_x$, and let $\pi$ be the $q$-power Frobenius endomorphism of $B$. Let $T$ be the identity component of the Zariski closure of $\langle\pi\rangle$ in the multiplicative group of $\Q[\pi]$. On the rational Tate module of $B$, the torus $T_{\Q_\ell}$ identifies with $T_\ell$. Since $x$ belongs to both slices, we have
\[
 T_{\Q_\ell}\subseteq G_{\ell,i}\subseteq G_\ell\qquad (i=1,2).
\]
Thus $T_{\Q_\ell}$ is also a maximal torus of each $G_{\ell,i}$.

Lemma~\ref{lem:common-galois-stable-root-system}, applied at the same point $x$ on $S_0$, $Y_1$, and $Y_2$, gives $\Gamma$-stable subsets $\Phi,\Phi_1,\Phi_2\subset X^*(T_{\bar\Q})$ identifying with the absolute root systems of $(G_\ell,T_{\Q_\ell})$, $(G_{\ell,1},T_{\Q_\ell})$, and $(G_{\ell,2},T_{\Q_\ell})$, respectively. By \cite[Corollary~3.4.5]{daddezio2020monodromy}, the geometric monodromy groups are the derived groups of the corresponding arithmetic monodromy groups. The structure theorem for connected reductive groups therefore gives
\begin{equation}\label{eq:monodromy-frobenius-torus}
 G_\ell=T_{\Q_\ell}\overline{G}_\ell,\qquad
 G_{\ell,i}=T_{\Q_\ell}\overline{G}_{\ell,i}\quad(i=1,2).
\end{equation}
In particular,
\begin{equation}\label{eq:monodromy-lie-algebra-with-torus}
 \Lie(G_{\ell,i})=\Lie(\overline{G}_{\ell,i})+\Lie(T_{\Q_\ell})\quad(i=1,2).
\end{equation}
The two factors in \eqref{eq:geometric-monodromy-product} commute, and their intersection lies in their finite centers. Hence
\begin{equation}\label{eq:geometric-monodromy-lie-algebra-splitting}
 \Lie(\overline{G}_\ell)=\Lie(\overline{G}_{\ell,1})\oplus\Lie(\overline{G}_{\ell,2}).
\end{equation}

The two summands in \eqref{eq:geometric-monodromy-lie-algebra-splitting} are commuting semisimple ideals. Over $\overline{\Q}_\ell$, each is a sum of simple ideals, so its nonzero $T$-weights form a union of irreducible components of $\Phi$. By \eqref{eq:monodromy-lie-algebra-with-torus}, these nonzero weights are precisely $\Phi_1$ and $\Phi_2$, respectively. Since both summands are nonzero, we obtain a disjoint union
\[
 \Phi=\Phi_1\sqcup\Phi_2
\]
of two nonempty $\Gamma$-stable subsets, each of which is a union of irreducible components. Thus $\Gamma$ has at least two orbits on the set $I$ of irreducible components of $\Phi$.

On the other hand, Theorem~\ref{thm:ordinary-strong-mumford-tate-pair} gives a strong Mumford--Tate pair $(G,\rho)$ of weights $\{0,1\}$ over $\Q$ such that $G^\der$ is $\Q$-almost simple and $G_\ell$ is conjugate to $G_{\Q_\ell}$ in $\GL_{2g}(\Q_\ell)$ for every $\ell$ in a set $\mbL$ of primes of Dirichlet density one. By \cite[Propositions~4.4 and~4.5]{Pink1998ladicAM}, the simple tensor factors of $(G,\rho)$ over $\bar\Q$ are odd in number and have the same type in Table~\ref{tab:symplectic-simple-mumford-tate-pairs}. Their corresponding almost simple factors in $G_{\bar\Q}^\der$ are permuted transitively by $\Gamma$. Thus the adjoint group has the form
\[
 G^{\mathrm{ad}}\cong\operatorname{Res}_{F/\Q}H
\]
for a number field $F$ of odd degree over $\Q$ and an absolutely simple adjoint group $H$ over $F$. Consequently, for every prime $\ell$,
\[
 G^{\mathrm{ad}}_{\Q_\ell}\cong\prod_{v\mid\ell}\operatorname{Res}_{F_v/\Q_\ell}H_{F_v}.
\]

Let $J$ be the set of simple factors of $G^{\mathrm{ad}}_{\bar\Q}$. Then $\Gamma$ acts transitively on $J$. For $\ell\in\mbL$, choose a place of $\bar\Q$ above $\ell$, and let $D_\ell\subset\Gamma$ be its decomposition group. The isomorphism $G_{\Q_\ell}\cong G_\ell$ identifies the simple factors of the two adjoint groups over $\overline{\Q}_\ell$. On the $G_\ell$ side, these factors correspond to the irreducible components of the root system with respect to $T_{\Q_\ell}$. Both identifications are $D_\ell$-equivariant, so we have a bijection of $D_\ell$-sets
\begin{equation}\label{eq:decomposition-group-sets}
 I\big|_{D_\ell}\cong J\big|_{D_\ell}.
\end{equation}

We claim that $I$ and $J$ have the same number of $\Gamma$-orbits. Let $\Delta$ be the image of the homomorphism
\[
 \gamma:\Gamma\longrightarrow\operatorname{Sym}(I)\times\operatorname{Sym}(J),
\]
and let $E/\Q$ be the finite Galois extension fixed by $\ker\gamma$. Then $\Delta\cong\Gal(E/\Q)$, and the actions on $I$ and $J$ both factor through $\Delta$.

Fix $\delta\in\Delta$, and let $\mathcal C(\delta)$ be its conjugacy class. By the Chebotarev density theorem, the primes $\ell$ unramified in $E$ with Frobenius class $\mathcal C(\delta)$ have Dirichlet density $|\mathcal C(\delta)|/|\Delta|>0$. Since $\mbL$ has density one, it contains such a prime $\ell$. Choose a place of $E$ above $\ell$ with Frobenius element $\delta$ and extend it to $\bar\Q$. For this choice of $D_\ell$, we have $\delta\in\gamma(D_\ell)$. It follows from \eqref{eq:decomposition-group-sets} that $|I^\delta|=|J^\delta|$.

By Burnside's formula,
\[
 |I/\Delta|=\frac{1}{|\Delta|}\sum_{\delta\in\Delta}|I^\delta|
 =\frac{1}{|\Delta|}\sum_{\delta\in\Delta}|J^\delta|=|J/\Delta|.
\]
This contradicts the fact that $\Gamma$ has at least two orbits on $I$ and acts transitively on $J$.
\end{proof}

\section{Shafarevich-type problems in positive characteristic}\label{sec:shafarevich-problem}

\subsection{Preliminaries on overconvergent $F$-isocrystals}\label{sec:overconvergent-isocrystals}

Let $k\coloneq\overline{\F}_p$ and $X$ a smooth connected variety over $k$. We write $
L\coloneq W(k)[\frac{1}{p}]$. We follow \cite{KEDLAYA2022353} for the notation for $F$-crystals, $F$-isocrystals and overconvergent $F$-isocrystals. In particular, we use $\Fcrys(X)$ to denote the category of $F$-crystals on $X$ and use  $\Fisoc(X)$ to denote the category of convergent $F$-isocrystals over $X$. We use $\Fisocdagger(X)$ to denote the category of overconvergent $F$-isocrystals over $X$. There is a fully faithful functor (see \cite[Theorem~5.3]{KEDLAYA2022353})\[
\epsilon: \Fisocdagger(X)\hookrightarrow \Fisoc(X).
\]
We use $\mE^\dagger$ to denote an overconvergent $F$-isocrystal and $\mE$ for its image in $\Fisoc(X)$. We say $\mE^\dagger$ (resp. $\mE$) is irreducible if it does not contain a proper subobject in $\Fisocdagger(X)$ (resp. $\Fisoc(X)$).
As any coherent sheaf over a rigid analytic space over a field of characteristic zero (for example, $L$) with a connection is automatically locally free, $\Fisocdagger(X)$ and $\Fisoc(X)$ are actually both abelian categories (see \cite[Remark~2.3]{KEDLAYA2022353}).

Let $f: Y\rightarrow X$ be a smooth proper morphism. The rigid cohomology $R^1f^{\text{rig}}_*\mO_{Y/L}$ is an overconvergent $F$-isocrystal over $X$ such that\begin{equation}\label{eq:rigid-crystalline-comparison}
    R^1f^{\text{rig}}_*\mO_{Y/L} \cong (R^1f^{\text{cris}}_*\mO_{Y/W(k)}[\frac{1}{p}])^\dagger,
\end{equation}
where the crystalline cohomology $R^1f^{\text{cris}}_*\mO_{Y/W(k)}$ is an $F$-crystal over $X$ such that $R^1f^{\text{cris}}_*\mO_{Y/W(k)}[\frac{1}{p}]\in \Fisoc(X)$.

If $f: Y\rightarrow X$ is also an abelian scheme, $R^1f^{\text{cris}}_*\mO_{Y/W(k)}$ coincides with the $F$-crystal given by the Dieudonn\'e module (see \cite[Chapter V, Theorem~2.1]{Messing1972})\begin{equation}\label{eq:crystalline-dieudonne-comparison}
    R^1f^{\text{cris}}_*\mO_{Y/W(k)}\cong \D(Y/X)\cong \D(Y[p^\infty]/X).
\end{equation}

We follow \cite{Kedlaya2022Companions} for the notions of companions. 
By \cite[Theorem~1]{katz1974some}, $(R^1f^{\text{cris}}_*\mO_{Y/W(k)}[\frac{1}{p}])^\dagger$ and $R^1f^\et_*\underline{\Q_\ell}$ are companions for any $\ell\neq p$.

\begin{theorem}[Slope filtration, \cite{KEDLAYA2022353} Corollary~4.2]\label{thm:isocrystal-slope-filtration}
    Suppose that $\mE\in \Fisoc(X)$ has constant Newton polygon over $X$. Then $\mE$ admits a unique filtration in $\Fisoc(X)$\[
    0=\mE_0\subset \mE_1\subset\cdots\subset \mE_n=\mE,
    \]such that each quotient $\mE_i/\mE_{i-1}\in \Fisoc(X)$ is everywhere isoclinic with slope $s_i, i\in\{1,\cdots, n\}$ and\[
    s_1<\cdots <s_n.
    \]
\end{theorem}

We call $\mE_1$ the minimal slope sub-$F$-isocrystal of $\mE$ and denote it by $\MS(\mE)$. Our key input in this section is the following result by D'Addezio.

\begin{theorem}[\cite{DAddezio2023Parabolicity}, Corollary~5.3.2]\label{thm:minimal-slope-irreducibility}
    If $\mE^\dagger\in \Fisocdagger(X)$ is an irreducible overconvergent $F$-isocrystal with constant Newton polygon over $X$, then $\MS(\mE)$ is irreducible.
\end{theorem}

\begin{corollary}\label{cor:maximal-slope-irreducibility}
     If $\mE^\dagger\in \Fisocdagger(X)$ is an irreducible overconvergent $F$-isocrystal with constant Newton polygon over $X$, then the maximal slope part $\mE/\mE_{n-1}$ is also irreducible.
\end{corollary}

\begin{proof}

Consider the dual $(\mE^\dagger)^\vee$ of $\mE^\dagger$, which is still irreducible as $\Fisocdagger(X)$ is an abelian category. And $(\mE^\dagger)^\vee$ also admits a slope filtration\[
0\subset (\mE_n/\mE_{n-1})^\vee\subset (\mE_n/\mE_{n-2})^\vee\cdots\subset \mE^\vee, 
\]with slopes\[
-s_n<\cdots <-s_1.
\]
By Theorem~\ref{thm:minimal-slope-irreducibility}, $(\mE_n/\mE_{n-1})^\vee$ is irreducible. Then $\mE_n/\mE_{n-1}$ is also irreducible since $\Fisoc(X)$ is also an abelian category.
    
\end{proof}

\subsection{Finiteness of generically ordinary and almost ordinary abelian schemes}\label{sec:ordinary-and-almost-ordinary-finiteness}

\subsubsection{Finiteness of abelian schemes up to isogeny}\label{sec:finiteness-up-to-isogeny}

Let $k\coloneq \overline{\F}_p$ as before. We recall the following theorem by Bakker--Shankar--Tsimerman.

\begin{theorem}[\cite{bakker2025finitenessfunctionfieldvaluedpoints}, Theorem~3.1]\label{thm:bst-hodge-degree-bound}
    Let $C$ be a smooth irreducible curve over $k$. Then there exists an integer $M = M(g, C)$ such that any principally polarized abelian scheme over $C$ of dimension $g$ with a tame $\ell$-adic local system admits a $p$-power polarized isogeny to another such scheme of Hodge degree bounded by $M$.
\end{theorem}

\begin{remark}\label{rem:gu-hodge-degree-bound}
  The author recently learned that Kaiyuan Gu obtains the above theorem by a different approach in forthcoming work. He gives an explicit Arakelov-type bound $M=M(g, C, p)$ for the smallest Hodge degree in a $p$-power isogeny class with semistable reduction.
    
\end{remark}

\begin{corollary}\label{cor:finite-polarized-isogeny-classes}
    If we only consider those abelian schemes with $\End_{\bar{K}}(\mX_{\bar{K}})=\Z$ and a tame $\ell$-adic local system, then the set of $p$-power polarized isogeny classes is finite.
\end{corollary}

\begin{proof}
We follow the strategy in the proof of \cite[Theorem~3.1]{bakker2025finitenessfunctionfieldvaluedpoints}. 
Without loss of generality, we may assume the abelian schemes all have level-$n$ structures with $n=\ell^r\geqslant 3$. Indeed, a level-$n$ structure on an abelian scheme $\mX/C$ corresponds to representations\[
\rho_n: \etpi(C)\rightarrow \GL_{2g}(\Z/n\Z).
\]By assumption, $\rho_n$ factors through $\tamepi(C)$ for some $\ell$-power $n=\ell^r$. On the other hand, $\tamepi(C)$ is topologically finitely generated. So, there are only finitely many representations $\rho_n$, and there is a common finite \'etale Galois cover $C'$ of $C$ such that each such abelian scheme $\mX/C$ has a level-$n$ structure over $C'$. The finiteness of polarized isogeny classes can be descended.

By Theorem~\ref{thm:bst-hodge-degree-bound}, all such isogeny classes have representatives in $$\mbH^{\leqslant M}\coloneq \bigsqcup_{d=1}^M\underline{\Hom}^{d}((\overline{C}, D), (\mA_g^\tor, \mD_\infty)),$$ which is a quasi-projective variety of finite type. In particular, $\mbH^{\leqslant M}$ has only finitely many connected components. Let $[\varphi]\in \mbH^{\leqslant M}$ such that $\End_{\bar{K}}(\mX_{\bar{K}})=\Z$ and let $[\varphi]\in \Pi_{\text{red}}$ be the reduced locus of an irreducible component in $\mbH^{\leqslant M}$ containing $[\varphi]$. In particular, $\Pi_{\text{red}}$ is quasi-projective and hence separated. After normalizing $\Pi_{\text{red}}$ if necessary, $\{\bar{\eta}\}\times \Pi_{\text{red}}$ must be contained in some isogeny leaf by Theorem~\ref{thm:product-family-isogeny-leaf} as $\End_{\bar{K}}(\mX_{\bar{K}})=\Z$. Let $\mY$ be the universal abelian scheme over $C\times \Pi_{\text{red}}$.

So, for any $x_0, x_1\in \Pi_{\text{red}}$, there exists a $p$-power polarized isogeny $f: (\mY_{|C\times \{x_0\})})_{\bar{K}}\rightarrow (\mY_{|C\times \{x_1\}})_{\bar{K}}$. By \cite[Theorem~2.4]{SILVERBERG1992253}, such a morphism is already defined over $K$ and hence over $C$. In particular, there exists a $p$-power isogeny \[
f: \mY_{|C\times \{x_0\}}\rightarrow \mY_{|C\times \{x_1\}}.
\]It is polarized by the assumption 
$\End_{\bar{K}}(\mX_{\bar{K}})=\Z$. 

So, the number of such isogeny classes is at most the number of irreducible components in $\mbH^{\leqslant M}$, which is finite.
\end{proof}

\begin{remark}\label{rem:hom-components-and-isogeny-leaves}
    Using the notation in \cite[Section~4]{oort_foliations_2007}, every reduced locus connected component containing such a $[\varphi]\in (\Pi)_{\text{red}}$ as in the proof of Corollary~\ref{cor:finite-polarized-isogeny-classes} will be mapped to a maximal $H_\alpha$-scheme $I(x)$.
\end{remark}

\begin{remark}\label{rem:counting-isogeny-classes}
We remark that even if it is possible to give an explicit form for $M = M(g, C, p)$, we do not know how to bound the isogeny classes now, as one needs to bound the number of connected components in each $\underline{\Hom}^d((\overline{C}, D), (\mA^\tor_g, \mD_\infty))$, $d\leqslant M$.
    
\end{remark}

\begin{lemma}\label{lem:overconvergent-isocrystal-irreducibility}
    If $\End_{\bar{K}}(X_{\bar{K}}) = \Z$, then the overconvergent $F$-isocrystal $(\D(\mX/C)[\frac{1}{p}])^\dagger$ associated to $\mX/C$ is irreducible.
\end{lemma}

\begin{proof}
We first choose a finite field $k_0\coloneq \F_q$ such that the abelian scheme $f: \mX\rightarrow C$ can be defined over $k_0$. We still use $f:\mX\rightarrow C$ to denote this descended abelian scheme.

Since $\End_{\bar{K}}(X_{\bar{K}})=\Z$, the $\ell$-adic local system given by $R^1f^\et_*\underline{\Q_\ell}$ is irreducible after any finite extension $k'/k_0$. By the theory of companions (see \cite[Theorem~4.17]{KEDLAYA2022353}), the overconvergent isocrystal $(\D(\mX/C)[\frac{1}{p}])^\dagger$ is also irreducible after any finite extension $k'/k_0$. Moreover, \cite[Remark~2.27]{Kedlaya2022Companions} actually implies that $(\D(\mX/C)[\frac{1}{p}])^\dagger$ is geometrically irreducible.
\end{proof}

Our main theorem in this section is the following.

\begin{theorem}\label{thm:finiteness-within-isogeny-class}
   Let $C$ be a smooth irreducible curve with $K=k(C)$. Let $\Lambda$ be a $p$-power polarized isogeny class of $(\mX, \lambda)$ over $C$ such that $\End_{\bar{K}}(\mX_{\bar{K}})=\Z$ and $\mX$ is generically ordinary or almost ordinary. Then 
   there are only finitely many isomorphism classes in $\Lambda$ up to Frobenius.
\end{theorem}

\begin{corollary}\label{cor:finite-separable-moduli-morphisms}
\[
S = \{\varphi: C\rightarrow \mA_g; \End_{\bar{K}}(\mX_{\bar{K}})=\Z, f(\mX_{\bar{K}})\geqslant g-1, d\varphi\neq 0\}
\]is a finite set.    
\end{corollary}

\begin{corollary}\label{cor:shafarevich-finiteness-up-to-frobenius}

Let $C$ be a smooth irreducible curve. Then there are only finitely many classes up to Frobenius pullback of principally polarized abelian schemes $\mX/C$ of dimension $g$ that are generically ordinary or almost ordinary and have $\End_{\bar{K}}(\mX_{\bar{K}})=\Z$ and a tame $\ell$-adic local system. Moreover, the tameness assumption can be replaced by one of the three conditions\begin{enumerate}[label=\textup{(\arabic*)},leftmargin=*]
    \item $C$ is proper;
    \item The abelian schemes have semistable reduction;
    \item $p>2g+1$.
\end{enumerate}
    
\end{corollary}

\begin{proof}

The first statement is a corollary of Theorem~\ref{thm:bst-hodge-degree-bound}, Corollary~\ref{cor:finite-polarized-isogeny-classes} and Theorem~\ref{thm:finiteness-within-isogeny-class}.

The second statement follows from Lemma~\ref{lem:tameness-criteria}, where the characteristic polynomial has rational coefficients by \cite[Expos\'e IX, Th\'eor\`eme~4.3]{Grothendieck1972Neron}.

\end{proof}

\subsubsection{Case I: Generically ordinary}\label{sec:ordinary-isogeny-class}

Notice that by Corollary~\ref{cor:finite-polarized-isogeny-classes}, it suffices to show that if $\Lambda$ is such a $p$-power polarized isogeny class, then there are only finitely many isomorphism classes in $\Lambda$ up to Frobenius.

Let $f: \mX\rightarrow C$ be a generically ordinary abelian scheme. Let $C^\ord\subseteq C$ be the ordinary locus of $C$. We continue to use $\mX$ to denote the ordinary abelian scheme $\mX\times_{C}C^\ord$ over $C^\ord$. Then there exists a slope filtration of $\D(\mX/C^\ord)[\frac{1}{p}]$ over $C^\ord$\[
0\rightarrow \D_0(\mX/C^\ord)[\frac{1}{p}]\rightarrow \D(\mX/C^\ord)[\frac{1}{p}]\rightarrow \D_1(\mX/C^\ord)[\frac{1}{p}]\rightarrow 0,
\]where $\D_0(\mX/C^\ord)[\frac{1}{p}]$ is the $F$-isocrystal of the $\mX[p^\infty]^\et$ and $\D_1(\mX/C^\ord)[\frac{1}{p}]$ is the $F$-isocrystal of the $\mX[p^\infty]^\mult$. 

Assume that $\End_{\bar{K}}(\mX_{\bar{K}})=\Z$. Then $(\D(\mX/C^\ord)[\frac{1}{p}])^\dagger$ is irreducible. Theorem~\ref{thm:minimal-slope-irreducibility} and Corollary~\ref{cor:maximal-slope-irreducibility} imply that both $\D_0(\mX/C^\ord)[\frac{1}{p}]$ and $\D_1(\mX/C^\ord)[\frac{1}{p}]$ are irreducible $F$-isocrystals. 

We recall that an $F$-isocrystal is unit-root if it has slope zero everywhere. We call an $F$-isocrystal co-unit-root if it has slope one everywhere. Then there is an equivalence of categories between the category of unit-root $F$-isocrystals and co-unit-root $F$-isocrystals by sending $\mU$ to $\mU^\vee(1)$, where we take the convention that $\mathbbm{1}(1) = \mathbb{D}(\mu_p^\infty)$. 

Similarly, we call an $F$-crystal $(\D, F)$ unit-root if $F: F_X^*\D\rightarrow \D$  is an isomorphism. We call an $F$-crystal $(\D, F)$ co-unit-root if $F=pF_0$ with $F_0: F_X^*\D\rightarrow \D$ is an isomorphism. Then there is an equivalence of categories between the category of unit-root $F$-crystals and co-unit-root $F$-crystals by sending $\D$ to $\D^\vee(1)$,

We now recall the following well-known equivalence, a version of the $p$-adic Riemann--Hilbert equivalence (see \cite[Remark~3.3]{EmertonKisin2001}).

\begin{theorem}[Katz--Crew equivalence]\label{thm:katz-crew-equivalence}
There exists an equivalence between the category of unit-root objects in $\Fcrys(X)$ and the category of $\Z_p$-local systems on $X$. There also exists an equivalence between the category of unit-root objects in $\Fisoc(X)$ and the category of $\Q_p$-local systems on $X$.

\end{theorem}

In particular, the irreducible unit-root $F$-isocrystal $\D_0(\mX/C^\ord)[\frac{1}{p}]$ corresponds to an irreducible $\Q_p$-representation\[
\rho_0: \etpi(C^\ord, \bar{x})\rightarrow \GL_g(\Q_p), 
\]with some geometric point $\bar{x}\in C^\ord$. Similarly, the irreducible co-unit-root $F$-isocrystal $\D_1(\mX/C^\ord)[\frac{1}{p}]$ also corresponds to an irreducible $\Q_p$-representation\[
\rho_1: \etpi(C^\ord, \bar{x})\rightarrow \GL_g(\Q_p).\]

\begin{lemma}\label{lem:finiteness-of-stable-lattices}
Let $V\cong \Q_p^n$ and
 let $\rho: \Gamma\rightarrow \GL(V)$ be an irreducible $p$-adic representation. Then there are only finitely many $\Gamma$-stable $\Z_p$-lattices $T\subset V$ up to scaling by powers of $p$.
\end{lemma}

\begin{proof}
If there is no $\Gamma$-stable lattice $T\subset V$, the claim is immediate. So, we assume there is one $\Gamma$-stable lattice $T_0$. Let $T\subset V$ be another $\Gamma$-stable lattice. By multiplying by $p^n$ for some $n\in \Z$, we may assume that $T\subseteq T_0, T\nsubseteq pT_0$. We then call this lattice normalized. 

  We claim that there exists $N\gg 0$ such that every normalized lattice $T$ satisfies\[
    p^NT_0\subseteq T\subseteq T_0.
    \]Then as $T_0/p^NT_0$ is a finite group, the statement will follow. 

    We now prove the claim. Let $\bar{v}\in T_0/pT_0$ be a nonzero vector and let $v\in T_0$ be a lift of $v_0$. As $\rho$ is irreducible, \[
    \Span\{
\rho(\gamma)v; \Gamma\in \Gamma
    \} = V.
    \]So, one can choose finitely many $\gamma_1,\cdots, \gamma_n$ such that $\rho(\gamma_1)v, \cdots, \rho(\gamma_n)v$ is a $\Q_p$-basis of 
$V$.

So, there is an integer $N(v)\geqslant 0$ such that\[
p^{N(v)}T_0\subseteq \sum_{i=1}^n\Z_p\cdot \rho(\gamma_i)v.
\]
So, there exists an open neighborhood $U_v\subset T_0$ of $v$ such that for any $w\in U_v$,\[
p^{N(v)}T_0\subseteq \sum_{i=1}^n\Z_p\cdot \rho(\gamma_i)w\subseteq \sum_{\gamma\in \Gamma}\rho(\gamma)w
\]As $T_0\setminus pT_0$ is compact, finitely many such $U_v$ cover $T_0\setminus pT_0$.

So, there exists $N\geqslant 0$ such that \[
p^NT_0\subseteq \sum_{\gamma\in \Gamma}\Z_p\cdot \rho(\gamma)v
\]for any $v\in T_0\setminus pT_0$.

Let $T$ be a normalized lattice. Since $T\nsubseteq pT_0$ and $T\subseteq T_0$, there exists a nonzero $v\in T$ and $v\in T_0\setminus pT_0$. So,\[
p^NT_0\subseteq\sum_{\gamma\in \Gamma}\Z_p\cdot \rho(\gamma)v\subseteq T\subseteq T_0.
\]Thus $T/p^NT_0$ is a subgroup of $T_0/p^NT_0$. There are finitely many such subgroups, and their inverse images in $T_0$ give all the normalized lattices.

\end{proof}

Choose a representative $(\mX_0, \lambda_0)$ in $\Lambda$ and write $\D\coloneq \D(\mX_0/C^\ord)$, $\D_0\coloneq \D_0(\mX_0/C^\ord)$, $\D_1\coloneq \D_1(\mX_0/C^\ord)$ as before. $\D_0[\frac{1}{p}]$ (resp. $\D_1[\frac{1}{p}]$) is an irreducible $F$-isocrystal and Theorem~\ref{thm:katz-crew-equivalence} together with Lemma~\ref{lem:finiteness-of-stable-lattices} imply that there are only finitely many $F$-crystals as  $W(k)$-lattices contained in $\D_0[\frac{1}{p}]$ (resp. $\D_1[\frac{1}{p}]$) up to $p$-power. 

So, we choose 
\[
T_1,\cdots, T_n,
\]and \[
R_1,\cdots, R_m
\]to be 
representatives of the $F$-crystals as  $W(k)$-lattices up to $p$-power contained in $\D_0[\frac{1}{p}], \D_1[\frac{1}{p}]$, respectively.

 Let $(\mX, \lambda)\in \Lambda$. There is a $p$-power polarized quasi-isogeny over $C$
\[
\phi: (\mX_0, \lambda_0)\dashrightarrow (\mX, \lambda).
\]Since Newton polygon is an isogeny invariant, we can denote $\D(\mX/C^\ord), \D_0(\mX/C^\ord)$ and $\D_1(\mX/C^\ord)$ as before with $C^\ord$ fixed. Then the quasi-isogeny together with Newton polygon comparison imply that $\D(\mX/C^\ord)$ (resp. $\D_0(\mX/C^\ord)$, $\D_1(\mX/C^\ord)$)
is a $W(k)$-lattice in $\D[\frac{1}{p}]$ (resp. $\D_0[\frac{1}{p}]$, $\D_1[\frac{1}{p}]$).

So, there exists a unique pair $(i, j)$ such that $\D_0(\mX/C^\ord) \cong p^{l}T_i$ and $\D_1(\mX/C^\ord)\cong p^{l'}R_j$. 
By changing $\phi$ to  $p^{-l}\phi$, we may assume \[
(\D_0(\mX/C^\ord), \D_1(\mX/C^\ord)) \cong (T_i, p^nR_j), 
\]for some integer $n\in \Z$. We call such a pair normalized and use $\Theta(\mX)$ to denote it. In particular, there exists a well-defined morphism\begin{equation}\label{eq:ordinary-isogeny-invariants}
    \Theta: \Lambda \rightarrow \{1, \cdots, n\}
\times \{1, \cdots, m\}\times \Z.
\end{equation}

We now show that $\Theta$ is injective.

\begin{lemma}\label{lem:flat-closure-of-generic-fibre}
    Let $S$ be an integral scheme over $k$ with generic point $\eta=\spec(K)$. Let $X$ be a smooth scheme over $S$. Let $Z$ be a flat closed subscheme of $X$. Then $Z$ is  isomorphic to the schematic closure of $Z_\eta$ in $X$. In particular, if $Z_1, Z_2$ are two flat closed subschemes  of $X$ such that $(Z_1)_{\bar{\eta}}\cong (Z_2)_{\bar{\eta}}$ as closed subschemes in $X_{\bar{\eta}}$, then $Z_1\cong Z_2$ as closed subschemes in $X$.
\end{lemma}

\begin{proof}
We can prove this result locally. Let $\spec(B)\subseteq X$, $\spec(A)\subseteq S$ be affine open subsets with $B$ a smooth $A$-algebra. Assume $Z\cap \spec(B) = \spec(B/I)$, where $B/I$ is a flat $A$-algebra. 
So, the definition ideal for the schematic closure of $\spec((B/I)\otimes_AK)$ in $\spec(B)$ is $\Ker(B\rightarrow B\otimes_AK\rightarrow (B/I)\otimes_AK)$. But since $B/I$ is flat over the domain $A$, it is torsion-free. So,  $\Ker(B\rightarrow B\otimes_AK\rightarrow (B/I)\otimes_AK)\cong I$. 

For the second statement, since $\bar{K}/K$ is faithfully flat, the ideal sheaves $\mI_1$ and $\mI_2$ for $(Z_1)_\eta$ and $(Z_2)_\eta$, respectively, are isomorphic over $K$ if and only if they are isomorphic over $\bar{K}$. So, their schematic closures in $X$ are isomorphic as closed subschemes in $X$.

\end{proof}

\begin{theorem}\label{thm:ordinary-theta-injectivity}
  Let  $(\mX_1, \lambda_1), (\mX_2, \lambda_2)\in \Lambda$. Then $(\mX_1, \lambda_1)\cong (\mX_2, \lambda_2)$ if $\Theta(\mX_1) = \Theta(\mX_2)$.
\end{theorem}

\begin{proof}

Let $$\phi: (\mX_1, \lambda_1)\dashrightarrow (\mX_2, \lambda_2)$$ be a $p$-power polarized quasi-isogeny inducing  $\Theta(\mX_1) = \Theta(\mX_2)$ over $C^\ord$.

So, $\D(\phi): \D(\mX_1)\dashrightarrow \D(\mX_2)$ is an isomorphism of $F$-crystals over $C^\ord$ by the snake lemma and hence $\phi$ induces an isomorphism on $p$-divisible groups over the geometric generic point $\bar{\eta}$ of $C$ by Dieudonn\'e theory.

Choose $h\gg 0$ such that $\phi'\coloneq p^h\phi: \mX_1\rightarrow \mX_2$ is an isogeny of abelian schemes. It satisfies  $\Ker(\phi')_{\bar{K}}\cong (\mX_1[p^h])_{\bar{K}}$. Then Lemma~ 
\ref{lem:flat-closure-of-generic-fibre} implies that $\Ker(\phi')\cong \mX_1[p^h]$ as closed subschemes in $\mX_1$. So, $\phi' = \varphi\circ p^h: \mX_1\rightarrow \mX_2$ with $\varphi: \mX_1\rightarrow \mX_2$  an isomorphism of abelian schemes over $C$. 
Since $\End_{\bar{K}}((\mX_1)_{\bar{K}}) =\Z$, $\varphi$ is polarized automatically and hence $\varphi^*\lambda_2=\lambda_1$.

\end{proof}

\begin{lemma}[Key lemma]\label{lem:frobenius-on-ordinary-isogeny-invariants}
    Let $(\mX, \lambda)\in \Lambda$ with $\Theta(\mX) = (i, j, d)$. Then $(\mX^{(p/C)}, \lambda')$ satisfies $\Theta(\mX^{(p/C)}) = (i, j, d+1)$.
\end{lemma}

\begin{proof}
    The Frobenius acts by an isomorphism on the unit-root object and by $p$ times an isomorphism on the co-unit-root object by definition
\end{proof}

\begin{proof}[Proof of Theorem~\ref{thm:finiteness-within-isogeny-class} (Ordinary Case)]
 By Theorem~\ref{thm:ordinary-theta-injectivity}, the isomorphism classes in $\Lambda$ can be identified with $(i, j, d)$, with $i,j$ bounded. The preceding lemma shows that for fixed $i,j$ with $d\neq d'$, one can use Frobenius to relate these two. Finally, after some finite \'etale base change, we can assume $\mX/C$ (and hence all abelian schemes in this isogeny class) has semistable reduction. Let $\mG/\overline{C}$ be its semi-abelian extension. So, $\deg(s^*\Omega_{\mG^{(p/\overline{C})}/\overline{C}}) = p\deg(s^*\Omega_{\mG/\overline{C}})$. And Lemma~\ref{lem:nonnegative-hodge-degree} implies that for any possible $(i, j)$, there exists a smallest $d_0\in \Z$ such that $(i, j, d_0)\in \Image(\Theta)$.
\end{proof}

\subsubsection{Case II: Generically almost ordinary}\label{sec:almost-ordinary-isogeny-class}

An abelian variety of dimension $g\geq 2$ is almost ordinary if its
geometric $p$-rank is $g-1$. Over an algebraically closed field, its
$p$-divisible group decomposes as
\[
(\Q_p/\Z_p)^{g-1}\oplus I_{1,1}\oplus(\mu_{p^\infty})^{g-1},
\]
where $I_{1,1}$ denotes the one-dimensional formal group of height two.
By the classification of one-dimensional formal groups, this group is
unique up to isomorphism. We also write $I_{1,1}$ for its isomorphism class.

\begin{lemma}\label{lem:slope-one-half-lattices}
Let $W=W(k)$ and $L=W(k)[\frac{1}{p}]$. Let $H=\D(I_{1,1})[1/p]$, then there is an $L$-linear endomorphism $\Pi$ of $H$ commuting with $F$ and
satisfying $\Pi^2=p$. For any two $F$-stable $W$-lattices $M_0,M$ in
$H$, there is a unique $r\in\Z$ such that $M=\Pi^rM_0$.
\end{lemma}

\begin{proof}
Choose a basis $e_0,e_1$ of $H$ with $Fe_0=e_1$ and $Fe_1=pe_0$, and set
$M_*=We_0+We_1$. Define $\Pi$ by the same formulas on this basis,
extending linearly. Then $\Pi^2=p$, $\Pi F=F\Pi$, and $FM_*=\Pi M_*$.

Suppose first that $M\subsetneq M_*$. Choose $a$ with $p^aM_*\subset M$.
Since $F^{2a}M_*=p^aM_*$, $F$ acts nilpotently on $Q=M_*/M$.
Thus $Q/FQ\cong M_*/(FM_*+M)$ is a nonzero quotient of the one-dimensional residue space
$M_*/\Pi M_*$. The quotient map is an isomorphism, so $M\subseteq\Pi M_*$.
Consequently $\Pi^{-1}M$ is an $F$-stable sublattice of $M_*$ and
\[
\operatorname{length}_W(M_*/\Pi^{-1}M)
=\operatorname{length}_W(M_*/M)-1.
\]
Induction gives $M=\Pi^bM_*$ for some $b\geq 0$. Multiplication by a
power of $p=\Pi^2$ reduces an arbitrary lattice to this case.
Applying the result to both $M$ and $M_0$ gives the desired equality.
Uniqueness follows from $v_p(\det\Pi)=1$.
\end{proof}
As in the generically ordinary case, fix a $p$-power polarized isogeny
class $\Lambda$ and a representative $(\mX_0,\lambda_0)\in\Lambda$.
Let $U\subset C$ be the almost ordinary locus of $\mX_0$. Over $U$,
the $F$-crystal $\D\coloneq\D(\mX_0/U)$ has the slope filtration
\[
0\subset \D_0\subset \D_{\leqslant 1/2}\subset \D_{\leqslant 1}=\D.
\]
Here $\D_0$ is an irreducible unit-root object of rank $g-1$. The middle
graded piece $\D_{1/2}\coloneq\D_{\leqslant 1/2}/\D_0$ is isomorphic to
$\D(I_{1,1})$ at every geometric point of $U$, and
$\D_1\coloneq\D_{\leqslant 1}/\D_{\leqslant 1/2}$ is an irreducible
co-unit-root object of rank $g-1$.

Choose representatives $T_1,\ldots,T_n$ for the $F$-crystals occurring as
$W(k)$-lattices in $\D_0[\frac{1}{p}]$, up to multiplication by powers of $p$.

For $(\mX,\lambda)\in\Lambda$, choose a $p$-power polarized quasi-isogeny over $C$
\[
\phi:(\mX_0,\lambda_0)\dashrightarrow(\mX,\lambda),
\qquad \phi^*\lambda=p^l\lambda_0.
\]
With $U$ fixed, use the same notation for $\D(\mX/U)$ and its graded pieces.
Write $D,D_0,D_{1/2},D_1$ for the fibres of
$\D(\mX/U),\D_0(\mX/U),\D_{1/2}(\mX/U),\D_1(\mX/U)$, respectively,
at the geometric generic point $\bar\eta$. Then
$D\cong D_0\oplus D_{1/2}\oplus D_{1}$ as Dieudonn\'e modules over $\bar\eta$,
and $D_0\cong p^m(T_i)_{\bar\eta}$ inside $V_0$ for some $i\in\{1,\ldots,n\}$.

Let $V=(\D)_{\bar\eta}[\frac{1}{p}]$ and write $V\cong V_0\oplus V_{1/2}\oplus V_1$ for its slope decomposition. Write $W_{\bar{\eta}}\coloneq W(\bar{K})$ and $L_{\bar{\eta}}\coloneq W_{\bar{\eta}}[\frac{1}{p}]$.

Let
\[
\langle-,-\rangle_{\lambda_0}:V\times V\longrightarrow L_{\bar{\eta}}
\]
be the pairing induced by the principal polarization $\lambda_0$. 
For a full lattice $M\subset V$, write
$$M^\vee\cong\Hom_{W_{\bar{\eta}}}(M,W_{\bar{\eta}})$$ for the dual of the underlying free
$W_{\bar{\eta}}$-module. The principal polarization gives the description
\[
M^\vee \cong \{v\in V; \langle v,M\rangle_{\lambda_0}\subset W_{\bar{\eta}}\}.
\]
The principal polarization $\lambda$ on $D$ induces the pairing
\[
\langle-,-\rangle_{\lambda}=p^{-l}\langle-,-\rangle_{\lambda_0}.
\]
Hence
\[
\begin{aligned}
D_1
&= \{v\in V_1; \langle v,D_0\rangle_{\lambda}\subset W_{\bar{\eta}}\}\\
&= \{v\in V_1; p^{-l}\langle v,D_0\rangle_{\lambda_0}\subset W_{\bar{\eta}}\}\\
&= (p^{-l}D_0)^\vee\\
&= p^{l-m}(T_i)_{\bar{\eta}}^\vee.
\end{aligned}
\] 
Similarly, Lemma~\ref{lem:slope-one-half-lattices} gives
$D_{1/2}=\Pi^rM_0$ for some $r\in \Z$.
Take $M_0=(\D_{1/2})_{\bar\eta}$, so that $M_0^\vee= M_0$.
Then
\[
\begin{aligned}
D_{1/2}
&= \{v\in V_{1/2}; \langle v,D_{1/2}\rangle_{\lambda}\subset W_{\bar{\eta}}\}\\
&= \{v\in V_{1/2}; p^{-l}\langle v,\Pi^rM_0\rangle_{\lambda_0}\subset W_{\bar{\eta}}\}\\
&= (p^{-l}\Pi^rM_0)^\vee\\
&= p^{l-r}\Pi^rM_0.
\end{aligned}
\]
It follows that $r=l$. The dual-lattice calculation uses the identity
$T^\dagger=\Tr(T)I-T$ for an endomorphism $T\in M_2(K)$ of a
two-dimensional symplectic $K$-vector space, where $\sqrt{p}\notin K$.
In particular, $\Pi^\dagger=-\Pi$ since $\Pi^2=pI$.

Thus, for each $(\mX,\lambda)\in\Lambda$, we have
\[
(D_0,D_{1/2},D_1)
=(p^m(T_i)_{\bar\eta},\Pi^lM_0,p^{l-m}(T_i)_{\bar\eta}^\vee).
\]
Multiplying by $p^{-m}$ gives the normalized triple
\[
((T_i)_{\bar\eta},\Pi^{l-2m}M_0,p^{l-2m}(T_i)_{\bar\eta}^\vee).
\]
Setting $N\coloneq l-2m$ gives a well-defined map
\[
\Theta:\Lambda\longrightarrow\{1,\ldots,n\}\times\Z,
\qquad (\mX,\lambda)\longmapsto(i,N).
\]
The injectivity of $\Theta$ follows as in the proof of
Theorem~\ref{thm:ordinary-theta-injectivity}. The following lemma describes
the effect of Frobenius pullback on $\Theta$.

\begin{lemma}\label{lem:frobenius-on-almost-ordinary-isogeny-invariants}
  If $(\mX,\lambda)\in\Lambda$ satisfies $\Theta(\mX)=(i,N)$, then its
Frobenius pullback $(\mX^{(p/C)},\lambda')$ satisfies
$\Theta(\mX^{(p/C)})=(i,N+1)$.
\end{lemma}

The almost ordinary case of Theorem~\ref{thm:finiteness-within-isogeny-class}
now follows by the same argument as in the ordinary case. This completes the proof.

\subsection{Failure of finiteness for general abelian schemes}\label{sec:discrete-failure-of-finiteness}

We note that such Shafarevich-type results can only be valid when $\mX/C$ is assumed to be generically ordinary or almost ordinary. If $\mX/C$ has generic $p$-rank less than $g-1$, families can vary along isogeny leaves. 

Let $\varphi: C\rightarrow \mA$ be a finite morphism whose induced abelian scheme has generic $p$-rank less than $g-1$ and such that $\End_{\bar{K}}(\mX_{\bar{K}})=\Z$ and $\varphi\in \mbH$ lies in a positive-dimensional connected component $\Pi$. Such an example exists by our discussion in Section~\ref{sec:newton-foliations-and-rigidity}. 
So, the Shafarevich-type finiteness statement fails ``continuously'' as $\Pi(k)$ is an infinite set.

In this section, we construct morphisms $\varphi_d: C\rightarrow \mA_g$ from a smooth proper curve $C$ such that the induced abelian scheme has generic $p$-rank $g-2$ and large $\ell$-adic monodromy $\Sp_{2g, \Q_\ell}$. The morphism $\varphi_d$ does not factor through Frobenius but $\deg(\varphi_d)\rightarrow \infty, d\rightarrow \infty$.

In particular, this shows that the connected components containing points $[\varphi]$ that induce large monodromy are also infinite in number up to Frobenius. Thus the Shafarevich-type finiteness statement also fails ``discretely''.

\subsubsection{Restricted Lie algebras}\label{sec:restricted-lie-algebras}

We first review the theory of restricted Lie algebras in positive characteristic. 
We will use the following equivalence frequently. For more details, see \cite[Expos\'e VIIA]{SGAIII_VII_A} or \cite[Appendix~A]{cheng2026nonliftabilityfamiliesabelianvarieties}.

\begin{theorem}[\cite{SGAIII_VII_A}, Expos\'e VIIA, Chapter 7]\label{thm:height-one-restricted-lie-equivalence}
Let $S$ be a locally Noetherian scheme of characteristic $p>0$. There is an equivalence of categories\[\Lie(\cdot/S):\text{FFGp}_S^{F\text{-tor}}\rightarrow p\text{-Lie}_{\mO_S},\]where $\text{FFGp}_S^{F\text{-tor}}$ is the category of finite flat commutative group schemes $G/S$ over $S$ such that the Frobenius $F_{G/S}:G\rightarrow G^{(p/S)}$ is trivial. Here $p\text{-Lie}_{\mO_S}$ is the category of locally free commutative restricted Lie algebras over $S$. Moreover, $p\text{-Lie}_{\mO_S}$ is equivalent to the category whose objects are pairs\[
    \{(\mE, \psi_\mE); \mE\in \text{Vect}_S, \psi_\mE\in \Hom_{\mO_S}(F^*_S\mE, \mE)\}
  \]with the natural morphisms.
\end{theorem}

Let $k$ be a field of characteristic $p>0$. Let $X$ be an abelian variety over $k$ with restricted Lie algebra $(\Lie(X/k), \psi: F_k^*\Lie(X/k)\rightarrow \Lie(X/k))$. We use $f(X)$ to denote the $p$-rank of $X$ and  $a(X)$ to denote the $a$-number of $X$. We recall that they can also be defined as\[
f(X) \coloneq \dim \bigcap_{n=0}^\infty \Image((F^n_k)^*\psi\circ\cdots\circ \psi),
\]and \[
a(X)\coloneq \dim \Ker(\psi).
\]

We use $\mA_g^{f= f_0}$ to denote the stratum of $p$-rank $f_0$ in $\mA_g$ and denote $$\mA_g^{f\geqslant r}=\bigcup_{f_0=r}^{g}\mA_g^{f=f_0}, \mA_g^{f\leqslant r}=\bigcup_{f_0=0}^{r}\mA_g^{f=f_0}. $$ 
It is known that $\mA_g^{f\leqslant r}$ has dimension\[
\frac{g(g+1)}{2} - g + r.
\]

We also consider the strata $\mA_{g}^{a=a_0}\subset \mA_{g}$ of principally polarizable abelian varieties with $a$-number $a_0$. It is known that \[
\mA_g^{a\geqslant r}\coloneq \bigcup_{a_0=r}^g\mA_g^{a=a_0}
\]has dimension\[
\frac{g(g+1)}{2}-\frac{r(r+1)}{2}.
\]

Let $G$ be a semi-abelian variety over $k$ with $p$-mapping $\psi: F^*_k\Lie(G/k)\rightarrow \Lie(G/k)$. We also define the $p$-rank and $a$-number of $G$ over $k$ to be \[f(G) \coloneq \dim \bigcap_{n=0}^\infty \Image((F^n_k)^*\psi\circ\cdots\circ \psi),
\]and \[
a(G)\coloneq \dim \Ker(\psi).
\]

If $G$ admits a torus-abelian variety decomposition\[
0\rightarrow T\rightarrow G\rightarrow B\rightarrow 0,
\]then it is clear that \[
f(G)=\rank(T)+f(B), 
\]and\[
a(G)=a(B).
\]

We recall the following well-known result.

\begin{corollary}\label{cor:p-rank-and-restricted-lie-algebra}
    Let $G$ be a semi-abelian variety over a field $k$ of characteristic $p>0$. Let $\psi: F_k^*\Lie(G/k)\rightarrow \Lie(G/k)$ be the $p$-mapping of $\Lie(X/k)$. Then the abelian variety quotient $B$ of $G$ is ordinary if and only if $\psi$ is injective. $G$ has good reduction and $p$-rank zero if and only if $\psi$ is nilpotent.
\end{corollary}

\subsubsection{A counter-example}\label{sec:p-rank-g-minus-two-counterexample}

Let $p\geqslant 3$ and $g\geqslant 5$. Let $S\coloneq \mA_g^{f=g-2}\cap \mA_{g}^{a=2}\subset \mA_g^{f\leqslant g-2}$ be the collection of principally polarized abelian varieties $(X,\lambda)$ with $p$-rank $g-2$ and $a$-number 2. $S$ is then an open dense subscheme of $\mA_g^{a=2}$ and hence has dimension $\frac{g(g+1)}{2}-3$.

Note that $S$ can also be characterized as the collection of principally polarized  abelian varieties $(X, \lambda)$ whose $p$-divisible groups admit decompositions \[
X[p^\infty]\cong (\Q_p/\Z_p\oplus \mu_{p^\infty})^{g-2}\oplus I_{1,1}^{\oplus 2},
\]where $I_{1.1}$ corresponds to the $p$-divisible group of a supersingular elliptic curve.

$S$ is also known to be the EO stratum of final type\[
\nu = (1,2,\cdots, g-2,g-2,g-2).
\]By the Hecke orbit conjecture, $S$ has large $\ell$-adic monodromy group $\Sp_{2g, \Q_\ell}$.  Since $\codim (\mA_g^\sat\setminus \mA_g) = g \geqslant 5$, one can find a smooth proper curve $C$ with a finite map $\varphi: C\rightarrow \mA_g$ that is generically contained in $S$ and has big $\ell$-adic monodromy $\Sp_{2g, \Q_\ell}$ by Theorem~\ref{thm:lefschetz-etale-fundamental-group}.

Let $K\coloneq K(C)$ be the function field and $X_0\coloneq (\mX_0)_K$ be the generic fibre. Consider the decomposition $$(X_0)_{\bar{K}}[p^\infty]\cong (\Q_p/\Z_p\oplus \mu_{p^\infty})^{\oplus g-2}\oplus I_{1,1}^{\oplus 2}$$ as $p$-divisible groups over $\bar{K}$. By \cite[Lemma~4.3]{Yu2006Supersingular}, there exists a subgroup scheme $H_0\subset I_{1,1}^{\oplus 2}$ that is isomorphic to $\alpha_p$, such that the isogeny $$\varphi: (X_0)_{\bar{K}}\rightarrow X$$ with kernel $H\coloneq (\mu_p)^{\oplus g-2}\oplus H_0$ induces a polarization $\lambda_{\bar{K}}$ on $X$ such that\[
\Ker(\lambda)\cong \alpha_p^2,\]and \[
p(\lambda_0)_{\bar{K}} = \varphi^*\lambda_{\bar{K}}.
\]

Choose a finite cover $\pi: C'\rightarrow C$ such that $H$ can be defined over $K'\coloneq K(C')$. So, we may assume without loss of generality that $\varphi$ and $X$ are defined over $K$. Let $\mX$ be the N\'eron model of $X$ over $C$. It therefore has good reduction everywhere and has large $\ell$-adic monodromy group $\Sp_{2g, \Q_\ell}$. Let \[
\tilde{\varphi}: \mX_0\rightarrow \mX
\]be the extended isogeny between N\'eron models. Let $\mH\coloneq \Ker(\tilde{\varphi})$ be the kernel of $\tilde{\varphi}$. It is a subgroup scheme of $\mX_0[p]$ and is isotropic for the polarization $p\lambda_0$. In particular, $\lambda_K$ can be extended to a polarization\[
\lambda: \mX\rightarrow \mX^t
\]such that $p\lambda_0 = \tilde{\varphi}^*\lambda$ and $\Ker(\lambda)_K\cong \alpha_p^2$. $\Ker(\lambda)\subset \mX[F]$ obviously. So, $\Lie(\Ker(\lambda)/C)$ is a restricted Lie algebra with $p$-mapping $\psi: F_C^*\Lie(\Ker(\lambda)/C)\rightarrow \Lie(\Ker(\lambda)/C)$. $\psi$ is generically zero and hence zero everywhere. In particular, $\Ker(\lambda)$ is locally isomorphic to $\alpha_p^2$.

So, we have a polarized abelian scheme $(\mX, \lambda)$ of generic $p$-rank $g-2$ over a smooth proper curve $C$ with large $\ell$-adic monodromy $\Sp_{2g, \Q_\ell}$ and with $\mK\coloneq \Ker(\lambda)$ locally isomorphic to $\alpha_p^2$. In particular, $\Lie(\mK/C)$ is a rank-two restricted Lie subalgebra of $\Lie(\mX/C)$.

We fix an ample line bundle $\mL$ of degree one over $C$. Then there exists $n_0\gg 0 $ such that $\Lie(\mK/C)\otimes \mL^{\otimes n}$ is globally generated for all $n\gg n_0$ by Serre's theorem. 

\begin{lemma}\label{lem:nowhere-vanishing-section}
  Let $\mE$ be a globally generated vector bundle of rank $r$ on a smooth variety $X$ of dimension $n$ over $k$ with $r>n$. Then $\mE$ admits a  nowhere vanishing global section. In particular, there exists a short exact sequence of vector bundles\[
0\rightarrow \mO_X\rightarrow \mE\rightarrow \mathcal{Q}\rightarrow 0.
  \]
\end{lemma}

\begin{proof}
Since $\mE$ is globally generated, we may choose finitely many global sections $s_1,\cdots, s_N\in H^0(X, \mE)$ generating $\mE$. Thus there is a surjection\[
\pi: \mO_X^{\oplus N}\twoheadrightarrow \mE.
\]Consider the incidence variety\[
Z\coloneq\{(x, v)\in X\times \A^N; \sum_{i=1}^Nv_is_i(x) = 0\}
\]with two projections\[
\pi_1: Z\rightarrow X, \pi_2: Z\rightarrow \A^N.
\]For any $x\in X$, since the global sections generate $\mE_x$, the linear map\[
k^N\rightarrow \mE_x, (v_1,\cdots, v_N)\mapsto \sum v_is_i(x)
\]is surjective. So, \[
\dim \pi_1^{-1}(x) = N-r
\]for any $x\in X$.
 So,\[
\dim Z = n+N-r <N 
\] by assumption. In particular, $\pi_2: Z\rightarrow \A^N$ cannot be surjective. Let $v\in \A^N\setminus\pi_2(Z)$. Then the global section\[
s = \sum_{i=1}^Nv_is_i\in H^0(X, \mE)
\]is nowhere vanishing.

Finally, the nowhere vanishing global section induces an injection\[
s: \mO_X\rightarrow \mE.
\]Since $s$ is nowhere vanishing, this injection is locally split. In particular, $\Coker(s)$ is locally free of rank $r-1$.
    
\end{proof}

So, there exists a short exact sequence of vector bundles over $C$,\[
0\rightarrow \mO_C\rightarrow \Lie(\mK/C)\otimes \mL^{\otimes n}\rightarrow \mathcal{Q}\rightarrow 0.
\]

In particular, $\Lie(\mK/C)$ contains a line subbundle $\mL^{\otimes (-n)}$ for any $n\gg n_0$. By Theorem~\ref{thm:height-one-restricted-lie-equivalence}, this corresponds to a finite flat subgroup scheme $\mH_n\subset \mK$ over $C$ that is locally isomorphic to $\alpha_p$.

\begin{lemma}\label{lem:alternating-pairings-on-alpha-p}
    Let $k$ be a field of characteristic $p>2$. Every bilinear alternating pairing\[
    b: \alpha_p\times \alpha_p\rightarrow \G_m
    \]over $k$ is trivial.
\end{lemma}

\begin{proof}
Any such bilinear pairing $b$ is given by a unit of the form\[
b(x,y)= \sum_{i=0}^{p-1}\frac{(axy)^i}{i!}
\] in $k[x, y]/(x^p, y^p)$ for some $a\in k$.
Since $b$ is alternating, $b(x,x)=1$. So, $a=0$ as $p\geqslant 3$. 
\end{proof}

Let $\mY_n\coloneq \mX/\mH_n$
be the fppf quotient. It has a principal polarization induced from $\lambda$ by Lemma~\ref{lem:alternating-pairings-on-alpha-p}.
There is an exact sequence of group schemes\[
0\rightarrow \mH_n\rightarrow \mX[F]\rightarrow \mY_n[F]\rightarrow \mH_n^{(p/C)}\rightarrow 0,
\]which gives an exact sequence of restricted Lie algebras\[
0\rightarrow \mL^{\otimes(-n)}\rightarrow \Lie(\mX/C)\rightarrow \Lie(\mY_n/C)\rightarrow \mL^{\otimes (-pn)}\rightarrow 0.
\]

Let $d\coloneq -\deg(\Lie(\mX/C))$ be the Hodge degree of $\mX/C$. Then the Hodge degree of $\mY_n/C$ is  \[
d_n\coloneq -\deg(\Lie(\mY_n/C)) = d + (p-1)n.
\]Choose arbitrarily large $n$ satisfying $n\geqslant n_0$ and $p\nmid d-n$. Then $p\nmid d_n$ and the induced modular morphism \[
\varphi_n: C\rightarrow \mA_g
\]for $\mY_n/C$ cannot factor through $F_C$. In particular, we have obtained infinitely many principally polarized abelian schemes over $C$ with large monodromy $\Sp_{2g, \Q_\ell}$ and generic $p$-rank $g-2$ whose modular morphisms do not factor through the Frobenius of $C$.

\section{Positivity of Hodge bundles and infinitesimal rigidity of modular morphisms}\label{sec:hodge-positivity-and-infinitesimal-rigidity}

\subsection{Positivity of vector bundles}\label{sec:vector-bundle-positivity}
We fix an algebraically closed field $k$ of characteristic $p>0$ and let $C$ be a smooth proper curve over $k$.  Let $\mE$ be a vector bundle over $C$. We say that $\mE$ is ample (resp. nef) if $\mO_{\mbP(\mE)}(1)$ is an ample (resp. nef) line bundle over $\mbP(\mE)\coloneq \underline{\text{Proj}}_{C}(\Sym^\bullet \mE)$.

Suppose\[
0=\mF_0\subset \mF_1\subset \cdots\subset \mF_n = \mE
\]is the Harder--Narasimhan filtration of $\mE$, with slopes\[
\mu(\mF_1/\mF_0)>\cdots \mu(\mF_n/\mF_{n-1}).
\]We then define $\mu_{\max}(\mE)\coloneq \mu(\mF_1/\mF_0)$ and $\mu_{\min}(\mE)\coloneq \mu(\mF_n/\mF_{n-1})$.

\begin{definition}\label{def:strong-semistability}
    A vector bundle $\mE$ is said to be strongly semistable if $(F_C^n)^*\mE$ is semistable for every $n\geqslant 0$.
\end{definition}

\begin{remark}\label{rem:failure-of-strong-semistability}
  A semistable vector bundle might not be strongly semistable. For example, see \cite{cheng2026nonliftabilityfamiliesabelianvarieties}.
\end{remark}

\begin{theorem}[\cite{semistable_sheaves_langer}, Theorem~2.7]\label{thm:langer-strong-harder-narasimhan-filtration}
There exists $N_0\gg 0$ such that, for every $N\geqslant N_0$, $(F_C^N)^*\mE$ has a Harder--Narasimhan filtration with strongly semistable graded quotients.
\end{theorem}

In particular, the following two slopes are well-defined\[
\bar{\mu}_{\max}(\mE)\coloneq \lim_{n\rightarrow \infty}\frac{\mu_{\max}((F_C^n)^*\mE)}{p^n}, \bar{\mu}_{\min}(\mE)\coloneq \lim_{n\rightarrow \infty}\frac{\mu_{\min}((F_C^n)^*\mE)}{p^n}.
\]And $\mE$ is ample (resp. nef) if and only if $\bar{\mu}_{\min}(\mE)>0$ (resp. $\bar{\mu}_{\min}(\mE)\geqslant 0)$ by \cite[Theorem~2.1]{Barton_tensor_ample}.

\subsection{Positivity of Hodge bundles}\label{sec:hodge-bundle-positivity}

Let $K=k(C)$ be the function field of a smooth proper curve $C$ over $k$. Let $X/K$ be an abelian variety with semistable reduction everywhere and N\'eron model $\mN$ over $C$. Let $\mG=\mN^0$ be the resulting semi-abelian scheme with unit section $s$. Then $\det(s^*\Omega_{\mG/C})$ is nef, and it has degree zero precisely when $X$ is isotrivial, by Lemma~\ref{lem:nonnegative-hodge-degree}.
In the presence of a principal polarization and full level structure, $\det(s^*\Omega_{\mG/C})$ is ample if and only if the moduli morphism $\varphi: C\rightarrow \mA_{g}^\tor$ is finite.

The positivity of $s^*\Omega_{\mG/C}$ is more complicated. We study the positivity of $\Lie(\mN/C)\cong \Lie(\mG/C)$ under various assumptions on the $p$-rank of $X$.

\subsubsection{Generically ordinary}\label{sec:ordinary-hodge-positivity}

We first assume that  $X$ is ordinary.
For completeness, we include a proof of the following theorem of Rössler \cite{Rossler2015}, \cite{Rossler2020PurelyInseparableII}. 

\begin{theorem}[Rössler, \cite{Rossler2015}, \cite{Rossler2020PurelyInseparableII}]\label{thm:rossler-ordinary-hodge-slopes}
In the setting  above, \begin{enumerate}[label=\textup{(\arabic*)},leftmargin=*]

\item $\bar{\mu}_{\max}(\Lie(\mG/C))\leqslant 0$;

\item If $\bar{\mu}_{\max}(\Lie(\mG/C))=0$, there exists a finite flat multiplicative type subgroup scheme $\mH\subset\mG[F]$ over $C$ such that $\Lie(\mH/C)$ has positive rank.

\item If $\mG_s$ has $p$-rank zero for some $s\in C$,  then $\bar{\mu}_{\max}(\Lie(\mG/C))<0$;

\end{enumerate}
\end{theorem}

\begin{proof}
\begin{enumerate}[label=\textup{(\arabic*)},leftmargin=*]
    
\item Let $\mY/C$ be a semi-abelian scheme whose generic fibre is an ordinary abelian variety, the $p$-mapping $\psi: F_C^*\Lie(\mY/C)\rightarrow \Lie(\mY/C)$ is generically injective by Corollary~\ref{cor:p-rank-and-restricted-lie-algebra} and hence has trivial kernel. Let $\mF\subset \Lie(\mY/C)$ be the  maximal destabilizing subsheaf and consider the injection $F_C^*\mF\hookrightarrow \Lie(\mY/C)$. As $$\mu(F_C^*\mF)=p\mu(\mF)\leqslant \mu(\mF)$$ by the construction of the maximal destabilizing subsheaf, we know $$\mu(\mF)=\mu_{\max}(\Lie(\mY/C))\leqslant 0.$$

As \[
\bar{\mu}_{\max}(\Lie(\mG/C)) = \frac{\mu_{\max}((F_C^n)^*\Lie(\mG/C))}{p^n} = \frac{\mu_{\max}(\Lie(\mG^{(p^n)})/C)}{p^n}
\]for some $n\gg 0$ and $\mG^{(p^n)}/C$
is still a semi-abelian scheme that is  generically an ordinary abelian variety, the statement follows.

\item Suppose $\bar{\mu}_{\max}(\Lie(\mG/C))=0$. Choose $n\gg 0$ so that the Harder--Narasimhan filtration of $\Lie(\mG'/C)$ for $\mG'\coloneq \mG^{(p^n)}$ has strongly semistable graded quotients. Let $\mF\subset \Lie(\mG'/C)$ be the maximal destabilizing subsheaf. Then, we have $\mu(\mF)=0$. Let $\psi: F_C^*\Lie(\mG'/C)\rightarrow \Lie(\mG'/C)$ denote the $p$-mapping of $\Lie(\mG'/C)$.

$\psi: F_C^*\mF\hookrightarrow F_C^*\Lie(\mG'/C)\rightarrow \Lie(\mG'/C)$ must factor through $\mF$ by slope comparison. So, $\psi: F_C^*\mF\rightarrow \mF$ is a well-defined morphism and $\mF\subset \Lie(\mG'/C)$ is a restricted Lie subalgebra. Since $\psi$ is injective, the morphism between semistable vector bundles of slope zero $\psi: F_C^*\mF\rightarrow \mF$ must be an isomorphism. In particular, $\mF$ corresponds to a finite flat subgroup scheme $\mH'/C$ of $\mG'$ of multiplicative type by Theorem~\ref{thm:height-one-restricted-lie-equivalence}.

We now show that $\mH'$ descends to a subgroup scheme of $\mG$. By induction, it suffices to show that if $\mG/C$ is a semi-abelian scheme whose generic fibre is an ordinary abelian variety and $\mG'\coloneq \mG^{(p/C)}$ has a finite flat subgroup scheme $\mH'$ of multiplicative type, then $\mH'\cong \mH^{(p/C)}$ for a finite flat subgroup scheme $\mH\subset \mG$ of multiplicative type.

Let $\psi: F_C^*\Lie(\mG/C)\rightarrow \Lie(\mG/C)$ be the $p$-mapping and consider the diagram

\[\begin{tikzcd}
	{F_C^*\Lie(\mH'/C)} & {F_C^*\Lie(\mG'/C)} & {(F_C^2)^*\Lie(\mG/C)} && {F_C^*\Lie(\mG/C)} \\
	\\
	{\Lie(\mH'/C)} & {\Lie(\mG'/C)} & {F_C^*\Lie(\mG/C)} && {\Lie(\mG/C)}
	\arrow[hook, from=1-1, to=1-2]
	\arrow["\cong"', from=1-1, to=3-1]
	\arrow["\cong"', from=1-2, to=1-3]
	\arrow["{F_C^*\psi}", from=1-2, to=3-2]
	\arrow["{F_C^*\psi}"', hook, from=1-3, to=1-5]
	\arrow["{F_C^*\psi}", from=1-3, to=3-3]
	\arrow["\psi"', from=1-5, to=3-5]
	\arrow[hook, from=3-1, to=3-2]
	\arrow["\cong"', from=3-2, to=3-3]
	\arrow["\psi", hook, from=3-3, to=3-5]
\end{tikzcd}\]
By Theorem~\ref{thm:height-one-restricted-lie-equivalence}, this diagram gives a morphism $\mH'\rightarrow \mG[F]$.
We show that this morphism is a closed immersion. It suffices to show the composite $\Lie(\mH')\rightarrow \Lie(\mG/C)$ has locally free cokernel.

As $\Lie(\mH'/C)$ satisfies $(F_C^n)^*\Lie(\mH'/C)\cong \Lie(\mH'/C)$ for any $n\geqslant 0$, $\Lie(\mH'/C)$ is semistable of slope zero. So, the map $\Lie(\mH'/C)\rightarrow \Lie(\mG/C)$ factors through the maximal destabilizing sheaf $\mF$ of $\Lie(\mG/C)$, which is semistable of slope zero by the preceding argument. As the category of semistable locally free sheaves of slope zero is abelian, the cokernel of the map $\Lie(\mH'/C)\rightarrow \Lie(\mG/C)$ is also locally free.

\item The third statement follows from the second by the definition of $p$-rank and the classification of $p$-divisible groups associated to abelian varieties. 
\end{enumerate}
\end{proof}

\begin{corollary}\label{cor:ampleness-and-multiplicative-subgroups}
In the same setting, $\bar{\mu}_{\max}(\Lie(\mG/C))=0$ if and only if $\mu_{\max}(\Lie(\mG/C))=0$. In particular, $\mu_{\max}(\Lie(\mG/C))<0$ if and only if $\mG[F]$ has no nontrivial finite flat subgroup scheme of multiplicative type over $C$.
\end{corollary}

\begin{proof}
By Theorem~\ref{thm:rossler-ordinary-hodge-slopes} (1), the equality
$\mu_{\max}(\Lie(\mG/C))=0$
implies that $\bar{\mu}_{\max}(\Lie(\mG/C))=0,$
since one always has $\bar{\mu}_{\max}(\Lie(\mG/C))\geqslant\mu_{\max}(\Lie(\mG/C)).$

On the other hand, if $\bar{\mu}_{\max}(\Lie(\mG/C))=0$, there exists a finite flat subgroup of multiplicative type $\mH\subset \mG[F]$. It induces an embedding of restricted Lie algebras $\Lie(\mH/C)\subset \Lie(\mG/C)$. Since $\mH$ is of multiplicative type, the $p$-mapping $F_C^*\Lie(\mH/C)\rightarrow \Lie(\mH/C)$ is an isomorphism. In particular, $\deg(\Lie(\mH/C))=0$ and $\mu_{\max}(\Lie(\mG/C))=0$.
\end{proof}

\subsubsection{Generically almost ordinary}\label{sec:almost-ordinary-hodge-positivity}

Let $g\geqslant 2$. We recall that an abelian variety is almost ordinary if $f(X)=g-1$.

\begin{theorem}\label{thm:almost-ordinary-hodge-nefness}
    If $X$ is principally polarized and almost ordinary, then $\bar{\mu}_{\max}(\Lie(\mG/C))\leqslant 0$.
\end{theorem}

\begin{proof}

Without loss of generality, we may assume that the HN filtration of  $\Lie(\mG/C)$ has strongly semistable graded quotients. Let $\mF\subset \Lie(\mG/C)$ be the maximal destabilizing subsheaf. Suppose $\mu(\mF) > 0$.

Let $\psi: F_C^*\Lie(\mG/C)\rightarrow \Lie(\mG/C)$ be the $p$-mapping. Since $X$ is principally polarized, one has an identification $$\Ker(\psi)^\vee\cong \Coker(\psi)^{\text{tf}}.$$
Since $F_C^*\mF$ is semistable with slope $$\mu(F_C^*\mF) = p\mu(\mF) > \mu(\mF)=\mu_{\max}(\Lie(\mG/C)),$$
$\psi(F_C^*\mF)=0$. Since $f(X)=g-1$ and hence $a(X)=1$, $\Ker(\psi)$ is a line bundle. Thus $\mF$ is a line bundle and $F_C^*\mF =\Ker(\psi)$. 

Consider the  map\[
i: \mF\hookrightarrow \Lie(\mG/C)\twoheadrightarrow \Coker(\psi)^{\text{tf}} \cong (\Ker(\psi))^\vee \cong \mF^{\otimes (-p)}.
\] We claim that $i$ is nonzero, which contradicts $\deg(\mF)>0$.  Consider the short exact sequence of restricted Lie algebras\[
0\rightarrow \mF\rightarrow \Lie(\mG/C)\rightarrow \mathcal{Q}\rightarrow 0.
\]Since $f(X)=g-1$, $\mathcal{Q}$ corresponds to a finite flat group scheme of height one that is generically of multiplicative type. In particular, the $p$-mapping $\psi: F_C^*\mathcal{Q}\rightarrow \mathcal{Q}$ is generically injective. So, $\Image(\psi)\cap \mF = 0$. 

The vector bundle $\Ker(i)$ over $C$ fits into a short exact sequence \[
0\rightarrow \Image(\psi)\cap \mF\rightarrow \Ker(i)\rightarrow \mT\rightarrow 0,
\]where $\mT$ is a torsion sheaf. So, $\Ker(i)$ must be trivial.

\end{proof}

\begin{theorem}\label{thm:almost-ordinary-hodge-ampleness}
  Suppose $X$ is principally polarized and almost ordinary. Assume that $f: \mG\rightarrow C$ is non-constant and has $a$-number one everywhere. If some fibre $\mG_s$, with $s\in C$, has $p$-rank zero, then $\bar{\mu}_{\max}(\Lie(\mG/C))< 0$.
\end{theorem}

\begin{proof}
Without loss of generality, we can assume that the Harder-Narasimhan filtration of $\Lie(\mG/C)$ has strongly semistable graded quotients.

Let $\psi:F_C^*\Lie(\mG/C)\rightarrow\Lie(\mG/C)$ be the $p$-mapping. The fibrewise kernel has dimension one by hypothesis, so $\Coker(\psi)$ is locally free.

So, $\Coker(\psi)\cong \Ker(\psi)^\vee$ and there exists an exact sequence of vector bundles\begin{equation}\label{eq:almost-ordinary-lie-sequence}
    0\rightarrow \Ker(\psi)\rightarrow F_C^*\Lie(\mG/C)\rightarrow \Lie(\mG/C)\rightarrow (\Ker(\psi))^\vee\rightarrow 0.
\end{equation}

If $\bar{\mu}_{\max}(\Lie(\mG/C))=\mu_{\max}(\Lie(\mG/C))\geqslant 0$, then the maximal destabilizing subsheaf $\mF\subset \Lie(\mG/C)$  has  slope zero by Theorem~\ref{thm:almost-ordinary-hodge-nefness}. By slope comparison, \[
\psi: F_C^*\mF\rightarrow F_C^*\Lie(\mG/C)\rightarrow \Lie(\mG/C)
\]must factor through \[
\psi: F_C^*\mF\rightarrow \mF.
\]On the other hand, since the category of semistable vector bundles of slope zero is abelian, $\mF'\coloneq \Image(\psi: F_C^*\mF\rightarrow \mF)\subseteq\mF$ is a subbundle and induces an isomorphism\[
\psi: F_C^*\mF'\rightarrow \mF'.
\]So, $\mF'$ corresponds to a finite flat subgroup scheme of multiplicative type in $\mG[F]$. Since the $p$-rank is zero for some fibre $\mG_s$, $\mF'$ must be trivial and hence\[
\psi: F_C^*\mF\rightarrow \mF
\] is the zero morphism and $\mF\subseteq \Ker(\psi)$. As $\mG/C$ has $a$-number one everywhere, $\Ker(\psi)$ is a line bundle and so is $\mF$. In particular,\[
\deg(\Ker(\psi))\geqslant \deg(\mF) =0.
\]

However, \[
\deg(\Ker(\psi)) = \frac{p-1}{2}\deg(\Lie(\mG/C))<0 
\]by \eqref{eq:almost-ordinary-lie-sequence} and the non-constancy of $\mG$ (Lemma~\ref{lem:nonnegative-hodge-degree}). This is a contradiction.

\end{proof}

\begin{remark}\label{rem:almost-ordinary-positivity-hypotheses}
\begin{enumerate}[label=\textup{(\arabic*)},leftmargin=*]
\item Theorem~\ref{thm:almost-ordinary-hodge-nefness} and Theorem~\ref{thm:almost-ordinary-hodge-ampleness} are also valid if the polarization of $X$ has degree prime to $p$.

\item Theorem~\ref{thm:almost-ordinary-hodge-ampleness} is no longer true if one drops the condition that $\mG/C$ has $a$-number one everywhere. Indeed, choose a principally polarized generically ordinary abelian scheme $\mX/C$ over a smooth proper curve $C$ such that $f(\mX_s)=0$ for some fibre. Let $E_0$ be a supersingular elliptic curve and consider the abelian scheme $\mX'\coloneq \mX\times_C(E_0\times_kC)$, which is principally polarized and generically almost ordinary, with $f(\mX'_s) =0 $ for some fibre. The Hodge bundle of $\mX'/C$ has $\mO_C$ as a direct summand and is therefore not ample.
 
 \item   Theorem~\ref{thm:almost-ordinary-hodge-nefness} can fail if $p$ divides the degree of the polarization of $X$. Consider the $a$-number one locus $\mA_g^{a=1}$, whose schematic closure $\overline{\mA_{g}^{a=1}}^{\mA_g^\sat}\subset \mA_g^{\sat}$ inside the Satake compactification admits a decomposition\[
 \overline{\mA_{g}^{a=1}}^{\mA_g^\sat} = \mA_{g}^{a=1}\sqcup \mA_{g}^{a\geqslant 2}\sqcup  (\overline{\mA_{g}^{a=1}}^{\mA_g^\sat}\cap (\mA_g^\sat\setminus \mA_g)).
 \]As $\dim(\mA_{g}^{a\geqslant 1}) = \frac{g(g+1)}{2}-1$,  $\dim(\mA_{g}^{a\geqslant 2}) = \frac{g(g+1)}{2}-3$ and $\dim (\overline{\mA_{g}^{a=1}}^{\mA_g^\sat}\cap (\mA_g^\sat\setminus \mA_g))\leqslant \frac{g(g+1)}{2} - g$, one can use Bertini's theorem to produce a smooth proper curve $C$ with a finite morphism\[
 \varphi: C\rightarrow \mA_g^{a=1}.
 \] Let $f: \mX\rightarrow C$ be the induced abelian scheme with restricted Lie algebra\[
 \psi: F_C^*\Lie(\mX/C)\rightarrow \Lie(\mX/C).
 \]As in \eqref{eq:almost-ordinary-lie-sequence}, there exists an exact sequence of vector bundles\begin{equation}\label{eq:lie-sequence-on-the-a-number-one-locus}
    0\rightarrow \Ker(\psi)\rightarrow F_C^*\Lie(\mX/C)\rightarrow \Lie(\mX/C)\rightarrow (\Ker(\psi))^\vee\rightarrow 0.
\end{equation}In particular, $\Image(\psi)\subset \Lie(\mX/C)$ is a restricted Lie subalgebra with torsion-free cokernel. So, $\Image(\psi)\subset \Lie(\mX/C)$ corresponds to a finite flat subgroup scheme $\mH\subset \mX[F]$. 

Consider the fppf quotient $\mY\coloneq \mX/\mH$, which is still generically almost ordinary but need not admit  a principal polarization. Moreover, there exists an exact sequence of vector bundles as in Section~\ref{sec:p-rank-g-minus-two-counterexample}:\[
0\rightarrow \Image(\psi)\rightarrow \Lie(\mX/C)\rightarrow \Lie(\mY/C)\rightarrow F_C^*\Image(\psi)\rightarrow 0.
\]In particular,\[
(\Ker(\psi))^\vee\hookrightarrow \Lie(\mY/C)
\]is a subbundle. But \[
\deg(\Ker(\psi)^\vee) = -\frac{p-1}{2}\deg(\Lie(\mX/C))>0.
\]So, $\mu_{\max}(\Lie(\mY/C)) >0 $.

Since $\mA_{g}^{f=g-1}\subset \mA_{g}^{a=1}$, $\mA_{g}^{a=1}$ has big $\ell$-adic monodromy $\Sp_{2g, \Q_\ell}$ by the Hecke orbit conjecture. So, the curve $C$ in this example can also be chosen to have big $\ell$-adic monodromy $\Sp_{2g, \Q_\ell}$.

\end{enumerate}
\end{remark}

\subsubsection{Other cases}\label{sec:nonnef-hodge-bundles}

If $X$ has $p$-rank less than $g-1$, then one can no longer expect the Hodge bundle to be nef in general. 

We showed in \cite{cheng2026nonliftabilityfamiliesabelianvarieties} that if $f(X)=0$, then $\bar{\mu}_{\max}(\Lie(\mG/C)) > 0$. If $\psi:C\rightarrow \mA_g$ has image contained in an isogeny leaf, then $\mu_{\max}(\Lie(\mG/C)) > 0$.

Moreover, we can consider the example provided in Section~\ref{sec:p-rank-g-minus-two-counterexample}. For any $n\gg n_0$, there are exact sequences of restricted Lie algebras
\[
0\rightarrow \mL^{\otimes(-n)}\rightarrow \Lie(\mK/C)\rightarrow \mathcal{Q}_n\rightarrow 0,
\]and 
\[
0\rightarrow \mL^{\otimes(-n)}\rightarrow \Lie(\mX/C)\rightarrow \Lie(\mY/C)\rightarrow \mL^{\otimes(-pn)}\rightarrow 0.
\]
Choose $n\gg 0$ so that $\deg(\mathcal{Q}_n) = n + \deg(\Lie(\mK/C)) > 0$. So, \[
\mu_{\max}(\Lie(\mY/C))\geqslant \deg(\mathcal{Q}_n)>0.
\]

In particular, we have obtained an example of a principally polarized abelian scheme $\mY_n/C$ with generic $p$-rank $g-2$, large monodromy $\Sp_{2g, \Q_\ell}$, and $\mu_{\max}(\Lie(\mY_n/C)) > 0$ over a smooth proper curve $C$.

\subsection{Infinitesimal rigidity of modular morphisms}\label{sec:infinitesimal-rigidity-criteria}

Let $\varphi: C\rightarrow \mA_g^\tor$ be a finite morphism from a smooth proper curve $C$ whose image meets $\mA_g$. Let $D\coloneq \varphi^{-1}(\mA_g^\tor\setminus \mA_g)$ be the finite set of places of possible bad reduction. Recall that $\varphi$ is infinitesimally rigid (with respect to $D$) if $T_{[\varphi]}\underline{\Hom}((C, D), (\mA_g^\tor, \mD_\infty)) = 0$.

Let $f:\mG\rightarrow C$ be the induced semi-abelian scheme with unit section $s$. Then \[ T_{[\varphi]}\underline{\Hom}((C,D),(\mA_g^\tor,\mD_\infty))\cong H^0(C,\Sym^2(\Lie(\mG/C)^\vee)^\vee). \]

\begin{lemma}\label{lem:symmetric-squares-and-global-sections}
    Let $C$ be a smooth proper curve over a field $k$ of characteristic $p>0$. Let $\mE$ be a vector bundle over $C$.\begin{enumerate}[label=\textup{(\arabic*)},leftmargin=*]

    \item  If $H^0(C, \mE)\neq 0$, then $H^0(C, \Sym^2(\mE^\vee)^\vee)$ is nonzero.
    
    \item If $\mE$ is ample, then so is $\Sym^2\mE$.

    \item If $\mE$ is ample, then $H^0(C, \mE^\vee) = 0$.
    
    \end{enumerate}
\end{lemma}

\begin{proof}

\begin{enumerate}[label=\textup{(\arabic*)},leftmargin=*]
    
\item Let $s: \mO_C\rightarrow \mE$ be a nonzero global section. Define a sheaf morphism\[
B_s: \Sym^2(\mE^\vee)\rightarrow \mO_C,
\] locally given by \[
B_s(\varphi, \psi) = \varphi(s)\psi(s).
\]for local sections $\varphi, \psi$ of $\mE^\vee$. As $s\neq 0$, there exists an element $\varphi\in \mE_\eta^\vee$ such that $\varphi(s)\neq 0$. So, $B_s(\varphi, \varphi) = \varphi(s)^2\neq 0$ and hence $B_s$ is nonzero. Therefore, $H^0(C, \Sym^2(\mE^\vee)^\vee)\neq 0$.

\item This follows from \cite[Theorem~3.3]{Barton_tensor_ample}.

\item If $H^0(C, \mE^\vee) \neq 0$, then there is a nonzero morphism $\mE\rightarrow \mO_C$. So, $\bar{\mu}_{\min}(\mE)\leqslant \mu_{\min}(\mE)\leqslant 0$. So, $\mE$ is not ample.
    \end{enumerate}
    
\end{proof}

\begin{corollary}\label{cor:infinitesimal-rigidity-criteria}
    Let $\varphi: C\rightarrow \mA_g^\tor$ be a non-constant morphism as before. Then, \begin{enumerate}[label=\textup{(\arabic*)},leftmargin=*]
\item $\varphi$ is infinitesimally rigid if $\bar{\mu}_{\max}(\Lie(\mG/C)) < 0$.

\item $\varphi$ is not infinitesimally rigid if $H^0(C, \Lie(\mG/C)) \neq 0$.
    \end{enumerate}
\end{corollary}

\subsubsection{Case I: maximal $p$-adic representation}\label{sec:maximal-igusa-monodromy}

Suppose that the generic fibre of $\mG$ is an ordinary abelian variety. Let $C^\ord\coloneq C\cap \varphi^{-1}(\mA_g^\ord)$ be the ordinary locus of $C$ and let $f:\mX\rightarrow C^\ord$ be the induced ordinary abelian scheme.

The $p$-divisible group  $\mX[p^\infty]$ over $C^\ord$ admits a short exact sequence\[
0\rightarrow \mX[p^\infty]^{\mult}\rightarrow \mX[p^\infty]\rightarrow \mX[p^\infty]^\et\rightarrow 0.
\]
$\mX[p^\infty]^\et$ is an \'etale $p$-divisible group of rank $g$ over $C^\ord$. Its $p$-adic Tate module $T_p(\mX[p^\infty]^\et)$ defines an \'etale $\Z_p$-local system of rank $g$ over $C^\ord$. After choosing an isomorphism $T_p(\mX_{\bar{s}}[p^\infty]^\et)\cong \Z_p^g$ at a geometric point $\bar{s}\in C^\ord$, we write the corresponding representation as \[
\rho_p: \etpi(C^\ord, \bar{s})\rightarrow \GL_g(\Z_p).
\]
We say that $\mX/C^\ord$ (or $\mG/C$) has maximal $p$-adic representation if the homomorphism $\rho_p$ is surjective. $\rho_p$ is also called the Igusa representation.

\begin{theorem}\label{thm:igusa-monodromy-implies-rigidity}
Suppose $\varphi: (C, D)\rightarrow (\mA_g^\tor, \mD_\infty)$ is non-constant. Then it is infinitesimally rigid if $\mG/C$ has maximal $p$-adic representation.
\end{theorem}

\begin{proof}

Suppose $\varphi$ is not infinitesimally rigid. Then $\bar{\mu}_{\max}(\Lie(\mG/C)) = 0$ and $\mG[F]$ contains a non-trivial finite flat subgroup scheme $\mH$ of multiplicative type over $C$ by Corollary~\ref{cor:ampleness-and-multiplicative-subgroups}. And $\mH$ has rank strictly less than $p^g$. Otherwise, $\Lie(\mG/C) = \Lie(\mH/C)$ has degree zero, which contradicts Lemma~\ref{lem:nonnegative-hodge-degree}.

In particular, $\mX[p]$ contains the restriction of $\mH$ to $C^\ord$. Since $\mX$ is principally polarized, there exists a surjection $\mX[p]^\et\twoheadrightarrow \mH^D$, where $\mH^D$ is a nontrivial \'etale $p$-torsion group scheme over $C^\ord$. In particular, the $p$-torsion Igusa representation $$\bar{\rho}_p: \etpi(C^\ord, \bar{s})\rightarrow \GL_g(\F_p)$$ is not surjective. So, $\rho_p$ cannot be surjective either.
\end{proof}

On the other hand, Corollary~\ref{cor:ampleness-and-multiplicative-subgroups} and Corollary~\ref{cor:infinitesimal-rigidity-criteria} imply the following criterion.

\begin{corollary}\label{cor:multiplicative-subgroup-nonrigidity}
 Assume that the generic fibre of $\mG$ is an ordinary abelian variety and $\mG[F]$ contains a nontrivial finite flat subgroup scheme $\mH$ of multiplicative type over $C$. Then for some finite \'etale cover $\pi: C'\rightarrow C$, the composite $\varphi\circ\pi: (C', D')\rightarrow (\mA_g^{\tor}, \mD_\infty)$ is not infinitesimally rigid.
\end{corollary}

\begin{proof}
   By the Riemann--Hilbert correspondence in positive characteristic (for example, the Lange--Stuhler theorem or \cite{BhattLurie2019}), $\Lie(\mH/C)$ becomes trivial \'etale locally. So, there exists a finite \'etale cover $\pi: C'\rightarrow C$ such that $\pi^*\Lie(\mH/C)\cong \mO_{C'}^{\oplus r}$ for some $r\geqslant 1$. So, $\Lie(\mG_{C'}/C')$ contains a free subbundle $\mO_{C'}^{\oplus r}$ for some $r\geqslant 1$. The result follows from Corollary~\ref{cor:ampleness-and-multiplicative-subgroups} and Corollary~\ref{cor:infinitesimal-rigidity-criteria}.
\end{proof}

\begin{corollary}\label{cor:rigidity-of-general-complete-intersections}
A general complete intersection of hyperplanes $C=\mA_g\cap H_1\cap\cdots\cap H_{\frac{g(g+1)}{2}-1}$ such that $C$ is smooth, proper, and meets $\mA_g^\ord$ has an ample Hodge bundle, and the closed immersion is infinitesimally rigid.
\end{corollary}

\begin{proof}
It follows from Theorem~\ref{thm:lefschetz-finite-quotient} and Theorem~\ref{thm:igusa-monodromy-implies-rigidity}.
\end{proof}

\subsubsection{Case II: maximal $p$-torsion monodromy using non-abelian Hodge theory}\label{sec:mod-p-monodromy-and-higgs-bundles}
Let $p\geqslant 3$ and assume that $f: \mX\rightarrow C$ is a non-constant principally polarized abelian scheme that lifts to $W(k)$:\[
\tilde{f}: \widetilde{\mX}\rightarrow \widetilde{C}.
\]
Let $K\coloneq K(\widetilde{C})$ be the function field of $\widetilde{C}$ and let $\widetilde{X}_K$ be the generic fibre of $\widetilde{X}$. The Fontaine--Laffaille module $(\mbH^1_{\text{dR}}(\widetilde{\mX}/\widetilde{C}), \nabla_\GM, \Fil^\bullet_h, \Phi)$
then corresponds to a $p$-adic \'etale local system \[
\rho: \etpi(\widetilde{C}_L)\rightarrow  \GL_{2g}(\Z_p)
\]on $\widetilde{C}_L$ via Fontaine's functor (see \cite{faltings_integral_1999}), where $L=W(k)[\frac{1}{p}]$.

The following theorem gives a $p$-adic analogue of the Simpson--Mochizuki correspondence used in Section~\ref{sec:complex-rigidity-via-higgs-bundles}.

\begin{theorem}[Theorem~1.8, \cite{LanShengZuo2019}]\label{thm:lan-sheng-zuo-higgs-stability}
    The Higgs bundle $(f_*\Omega_{\mX/C}\oplus (f_*\Omega_{\mX/C})^\vee, \theta)$ associated with $\mX/C$ is Higgs stable if and only if the $p$-torsion representation $$\rho\bmod p: \etpi(\widetilde{C}_L)\rightarrow \GL_{2g}(\F_p)$$ is absolutely irreducible.
\end{theorem}

\begin{corollary}\label{cor:irreducible-p-torsion-hodge-ampleness}
The Hodge bundle $f_*\Omega_{\mX/C}$ is ample if the $p$-torsion representation $\rho\bmod p$ is absolutely irreducible.
\end{corollary}

\begin{remark}\label{rem:liftability-and-p-torsion-monodromy}
    We will later construct a generically ordinary abelian
    scheme $\mX/C$ with large $\ell$-adic monodromy
    $\Sp_{2g,\Q_\ell}$  whose Hodge bundle is not ample.
    Theorem~\ref{thm:lan-sheng-zuo-higgs-stability} suggests that such examples
    may exist even under the additional assumption of
    $W_2(k)$-liftability.

    Indeed, one can always find a finite \'etale cover
    $C'\to\widetilde{C}_L$ over which $\rho\bmod p$
    admits a nonzero trivial quotient.
    The only difficulty is to find such a cover that extends
    to a finite \'etale cover of $\widetilde{C}$.
\end{remark}

\subsubsection{Case III: finite generation of $X(K^\perf)$}\label{sec:rational-points-over-perfect-closures}

We note that the positivity of the Hodge bundle $s^*\Omega_{\mG/C}$ is also related to Mordell-type problems. Rössler (\cite{Rossler2015}, \cite{Rossler2020PurelyInseparableII}) showed that if the generic fibre $X$ of $\mG/C$ is an abelian variety with $\Tr_{K/k}(X) = 0$ and $\bar{\mu}_{\max}(\Lie(\mG/C)) < 0$, then $X(K^\perf)$ is finitely generated.

Moreover, Ambrosi (\cite{Ambrosi_2023}) uses $p$-adic methods to study the finite generation of $X(K^\perf)$ and gives a criterion in terms of the endomorphisms of the associated $p$-divisible groups.

\begin{theorem}[Ambrosi, \cite{Ambrosi_2023} Theorem~1.3.1.2]\label{thm:ambrosi-perfect-closure-criterion}
Let $X$ be a simple abelian variety over a field $K$ finitely generated over a finite field $\F_q$. Assume that $X(K)\otimes \Q\neq 0$. Then $X(K^\perf)$ is not finitely generated if and only if there exists an idempotent $0\neq e\in \End(X)\otimes \Q_p$ that acts as zero on $X[p^\infty]^\et$.
\end{theorem}

\begin{corollary}\label{cor:idempotent-criterion-for-nonrigidity}
Under the same assumptions on $X$, $\bar{\mu}_{\max}(\Lie(\mG/C))\geqslant 0$ if there exists an idempotent $0\neq e\in \End(X)\otimes \Q_p$ that acts as zero on $X[p^\infty]^\et$.

If $X$ is also ordinary and there exists an idempotent $0\neq e\in \End(X)\otimes \Q_p$ that acts as zero on $X[p^\infty]^\et$, then there exists a finite \'etale cover $\pi:C'\rightarrow C$ such that $\varphi\circ \pi: (C', D')\rightarrow (\mA_g^\tor, \mD_\infty)$ is not infinitesimally rigid.
\end{corollary}

\subsection{Application: infinitesimal rigidity of the Torelli morphism}\label{sec:torelli-rigidity}

\subsubsection{Preliminaries on $\mM_g$ and its Satake compactification}\label{sec:satake-compactification-of-curves}

Let $k$ be an algebraically closed field of characteristic $p\geqslant 0$.
Fix integers $g\geqslant 2$ and $n\geqslant 3$, with $n$ invertible in $k$.
Let $\mM_{g,k}[n]$ denote the fine moduli space of smooth,
proper, geometrically irreducible curves of genus $g$ over $k$ equipped
with a full symplectic level-$n$ structure on their Jacobians.
It has dimension $3g-3$.
When $k$ and $n$ are clear from the context, we write $
    \mM_g \coloneq \mM_{g,k}[n].
$

The Torelli morphism
\[
    \tau_g\colon \mM_g \longrightarrow \mA_g,
    (C,\alpha)\longmapsto (\Jac(C),\lambda_C,\alpha),
\]
sends a curve with level structure \[
\alpha: \Jac(C)[n]\overset{\cong}{\longrightarrow} (\Z/n\Z)^{2g}
\]to its Jacobian, equipped with
the canonical principal polarization and the given level structure.
Its image consists of indecomposable principally polarized abelian
varieties. 
However, it is not generally injective on geometric points:
if $C$ is non-hyperelliptic, then $(C,\alpha)$ and $(C,-\alpha)$
are distinct points with the same image under $\tau_g$ via the automorphism $[-1]\in \Aut(\Jac(C))$.
Moreover, for $g\geqslant 3$, the infinitesimal Torelli theorem fails
at hyperelliptic points, so $\tau_g$ is not an immersion there.

Let $\mA_g^\dec\subset\mA_g$ denote the locus of principally polarized
abelian varieties admitting a decomposition
\[
    (X,\lambda)\cong
    (X_1,\lambda_1)\times(X_2,\lambda_2),
 \dim X_1,\dim X_2>0.
\]In other words, $\lambda = \Phi^t\begin{bmatrix} \lambda_1 & 0 \\ 0 & \lambda_2 \end{bmatrix}\Phi$ via the isomorphism $\Phi: X\overset{\cong}{\rightarrow} X_1\times X_2$.
The decomposition concerns only the underlying principally polarized
abelian variety. The given level structure need not respect the two factors. We have
\begin{equation}\label{eq:decomposable-locus}
    \mA_g^\dec\coloneq
    \bigcup_{i=1}^{\lfloor g/2\rfloor}
    \ \bigcup_{\gamma\in \Sp_{2g}(\mathbb Z/n\mathbb Z)}
    \gamma\cdot
    \Image\bigl(\mA_i\times\mA_{g-i}\longrightarrow\mA_g\bigr), 
\end{equation}where $\gamma\cdot (X_1\times X_2, \begin{bmatrix} \lambda_1 & 0 \\ 0 & \lambda_2 \end{bmatrix}, \begin{bmatrix} \alpha_1 & 0 \\ 0 & \alpha_2 \end{bmatrix})= (X_1\times X_2, \begin{bmatrix} \lambda_1 & 0 \\ 0 & \lambda_2 \end{bmatrix}, \gamma\cdot\begin{bmatrix} \alpha_1 & 0 \\ 0 & \alpha_2 \end{bmatrix})$. We give $\mA_g^\dec$ the reduced induced scheme structure.

\begin{theorem}\label{thm:decomposable-locus-closed}
$\mA_g^\dec\subset \mA_g$ is a closed subscheme.
\end{theorem}

\begin{proof}

 By the valuative criterion for properness, it suffices to prove the following. If $R$ is a DVR with fraction field $K$ and $(\mX, \lambda_R)/R$ is a principally polarized abelian scheme of relative dimension $g$ such that the generic fibre $$(X, \lambda_K)\cong (X_1, \lambda_1)\times (X_2, \lambda_2)$$ is decomposable, with $X\coloneq \mX_K$, then $(\mX, \lambda_R)$ has a unique decomposition \[
    (\mX, \lambda_R)\cong (\mX_1, \lambda_1)\times (\mX_2, \lambda_2)
    \]that extends the decomposition of the generic fibre.

    Let $e\in \End_K(X)$ be the idempotent corresponding to the decomposition $$(X, \lambda_K)\cong (X_1, \lambda_1)\times (X_2, \lambda_2)$$ given by projection onto the first factor. Then one has \[
    e^2=e, e^\vee\lambda_K = \lambda_K e.
    \]

As $\mX/R$ is the N\'eron model of $X/K$, one has \[
\End_K(X)\cong \End_R(\mX).
\]In particular, the idempotent $e$ extends uniquely to an idempotent $\tilde{e}\in \End_R(\mX)$ such that $$\tilde{e}^2 = \tilde{e}, \tilde{e}^\vee\lambda_R = \lambda_R \tilde{e}.$$
Let $\mX_1\coloneq \Ker(1-e)$ and $\mX_2\coloneq \Ker(e)$. $\mX_1\subset\mX$ is a closed group subscheme. In particular, $\mX_1$ is proper and of finite type over $R$. There is a retraction\begin{equation}\label{eq:idempotent-retraction}
\idmap: \mX_1\hookrightarrow \mX\overset{e}{\rightarrow} \mX_1.
\end{equation}
So, $\mX_1$ is formally smooth over $R$ and hence smooth over $R$. The retraction gives a surjection $\mX_{\bar{s}} \twoheadrightarrow (\mX_1)_{\bar{s}}$ for any geometric point $\bar{s}$ of $\spec(R)$. So, $(\mX_1)_{\bar{s}}$ is also an abelian variety over $\bar{s}$. It follows that $\mX_1$ is an abelian scheme over $R$. Similarly, $\mX_2$ is an abelian scheme over $R$.

Write the inclusions as\[
i_1: \mX_1\hookrightarrow \mX, i_2: \mX_2\hookrightarrow \mX
\]and define the polarizations\[
\lambda_1\coloneq i_1^t\lambda_Ri_1, \lambda_2\coloneq i_2^t\lambda_Ri_2.
\]

Consider the isomorphism \[
\Phi: \mX\rightarrow \mX_1\times \mX_2, x\mapsto (\tilde{e}(x), (1-\tilde{e})(x)).
\]

It is clear that $(\Phi^{-1})^t\lambda_R\Phi^{-1} = \begin{bmatrix} \lambda_1 & 0 \\ 0 & \lambda_2 \end{bmatrix}$. Since $\lambda_R$ is a principal polarization, $\lambda_1, \lambda_2$ are also principal polarizations. So, we have a decomposition of principally polarized abelian schemes\[
(\mX, \lambda_R)\cong (\mX_1, \lambda_1)\times (\mX_2, \lambda_2).
\]

\end{proof}

Let $\mathscr{M}_{g,k}^{\mathrm{ct}}$ denote the moduli stack of stable
curves over $k$ of genus $g$ and compact type.
A stable curve is of compact type if and only if its generalized Jacobian is an abelian variety.
Let $\mM_{g, k}^{\mathrm{ct}}[n]$ denote the fine moduli scheme of
stable curves of compact type equipped with a full symplectic
level-$n$ structure on their Jacobians. We abbreviate $\mM_g^\text{ct}\coloneq \mM_{g, k}^{\mathrm{ct}}[n]$ and regard  $\mM_g\subset \mM_g^\text{ct}$ as a subscheme.

\begin{remark}\label{rem:jacobians-and-decomposability}

\begin{enumerate}[label=\textup{(\arabic*)},leftmargin=*]
   \item    The Torelli morphism $\tau_g$ sends a smooth proper geometrically irreducible curve $C$ to an indecomposable principally polarized abelian variety $(\Jac(C), \lambda_C)$. Indeed, the polarization $\lambda_C$ is given by the theta divisor $\Theta_C\subset \Jac(C)$, which is irreducible by construction. So, if $(\Jac(C), \varphi_{\mO_{\Jac(C)}(\Theta_C)})\cong (X_1, \varphi_{\mO_{X_1}(\Theta_1)})\times (X_2, \varphi_{\mO_{X_2}(\Theta_2)})$, then $\varphi_{\mO_{\Jac(C)}(\Theta_C)})\cong \pr_1^*\varphi_{\mO(\Theta_1)}\otimes\pr_2^*\varphi_{\mO(\Theta_2)}$ is a decomposition of polarizations and the corresponding decomposition of divisors is $\Theta_C \sim \Theta_1\times X_2+ X_1\times \Theta_2$, which contradicts the irreducibility of $\Theta_C$.
    
 \item Conversely, by the definition of stability, if a stable curve $C$ of compact type is singular, then it must have at least two irreducible components with positive genus. In particular, its generalized Jacobian is decomposable.

\end{enumerate}
 
\end{remark}

\begin{lemma}\label{lem:torelli-finite-onto-image}
 The Torelli morphism $\tau_g: \mM_g\rightarrow \tau_g(\mM_g)$ is finite onto its image.
\end{lemma}

\begin{proof}
 As $\tau_g$ is quasi-finite, it suffices to show that $\tau_g$ is proper. The Torelli morphism extends to a morphism \[\bar{\tau}_g: \mM_g^{\text{ct}}\rightarrow \mA_g\] sending a stable curve of compact type to its generalized Jacobian. We have a Cartesian diagram
\[\begin{tikzcd}
	{\mM_g} & {\mM_g^{\text{ct}}} \\
	{\tau_g(\mM_g)} & {\mA_g}
	\arrow[from=1-1, to=1-2]
	\arrow["{\tau_g}"', from=1-1, to=2-1]
	\arrow["\lrcorner"{anchor=center, pos=0.125}, draw=none, from=1-1, to=2-2]
	\arrow["{\bar{\tau}_g}", from=1-2, to=2-2]
	\arrow[from=2-1, to=2-2]
\end{tikzcd}\]
    
It is known that the extended Torelli morphism \[\bar{\tau}_g: \mM_g^{\text{ct}}\rightarrow \mA_g\] is proper (see \cite[Lemma~6.1]{Landesman2021Torelli} for example). Thus, $\tau_g: \mM_g\rightarrow \tau_g(\mM_g)$ is proper and hence finite.
\end{proof}

\begin{remark}\label{rem:extended-torelli-not-finite}
   The extended Torelli morphism $\bar{\tau}_g: \mM_g^{\text{ct}}\rightarrow \mA_g$ is not finite. Let $\Omega\subset \mM_g^\text{ct}$ denote the subset of stable curves of compact type of the form $C_1\bigcup_{p\sim q}C_{g-1}$, where $C_1$ has genus 1 and $C_{g-1}$ has genus $g-1$. $\Omega$ is characterized by the product $\mM_{1,1}\times \mM_{g-1, 1}$, which has dimension $3g-4$. But the image of $\Omega$ via $\bar{\tau}_g$ has dimension $3g-5$ if $g\geqslant 3$, as the Torelli morphism forgets the points identified in the gluing.
\end{remark}

Define $\mT^*_g\coloneq \overline{\tau_g(\mM_g)}^{\mA_g^\sat}$, $\mT_g\coloneq \mT^*_g\cap \mA_g$, and $\mT_g^\circ \coloneq \mT_g\cap (\mA_g\setminus \mA_g^\dec)$. 
By the preceding discussion, $\mT_g = \bar{\tau}_g(\mM_g^\text{ct})$ endowed with the reduced induced scheme structure and $\mT_g^\circ = \tau_g(\mM_g)$ endowed with the reduced induced scheme structure. The inclusions $\mT_g^\circ\subset \mT_g\subset \mT^*_g$ are dense open immersions by Theorem~\ref{thm:decomposable-locus-closed}.

  Let $\mB_1\coloneq \mT_g\setminus \mT_g^\circ$ be the boundary of $\mT_g^\circ$ in $\mA_g$. It has dimension $\dim \mB_1 = 3g-5$ if $g\geqslant 3$ by Remark~\ref{rem:extended-torelli-not-finite}. So, $\codim_{\mT^*_g}\mB_1 = 2$ if $g\geqslant 3$. When $g=2$, $\dim \mB_1 = 2$.

  Let $\mB_2\coloneq \mT^*_g\setminus \mT_g$ be the boundary of $\mT_g$ in $\mA_g^\sat$. It has dimension $\dim \mB_2 = 3g-6$ if $g\geqslant 3$. So, $\codim_{\mT^*_g}\mB_2 = 3$ if $g\geqslant 3$. When $g=2$, $\dim \mB_2 = 1$.

We define $$\mM_g^\sat\coloneq \Norm_{K(\mM_g)}(\mT^*_g)$$to be the normalization of $\mT^*_g$ in the function field of $\mM_g$ and let\[
\nu: \mM_g^\sat\rightarrow \mT^*_g
\] be the normalization morphism. $\mM_g^\sat$ is an integral normal projective scheme of finite type over $k$ by construction. 

\begin{remark}\label{rem:normalization-of-the-torelli-image}
 As above, $\tau_g$ is not an immersion. So, we take the normalization in $K(\mM_g)$ rather than in $K(\tau_g(\mM_g))$ so that we can regard $\mM_g$ as an open subscheme of $\mM_g^\sat$.
\end{remark}

\begin{theorem}\label{thm:satake-boundary-codimension}
    $\mM_g\subset \mM_g^\sat$ is an open subscheme with $\codim_{\mM_g^\sat}(\mM_g^\sat\setminus \mM_g) = 2$ if $g\geqslant 3$ and $\codim_{\mM_g^\sat}(\mM_g^\sat\setminus \mM_g) = 1$ if $g= 2$. We call $\mM_
g^{\sat}$ the Satake compactification of $\mM_g$.
\end{theorem}

\begin{proof}

We know that $\mT_g^\circ\subset \mT^*_g$ is an open subscheme and \[
\tau_g: \mM_g\rightarrow \mT_g^\circ
\]is a finite morphism. As normalization is preserved under smooth base change, $$\nu^{-1}(\mT_g^\circ)\cong \Norm_{K(\mM_g)}(\mT_g^\circ).$$
But as $\mM_g$ is normal, we have $\Norm_{K(\mM_g)}(\mT_g^\circ)\cong \mM_g$. So, we have an open immersion \[\mM_g\cong \nu^{-1}(\mT_g^\circ)\hookrightarrow \mM_g^\sat.\]

As normalization is a finite morphism, we have $$\codim_{\mM_g^\sat}(\mM_g^\sat\setminus \mM_g) = \codim_{\mT^*_g}(\mB_1\sqcup\mB_2) = 2$$ if $g\geqslant 3$, and \[
\codim_{\mM_2^\sat}(\mM_2^\sat\setminus \mM_2) = \codim_{\mT^*_g}(\mB_1\sqcup\mB_2) = 1
\] by the discussion above.  

\end{proof}

\subsubsection{Infinitesimal rigidity of the Torelli morphism}\label{sec:proof-of-torelli-rigidity}

\begin{lemma}\label{lem:vanishing-on-covering-curves}
Let $X$ be a smooth variety and let $\mE$ be a vector bundle over $X$. Suppose that there exists an open dense subscheme $j: U\subseteq X$ such that, for every $x\in U$, there is a finite morphism $\varphi: C\rightarrow X$ from a smooth proper curve $C$ whose image contains $x$ and for which $H^0(C, \varphi^*\mE) = 0$. Then $H^0(X, \mE)=0$.
\end{lemma}

\begin{proof}
Suppose that $s\neq 0\in H^0(X, \mE)$. Then \[
V\coloneq \{x\in X; s(x)\neq 0\}
\]is an open subscheme of $X$. In particular, $U\cap V$ is nonempty. Choose a point $x\in U\cap V$. Let $\varphi: C\rightarrow X$ be a finite map from a smooth proper curve such that $\varphi(y) = x$ for some $y\in C$ and $H^0(C, \varphi^*\mE) = 0$. The section $\varphi^*s\in H^0(C, \varphi^*\mE)$ is nonzero, as $(\varphi^*s)(y) = s(x)\neq 0$.
This is a contradiction.
    
\end{proof}

\begin{theorem}\label{thm:torelli-infinitesimal-rigidity}
   Let $g,n\geqslant 3$ with $p\nmid n$. Then the Torelli morphism $$\tau_g: \mM_g[n]\rightarrow \mA_{g, n}$$ is infinitesimally rigid.
\end{theorem}

\begin{proof}
Consider the ordinary locus $\mM_g^\ord\coloneq \tau_g^{-1}(\mA_g^\ord)$, which is open dense in $\mM_g$. Let $\mM_g^{f=0}\coloneq \tau_g^{-1}(\mA_g^{f=0})$
be the $p$-rank zero locus. $\dim \mM_g^{f=0} = 2g-3$ by \cite[Theorem~2.3]{FaberVanDerGeer2004}.
In particular, there exists $y\in \mM_g^{f=0}(k)$.

Let $x\in \mM_g^\ord(k)$ be an ordinary point.
Since $\codim_{\mM_g^\sat}(\mM_g^\sat\setminus \mM_g) = 2$ by Theorem~\ref{thm:satake-boundary-codimension},  Bertini's theorem for hyperplanes through $x$ and $y$ gives a finite morphism $\varphi: C\rightarrow \mM_g$ from a smooth proper curve $C$ such that $x, y\in \varphi(C)$. We have $\varphi^*\tau_g^*\mT_{\mA_{g}}\cong \Sym^2(\Lie(\mX/C)^\vee)^\vee$, where $\mX$ is the relative Jacobian of the family of smooth proper curves $f:S\rightarrow C$ associated to $\varphi: C\rightarrow \mM_g$. Since $\mX$ is generically ordinary and has a fibre of $p$-rank zero by construction, $\Lie(\mX/C)^\vee$ is ample by Theorem~\ref{thm:rossler-ordinary-hodge-slopes}. Hence $H^0(C,\varphi^*\tau_g^*\mT_{\mA_g}) = 0$ by Lemma~\ref{lem:symmetric-squares-and-global-sections}. So, $H^0(\mM_g, \tau_g^*\mT_{\mA_g})=0$ by Lemma~\ref{lem:vanishing-on-covering-curves} and hence $\tau_g$ is infinitesimally rigid by the usual deformation theory.
\end{proof}

\begin{remark}\label{rem:torelli-rigidity-for-stacks}
   One can use similar techniques to study the rigidity of the Torelli embedding for moduli stacks as in \cite{fujita_rigid}. We leave this to the reader and focus on the geometric properties of $\mA_{g, n, k}$ as reductions of Shimura varieties.
\end{remark}

\section{Infinitesimal non-rigidity with large monodromy}\label{sec:large-monodromy-nonrigidity}

We construct an example of a generically ordinary principally polarized abelian scheme $\mX/C$ over a smooth proper curve $C$
with large $\ell$-adic monodromy $\Sp_{2g, \Q_\ell}$ whose Hodge bundle is not ample. This shows that the Hom scheme $\underline{\Hom}(C, \mA_g)$ is not reduced at the point corresponding to this family. 

We fix $k=\overline{\F}_p$ and an integer $n\geqslant 3, (n, p)=1$. Let $\mH_g\coloneq \mH_{g}[n]\subset \mM_{g}[n]$ be the locus of hyperelliptic curves. $\mH_g$ is a closed subscheme of $\mM_g$ with dimension $\dim \mH_g = 2g-1$.

Here, a smooth, proper, geometrically irreducible curve $S$ over
a field extension $K/k$ is called hyperelliptic if it admits a finite
morphism
\[
    S \rightarrow \mathbb P^1_K
\]
of degree $2$. Equivalently, $S$ admits a line bundle $\mL$ of degree $2$
such that
\[
    \dim_K H^0(S,\mL)\geqslant 2.
\]

We now consider the case $g=3, p=2$.

\begin{lemma}\label{lem:hyperelliptic-two-torsion}
 Let $S$ be a hyperelliptic curve of genus 3 over a field $K$ (not necessarily perfect) of characteristic $p=2$.
  Then there exists a line bundle $\mF$ on $S^{(p/K)}$ such that $\mF^{\otimes 2} = \mO_{S^{(p/K)}}$. It is nontrivial if the $p$-rank $f(S)\geqslant 2$.
\end{lemma}

\begin{proof}
Let $S'=S^{(p/K)}$, and let $F=F_{S/K}:S\to S'$ be the
relative Frobenius morphism. Recall the short exact sequence
\begin{equation}\label{eq:frobenius-exact-differentials}
    0\longrightarrow \mO_{S'}
\xrightarrow{\,F^\#\,} F_*\mO_S
\longrightarrow \mB
\longrightarrow 0.
\end{equation}

Since $S$ is a smooth curve of genus 3 over a field $K$ of characteristic $2$,
the sheaf $\mB$ is a line bundle of degree 2. Moreover, the Cartier operator
fits into the short exact sequence
\[
0\longrightarrow \mB
\xrightarrow{\,d\,} F_*\Omega^1_{S/K}
\xrightarrow{\,C\,} \Omega^1_{S'/K}
\longrightarrow 0.
\]

We first claim that
\[
\mB^{\otimes 2}\simeq \Omega^1_{S'/K}.
\]
To see this, consider the pairing
\[
\beta:\mB\otimes_{\mO_{S'}}\mB
\longrightarrow \Omega^1_{S'/K},
\qquad
\bar f\otimes\bar g\longmapsto C(f\,dg).
\]
Since $d(F^\#b)=0$ for any local section $b$ of $\mO_{S'}$
and the Cartier operator annihilates exact differentials,
we have
\[
\begin{aligned}
C\bigl((f+F^\#a)\,d(g+F^\#b)\bigr)
&= C(f\,dg)+aC(dg)\\
&= C(f\,dg)
\end{aligned}
\]
for any local sections $a,b$ of $\mO_{S'}$.
Thus $\beta$ is well-defined. Moreover, the
$\mO_{S'}$-linearity of $C$ and the identity
$d(F^\#a)=0$ imply that $\beta$ is $\mO_{S'}$-bilinear.

To show that $\beta$ is an isomorphism, choose locally
an étale coordinate $x$ on $S$, and let $x'$ be the
corresponding coordinate on $S'$, so that $F^\#x'=x^2$.
Then
\[
F_*\mO_S
=\mO_{S'}\cdot 1\oplus\mO_{S'}\cdot x,
\]
and hence $\mB$ is locally generated by $\bar x$.
By the Cartier formula,
\[
\beta(\bar x\otimes\bar x)=C(x\,dx)=dx'.
\]
Thus $\beta$ sends a local generator to a local generator,
and hence induces an isomorphism 
\[
\mB^{\otimes 2}\simeq\Omega^1_{S'/K}.
\]

Now, since $S'$ is hyperelliptic, there exists a finite
morphism of degree two
\[
\phi:S'\longrightarrow\mathbb P^1_K.
\]
Let $M\coloneq\phi^*\mO_{\mathbb P^1_K}(1)$.
Then $M$ is a line bundle of degree $2$, and
\[
h^0(S',M^{\otimes 2})
\geqslant
h^0(\mathbb P^1_K,\mO_{\mathbb P^1_K}(2))
=3.
\]
By the Riemann--Roch theorem, we have
\[
h^0(S',M^{-2}\otimes\Omega^1_{S'/K})
=h^0(S',M^{\otimes 2})-2
\geqslant 1.
\]
Since $M^{-2}\otimes\Omega^1_{S'/K}$ is a line bundle
of degree zero admitting a nonzero global section, it is
trivial. Consequently,
\[
M^{\otimes 2}\simeq\Omega^1_{S'/K}.
\]
It follows that the line bundle
\[
\mF\coloneq M\otimes\mB^{-1}
\]
satisfies $\mF^{\otimes 2}\simeq\mO_{S'}$.

It remains to show that $\mF$ is nontrivial.
On the one hand, we have
\[
h^0(S',M)\geqslant
h^0(\mathbb P^1_K,\mO_{\mathbb P^1_K}(1))=2.
\]
Since $M^{-1}\otimes\Omega^1_{S'/K}\simeq M$, 
Clifford's theorem yields
\[
2h^0(S',M)-2\leqslant\deg M=2.
\]
Therefore, $h^0(S',M)=2$.

On the other hand, the sequence \eqref{eq:frobenius-exact-differentials} gives
\[
\begin{aligned}
h^0(S',\mB)
&=\dim_K\Ker(
F^\#:H^1(S', \mO_{S'})
\longrightarrow H^1(S,\mO_S)
)\\
&=a(J(S))\\
&\leqslant 3-f(J(S)),
\end{aligned}
\]
where $a(J(S))$ and $f(J(S))$ denote the $a$-number
and the $p$-rank of $J(S)$, respectively.

Hence, if $f(J(S))\geqslant 2$, we have
\[
h^0(S',\mB)\leqslant 1<2=h^0(S',M).
\]
In particular, $M\not\simeq\mB$, and thus $\mF$ is a
nontrivial $2$-torsion line bundle on $S'$.
\end{proof}

\begin{lemma}\label{lem:hyperelliptic-genus-three-monodromy}
  Some irreducible component  $V\subseteq \mH_3$ has large $\ell$-adic monodromy group $\Sp_{6, \Q_l}$.
\end{lemma}

\begin{proof}
 Consider the smooth proper family of hyperelliptic curves
    of genus $3$ given by the affine equation
    \[
        y^2-y=x^5+\frac{T}{x}
    \]
    over $\G_{m,\F_2}$. By
    \cite[Theorem~10.2.2]{katz1999random},
    this family has geometric $\ell$-adic monodromy group
    $\Sp_{6,\Q_\ell}$.

    After base change to $\overline{\F}_2$ and passing to
    a connected finite \'etale cover
    $U\to\G_{m,\overline{\F}_2}$, the family admits
    a full level-$n$ structure and hence induces a
    moduli morphism $U\to\mH_3$.
    Let $V$ be an irreducible component of $\mH_3$
    containing the image of $U$. Then $V$ has large $\ell$-adic monodromy group $\Sp_{6, \Q_\ell}$.
\end{proof}

Let $W = \overline{\tau_3(V)}^{\mA_3^\sat}$  be the schematic closure of the Torelli image of the irreducible component $V\subseteq \mH_3$ in $\mA_3^\sat$. Let  $W^\nu=\Norm_{K(V)}(W)$ be the normalization of $W$ in the function field of $V$ via $\nu: W^\nu\rightarrow W$.
Since the moduli stack of hyperelliptic curves $\mathscr{H}_3$ is irreducible (see \cite[Theorem~4.1]{lnsted1976hyperelliptic}), $V$ admits a finite morphism onto $\mathscr{H}_3$ and hence has dimension 5.
Since $\tau_3$ is quasi-finite, $\dim W^\nu = 5$.
On the other hand, $\mathscr{H}_3$ is smooth (see \cite[Th\'eor\`eme~4.2]{bertin2006champ}). So, $\mathscr{H}_3[n]$ is smooth by the representable finite \'etale map $\mathscr{H}_3[n]\rightarrow \mathscr{H}_3$ of stacks, and hence $V$ is a smooth scheme. By Lemma~\ref{lem:torelli-finite-onto-image}, $\tau_3:V\rightarrow \tau_3(V)$ is a finite map. Thus $V\cong \tau_3(V)\times_{W}W^\nu$ is an open subscheme of $W^\nu$ with large $\ell$-adic monodromy $\Sp_{6, \Q_\ell}$ and hence $W^\nu$ also has large monodromy.

Using the same notation as in Section~\ref{sec:torelli-rigidity}, we have $$W=\tau_3(V)\cup (W\cap \mA_3^\dec)\cup (W\cap(\mA_3^\sat\setminus\mA_3)).$$

Let $Z_1 = W\cap(\mA_3^\sat\setminus\mA_3)$. Then $\dim Z_1\leqslant \dim(\mA_3^\sat\setminus\mA_3)=3$.

Let $Z_2 = \overline{\tau_3(V)\cap\mA_3^{f\leqslant 1}}^{\mA_3^\sat}$
be the schematic closure in $\mA_3^\sat$ of the
Torelli image of the locus of hyperelliptic curves
of $p$-rank at most $1$. It is known that $\dim Z_2 =3$
(see \cite[Corollary~1.3]{pries2012p}).

Let $Z_3 = \overline{\mA_3^\dec\cap \mA_3^{f\leqslant 2}\cap W}^W$ be the schematic closure in $W$ of the locus
corresponding to non-ordinary Jacobians of singular
stable curves of compact type.
Since\[
   \mA_3^\dec\coloneq\bigcup_{\gamma\in \Sp_{6}(\mathbb Z/n\mathbb Z)}
    \gamma\cdot
    \Image\bigl(\mA_1\times\mA_{2}\longrightarrow\mA_3\bigr),
\]and $$\Image(\mA_1\times \mA_2\rightarrow \mA_3)\cap \mA_3^{f\leqslant 2} = \Image(\mA_1^{f=0}\times \mA_2\cup \mA_1\times \mA_2^{f\leqslant 1}\rightarrow \mA_3)$$has dimension 3, $\dim Z_3\leqslant 3$.

Let $Z_i' = Z_i\times_WW^\nu$ for  $i=1,2,3$. Then $Z_i', i=1,2,3$ are closed subschemes of $W^\nu$ with $\codim_{W^\nu}Z_i\geqslant2$.
By Bertini's theorem and Theorem~\ref{thm:lefschetz-etale-fundamental-group}, there is a smooth proper connected curve $C\subset W^\nu$ that avoids the $Z_i', i=1,2,3$, meets $V\cap \nu^{-1}(\tau_3(V)\cap \mA_g^\ord)$, and has large $\ell$-adic monodromy $\Sp_{6, \Q_\ell}$.

The induced principally polarized abelian scheme $f:\mX\rightarrow C$
 has generic fibre the ordinary Jacobian of a hyperelliptic curve. Each special fibre is either an ordinary abelian variety or the Jacobian of a smooth curve of $p$-rank greater than one.

Let $K=K(C)$ and $X=\mX_K$. Write $X=J(S)$ for some hyperelliptic curve $S/K$. 
By Lemma~\ref{lem:hyperelliptic-two-torsion}, $X_K^{(p/K)}[2](K)$ has a nonzero section. By the N\'eron model theory (or Theorem~\ref{thm:extension-of-generic-homomorphisms}),  this point extends to a section\begin{equation}\label{eq:hyperelliptic-two-torsion-section}
\tau: C\rightarrow \mX^{(p/C)}[2].
\end{equation}

\begin{lemma}\label{lem:constant-two-torsion-subgroup}
Let $S$ be an integral normal scheme and suppose $\mX/S$ is an abelian scheme. Let $K=K(S)$ be the function field. A nonzero point $P\in \mX[2](K)$ induces a closed immersion\[
    (\Z/2\Z)_S\hookrightarrow \mX[2]
    \]if and only if the induced section\[
        \tau: S\rightarrow \mX[2]
        \]satisfies \[
            \tau_{\bar{x}}\neq0
            \]at every geometric point $\bar{x}\hookrightarrow S$.
\end{lemma}

\begin{proof}
   The induced section $\tau: S\rightarrow \mX[2]$ defines a morphism of group schemes \[
        j: (\Z/2\Z)_S = S\sqcup S\rightarrow \mX[2]
        \]given by \[
            0\mapsto e, 1\mapsto \tau.
            \]

Since $\mX[2]$ is separated over $S$, $\tau, e: S\rightarrow \mX[2]$ are closed immersions. Thus, if $\tau(S)\cap e(S) = \emptyset$, $j$ is a closed immersion.

Conversely, if $j$ is a closed immersion, then it remains a closed immersion after base change to any geometric point.

\end{proof}

By Lemma~\ref{lem:constant-two-torsion-subgroup}, it suffices to show that the section \eqref{eq:hyperelliptic-two-torsion-section} is nonzero at every geometric point $\bar{x}\in C$. By construction, it suffices to work over a DVR $R$ with fraction field $K$ and to show that $\tau$ is nonzero at the special point of $\spec(R)$ whenever the special fibre is ordinary or is a Jacobian of $p$-rank greater than one. This can be verified by the following two lemmas.

\begin{lemma}\label{lem:ordinary-torsion-specialization}
    Let $R$ be a DVR of characteristic $p$ with generic point $\eta$ and special point $s$. Consider an ordinary abelian scheme $\mA/R$ and a section $\tau\in \mA[p][R]$. If $\tau_s = 0$, then $\tau_\eta = 0$.
\end{lemma}
\begin{proof}
    
As $R$ is a DVR, there exists a short exact sequence\[
0\rightarrow \Ker(F)\rightarrow \mA[p]\rightarrow \Ker(V)\rightarrow 0.
\]
Denote $G=\mA[p]$, $G^0=\Ker(F)$ and $G^\et=\Ker(V)$. Let $q: G\rightarrow G^\et$ be the projection map. 

We claim that \[
\tau_\eta\neq 0\Longrightarrow q_\eta(\tau_\eta)\neq 0\Longrightarrow q_s(\tau_s)\neq 0\Longrightarrow \tau_s\neq 0.
\]

If $q_\eta(\tau_\eta)=0$, then $\tau_\eta$ lies in $\Ker(F)(K)$. This finite connected group scheme has only the identity as a geometric point, so $\tau_\eta=0$.

Since $G^\et$ is finite \'etale over $\spec(R)$, the equalizer of $\tau$ and $e$ is both open and closed in $\spec(R)$. Since $\spec(R)$ is connected, $q_\eta(\tau_\eta)=0$ if and only if $q_s(\tau_s)=0$.

The last implication follows immediately.
\end{proof}

\begin{lemma}\label{lem:hyperelliptic-two-torsion-specialization}
    Let $R$ be a DVR of characteristic $2$, with generic point $\eta$, fraction field $K$, and special point $s$. Let $\mS/R$ be a smooth proper genus-$3$ curve with geometrically connected fibres and hyperelliptic generic fibre $S$. Write $\mX=J(\mS/R)$. The $2$-torsion line bundle $\mF$ on $S^{(2/K)}$ constructed in Lemma~\ref{lem:hyperelliptic-two-torsion} specializes to a unique line bundle on $\mS_s^{(2/k(s))}$, which is nontrivial if $f(\mX_s)\geqslant 2$.
\end{lemma}

\begin{proof}
Write $\mS'=\mS^{(2/R)}$ and $F=F_{\mS/R}:\mS\to\mS'$. The special fibre of $\mS$ is also hyperelliptic since the hyperelliptic locus is closed in the smooth moduli space of curves.

The restriction $\Pic(\mS')\rightarrow\Pic(\mS'_\eta)$ is an isomorphism. 
Thus $\mF$ extends to a unique $2$-torsion line bundle $\widetilde{\mF}$ on $\mS'$. It corresponds to the section \eqref{eq:hyperelliptic-two-torsion-section}. It suffices to show that $\widetilde{\mF}_s$ is nontrivial if
    $f(\mX_s)\geqslant 2$.
    
Use the isomorphism $\Pic(\mS')\cong \Pic(\mS'_\eta)$ again and let $\widetilde{\mB}$ and $\widetilde{M}$ be the unique extensions of $\mB$ and $M$ as in the proof of Lemma~\ref{lem:hyperelliptic-two-torsion}. 

The line bundle $\widetilde{\mB}$ is given by the short exact sequence of locally free sheaves over $\mS'$\[
0\rightarrow \mO_{\mS'}\rightarrow F_*\mO_\mS\rightarrow\widetilde{\mB}\rightarrow 0.
\]So, $\widetilde{\mB}_s\cong F_{s*}\mO_{\mS_s}/\mO_{\mS_s'}$ and satisfies\[
h^0(\mS'_s, \widetilde{\mB}_s) = a(J(\mS_s))\leqslant 3-f(J(\mS_s))\leqslant 1
\]by assumption. On the other hand, upper semicontinuity gives  \[
h^0(\mS'_s, \widetilde{M}_s)\geqslant h^0(S^{(2/K)}, M)=2.
\]This proves the claim.

\end{proof}

Thus the principally polarized generically ordinary abelian scheme $(\mX'\coloneq \mX^{(p/C)}, \lambda_0)$ has large monodromy $\Sp_{6, \Q_\ell}$ and contains a closed subgroup scheme $H\cong (\Z/2\Z)_C\hookrightarrow \mX'[2]$. 

Consider the abelian scheme $\mY_0\coloneq (\mX'/H)^t$ with polarization\[
\lambda_{\mY_0}: \mY_0\rightarrow \mX'^t\overset{\lambda_0^{-1}}{\longrightarrow} \mX'\rightarrow \mY_0^t.
\]Then there exists a short exact sequence of finite flat group schemes\begin{equation}\label{eq:polarization-kernel-extension}
    0\rightarrow \mu_{2, C}\rightarrow \Ker(\lambda_{\mY_0})\rightarrow \Z/2\Z\rightarrow 0,
\end{equation}
which corresponds to an element in $\Ext^1_C(\Z/2\Z, \mu_{2,C})\cong H^1_{\text{fppf}}(C, \mu_{2, C})$. On the other hand,\[
F_C^*: H^1_{\text{fppf}}(C,\mu_{2,C})\rightarrow H^1_{\text{fppf}}(C,\mu_{2,C}^{(2/C)})
\] is the zero map. Thus, the sequence \eqref{eq:polarization-kernel-extension} splits after Frobenius pullback. Consequently, the polarized abelian scheme $(\mY_0^{(p/C)}, \lambda_{\mY_0}^{(p/C)})$ contains a closed subgroup scheme $H'=(\Z/2\Z)_C\subseteq \Ker(\lambda_{\mY_0}^{(p/C)})=\Ker(\lambda_{\mY_0})^{(p/C)}$. Let $\mY\coloneq \mY_0^{(p/C)}/H'$. The polarization $\lambda_{\mY_0}^{(p/C)}$ descends to a principal polarization $\lambda_\mY$. So, $(\mY^t, \lambda_{\mY}^t)$ is a generically ordinary principally polarized abelian scheme with large $\ell$-adic monodromy group $\Sp_{6, \Q_\ell}$ and with a closed subgroup scheme $\mu_{2, C}\subset \mY^t[p]$.  
$\mY^t$ also admits a full level-$n$ structure over $C$. Write $\varphi:C\rightarrow\mA_g$ for its moduli morphism. Extract relative Frobenius factors until $\varphi=\varphi'\circ F_{C/k}^{r}$ with $\varphi':C^{(p^r/k)}\to\mA_g$ and $d\varphi'\neq 0$. This process terminates because each step divides the positive Hodge degree by $p$. The induced abelian scheme $\mY'$ over $C^{(p^r/k)}$ retains its geometric monodromy and its nontrivial constant multiplicative subgroup by the Frobenius descent argument in Theorem~\ref{thm:rossler-ordinary-hodge-slopes}. In particular, it has a non-ample Hodge bundle and the moduli morphism $\varphi'$ is not infinitesimally rigid by Lemma~\ref{lem:symmetric-squares-and-global-sections} and gives the example in Theorem~\ref{thm:large-monodromy-nonrigidity} and Corollary~\ref{cor:parahoric-curve-large-monodromy}.

The construction only requires working over the locus $\mA_g^{a\leqslant 1}\supseteq \mA_{g}^{f\geqslant 2}$. If there were a hyperelliptic curve $S$ of $p$-rank zero and $a$-number one, the preceding calculation would give a generically ordinary abelian scheme with a fibre isomorphic to the Jacobian of $S$ and with a Hodge bundle that is not ample. This is a contradiction to Theorem~\ref{thm:rossler-ordinary-hodge-slopes} (3). This recovers the following result of \cite{PriesElkin2007}

\begin{theorem}\label{thm:hyperelliptic-genus-three-a-number}
Let $p=2, g=3$. If a hyperelliptic curve $S$ over $k$ has $p$-rank $f(J(S))$ zero, then the $a$-number $a(J(S))$ is two.
\end{theorem}

\begin{proof}
    By the discussion above, $a(J(S))\geqslant 2$ providing $f(J(S)) = 0$. If $a(J(S))=3$, then $h^0(S', \mB)=3$ and $h^1(S',\mB)= h^1(S, \mO_S)=3$. But this contradicts Clifford's theorem.
\end{proof}

\printbibliography

\end{document}

%% file: commends.tex
\newcommand{\mH}{\mathcal{H}}
\newcommand{\mG}{\mathcal{G}}
\newcommand{\mO}{\mathcal{O}}
\newcommand{\F}{\mathbb{F}}
\newcommand{\Q}{\mathbb{Q}}
\newcommand{\Z}{\mathbb{Z}}

\newcommand{\Lie}{\text{Lie}}
\newcommand{\G}{\mathbb{G}}

\newcommand{\mA}{\mathcal{A}}
\newcommand{\A}{\mathbb{A}}
\newcommand{\mC}{\mathcal{C}}

\newcommand{\mI}{\mathcal{I}}
\newcommand{\mB}{\mathcal{B}}

\newcommand{\D}{\mathbb{D}}

\newcommand{\Fil}{\text{Fil}}
\newcommand{\mM}{\mathcal{M}}
\newcommand{\mD}{\mathcal{D}}
\newcommand{\mN}{\mathcal{N}}
\newcommand{\mW}{\mathcal{W}}
\newcommand{\Ext}{\text{Ext}}

\newcommand{\C}{\mathbb{C}}
\newcommand{\mE}{\mathcal{E}}

\newcommand{\mF}{\mathcal{F}}
\newcommand{\mU}{\mathcal{U}}
\newcommand{\mbL}{\mathbb{L}}
\newcommand{\pr}{\text{pr}}

\newcommand{\mX}{\mathcal{X}}

\newcommand{\etpi}{\pi_1^{\text{\'et}}}
\newcommand{\der}{\text{der}}

\newcommand{\mS}{\mathcal{S}}
\newcommand{\perf}{\text{perf}}

\newcommand{\mbH}{\mathbb{H}}

\newcommand{\V}{\mathbb{V}}
\newcommand{\et}{\text{\'et}}

\newcommand{\Pic}{\text{Pic}}

\newcommand{\Tr}{\text{Tr}}

\newcommand{\GM}{\text{GM}}
\newcommand{\idmap}{\text{id}}